\documentclass[a4paper,11pt,reqno]{amsart}
\usepackage{fullpage}
\usepackage{mathtools}
\usepackage{amsmath}
\usepackage{amsthm}
\usepackage{amsfonts}
\usepackage{amssymb}
\usepackage{amsaddr}
\usepackage{tikz-cd}
\usepackage[utf8x]{inputenc}
\usepackage{enumerate}
\usepackage[english]{babel}
\usepackage{esint}
\usepackage{hyperref}
\usepackage{bm}
\usepackage{bbm}
\usepackage[mathscr]{eucal}

\theoremstyle{plain}
\newtheorem{theorem}{Theorem}[section]
\newtheorem{lemma}[theorem]{Lemma}

\newtheorem{proposition}[theorem]{Proposition}
\theoremstyle{definition}

\theoremstyle{remark}

\newtheorem{remark}[theorem]{Remark}

\numberwithin{equation}{section}

\definecolor{falured}{rgb}{0.5, 0.09, 0.09}
\definecolor{pinegreen}{rgb}{0.0, 0.47, 0.44}
\definecolor{denim}{rgb}{0.08, 0.38, 0.74}

\def\softd{{\leavevmode\setbox1=\hbox{d}%
		\hbox to 1.05\wd1{d\kern-0.4ex{\char039}\hss}}}

\allowdisplaybreaks[1]

\makeatletter
\def\@settitle{\begin{center}%
  \baselineskip14\p@\relax
    \huge
  \@title
  \end{center}%
}
\makeatother

\hypersetup{colorlinks=true, linkcolor=blue, citecolor=red, urlcolor=blue}
\usepackage[margin=2.4cm]{geometry}

\def\bq{\begin{equation}}
\def\eq{\end{equation}}
\def\bqy{\begin{eqnarray}}
\def\eqy{\end{eqnarray}}

\def\bal#1\eal{\begin{align}#1\end{align}}

\def\bfA{\mathbf{A}}

\def\bfH{\mathbf{H}}
\def\bfL{\mathbf{L}}
\def\bfV{\mathbf{V}}

\def\bfv{\mathbf{v}}
\def\bfw{\mathbf{w}}
\def\bfu{\mathbf{u}}

\def\bfn{\mathbf{n}}
\def \l {\langle}
\def \r {\rangle}

\def\md{\mathrm{d}}

\def\D{\mathbb{D}}

\def\bq{\begin{equation}}
\def\eq{\end{equation}}
\def\bqy{\begin{eqnarray}}
\def\eqy{\end{eqnarray}}

\def\bal#1\eal{\begin{align}#1\end{align}}

\def\4tensLa{\bar{\bar{\Lambda}}}

\def\na{\nabla}

\def\Om{\Omega}
\def\ph{\phi}

\def\p{\partial}
\def\na{\nabla}

\def\nn{\nonumber}

\begin{document}
\title[Incompressible NSCH system with density-weighted free energy]{Incompressible Navier-Stokes/Cahn-Hilliard system with 
density-weighted free energy: global weak solutions}

\author[Andrea Giorgini, Azeddine Zaidni]{Andrea Giorgini {\small and} Azeddine Zaidni}

\address{Politecnico di Milano\\
Dipartimento di Matematica\\
Via E. Bonardi 9, I-20133 Milano, Italy\\
\href{mailto:andrea.giorgini@polimi.it}{andrea.giorgini@polimi.it},
}
\address{University Mohammed VI Polytechnic\\
College of Computing\\
Lot 660, Ben Guerir 43150, Morocco\\
\href{mailto:azeddine.zaidni@um6p.ma}{azeddine.zaidni@um6p.ma},
}

\begin{abstract}
We consider a Navier--Stokes/Cahn--Hilliard system describing the evolution of a nonhomogeneous incompressible binary fluid mixture. The model is based on the free energy proposed by Lowengrub and Truskinovsky, where both the interfacial gradient term and the logarithmic double-well potential are weighted by the density. We establish the existence of global weak solutions in three-dimensional bounded domains for initial data with finite energy.
\end{abstract}

\maketitle

\setcounter{tocdepth}{1}
\tableofcontents

\section{Introduction}

The motion of two immiscible fluids is governed by the mutual coupling between the bulk flow and the interface separating them: the flow transports and deforms the interface, while capillary forces, in turn, act on the flow. As the system evolves, droplets may also undergo coalescence and breakup. In a sharp-interface description, such topological events correspond to  singularities of the free boundary. Diffuse-interface models adopt a different modelling approach: the two fluids are allowed to mix within a layer of small but positive thickness, where their composition is described by an order parameter $\phi$ that varies smoothly across the layer. The surface tension is then expressed through a distributed stress localized in the interfacial region.
Among the various diffuse-interface models proposed in the literature, we focus on thermodynamically consistent Navier--Stokes/Cahn--Hilliard (NSCH) systems for two-phase flows.

\subsection{Literature review}
Over the past decades, the modelling and mathematical theory of NSCH systems have developed along several directions, which differ in the assumptions on the density of the mixture, in the definition of the mixture velocity, and in the form of the free energy. In the classical incompressible setting with matched densities, the total density of the mixture is constant, and the resulting system is usually referred to as Model~H \cite{HH77} (see also \cite{GPV96, LS03} for its derivation). Its mathematical analysis is by now well established; see, for instance, \cite{AbelsARMA, Boyer1999, GG10, GGM16, GMT19}.
The free energy associated with this model is the Ginzburg--Landau functional
\begin{equation}
\label{GL}
E_{\rm free}(\phi) = \int_\Omega \frac12 |\nabla \phi|^2 + \Psi(\phi) \, \md x,
\end{equation}
where the gradient term accounts for the interfacial energy, while $\Psi$ is the bulk free-energy density.

\smallskip

When the two components have different constant densities (unmatched densities), the density of the mixture is a function of the order parameter, namely $\rho=\rho(\phi)$, where $\phi$ represents the difference of either the volume fractions or the mass fractions of the two components. The structure of the model is then determined by the choice of the mixture velocity.
If the velocity is volume-averaged, then it is solenoidal. Models of this type were proposed in \cite{AGG12, Boyer02, DSS07}. If the velocity is mass-averaged, then it is in general not solenoidal, and the models are called quasi-incompressible. They were first proposed in \cite{LT1998}, and later in \cite{ADGK, SSBZ2017}. A unified derivation of both classes can be found in \cite{tE25, tEZAS23}.
Concerning the mathematical analysis, we refer to \cite{ADG13-a, ADG13-b, AGG24, GLW26, Gio21, GP2025} (see also \cite{AGP2024, Fri21, GGW19}) for the volume-averaged case, and to \cite{AbelsCMP, Abe12, FFHL2026, FFLW2026} for the quasi-incompressible one. In most of these works, the free energy is of Ginzburg--Landau type \eqref{GL}.

\smallskip

A further class of models concerns compressible mixtures, in which the density is an independent state variable. In \cite{LT1998}, Lowengrub and Truskinovsky derived a compressible NSCH model whose free-energy functional takes the form
\begin{equation}
\label{LT-energy}
E_{\rm free}(\rho, \phi) = \int_\Omega \rho \left( \frac12 |\nabla \phi|^2 + \Psi(\rho,\phi) \right) \, \md x.
\end{equation}
For this model, local existence and uniqueness of strong solutions in the $L^p$-setting were established in \cite{KZ15}. A related compressible NSCH system was proposed by Abels and Feireisl in \cite{AF08}, where the free-energy functional is given by
\begin{equation}
\label{E-free-AF}
E_{\rm free}(\rho, \phi) = \int_\Omega \frac12 |\nabla \phi|^2 + \rho \Psi(\rho, \phi) \, \md x.
\end{equation}
In the same work, the authors proved the existence of global weak solutions in three spatial dimensions (see also \cite{CherfilsEtAl} for dynamic boundary conditions). The existence result was subsequently extended in \cite{BG25} to a logarithmic Flory--Huggins potential. Other compressible phase-field models have been studied in \cite{FPRS10, FK17}. 
However, the existence of global weak solutions for compressible NSCH systems with density-weighted interfacial energy, as in \eqref{LT-energy}, still remains an open problem.

\smallskip

In nonhomogeneous incompressible mixtures, the density is treated as an independent variable and evolves according to a transport equation with a divergence-free velocity field, as in the classical nonhomogeneous Navier--Stokes equations (see, for instance, \cite{DM2019, Kim87, LS78, PLLIONS, Sim90}).
For the NSCH system with the free-energy functional \eqref{E-free-AF}, derived in \cite{HeidaMalekRajagopal}, the first author and Temam established in \cite{GT20} the existence of global weak solutions in two and three dimensions, for both Landau and Flory--Huggins potentials. They also proved the existence of global strong solutions in two dimensions and local strong solutions in three dimensions for the Landau potential. The uniqueness of strong solutions was subsequently addressed in two dimensions in \cite{GNTT}, under an additional smoothness assumption on the initial density, and in three dimensions in \cite{JWX}, without further assumptions on the initial data, by means of time-weighted estimates and a Lagrangian approach. 
In three dimensions, the global existence and time decay of strong solutions were established in \cite{RLG24} for sufficiently small initial data.
Finally, the existence of global weak solutions in the anisotropic setting was studied in \cite{ZBB}.

To the best of our knowledge, the case of the density-weighted interfacial energy, as in \eqref{LT-energy}, has not yet been addressed in this setting. This is the aim of the present paper.

\subsection{The model}
We consider the free-energy functional (cf. \cite{LT1998, ZMB24})
\begin{equation}
\label{free-energy}
E_{\rm free}(\rho, \phi) = \int_\Omega \rho \left( \frac12 |\nabla \phi|^2 + \Psi(\phi) \right) \, \md x.
\end{equation}
The corresponding nonhomogeneous incompressible NSCH system reads
\bal
\partial_t\rho + \bfu\cdot\nabla\rho &= 0,
\label{E-I1}\\
\rho\partial_t\bfu+\rho(\bfu\cdot\nabla)\bfu
-\operatorname{div}\bigl(\nu(\phi)\mathbb{D}(\bfu)\bigr)
+\nabla\pi
&=
-\operatorname{div}
\bigl(\rho\nabla\phi\otimes\nabla\phi\bigr),
\label{E-I2}\\
\operatorname{div}\bfu & =0,
\label{E-I3}\\
\rho\partial_t\phi+\rho\bfu\cdot\nabla\phi
&=
\operatorname{div}\bigl(m(\phi)\nabla\mu\bigr),
\label{E-I4}\\
\rho \mu
&=
-\operatorname{div}(\rho\nabla\phi)
+ \rho \Psi'(\phi)
\label{E-I5}
\eal
which is posed in $\Omega \times (0,T)$, where $\Omega \subset \mathbb{R}^3$ is a bounded domain and $T>0$. The system is supplemented with the boundary conditions
\bal
\bfu=0,
\quad
\partial_{\bfn}\phi=m(\phi)\partial_{\bfn}\mu=0
\quad \text{on }\partial\Omega\times(0,T),
\label{BC}\
\eal
and initial conditions
\bal
\rho|_{t=0}=\rho_0,
\quad
\bfu|_{t=0}=\bfu_0,
\quad
\phi|_{t=0}=\phi_0
\quad \text{in }\Omega.
\label{IC}
\eal
Here $\rho$ denotes the density of the mixture, $\bfu$ the velocity, $\pi$ the pressure, $\phi$ the concentration (mass fraction difference) and $\mu$ the chemical potential. The functions $\nu(\phi)$ and $m(\phi)$ are the viscosity and the mobility, and
$\mathbb{D}(\bfu)= \frac12 \left(\nabla\bfu+\nabla\bfu^{T}\right)$ is the symmetric strain-rate tensor. We consider the physically relevant logarithmic potential
\begin{equation}
\Psi(s)
=
F(s)-\frac{\theta_0}{2}s^2
=
\frac{\theta}{2}
\Big[
(1+s)\ln(1+s)
+
(1-s)\ln(1-s)
\Big]
-
\frac{\theta_0}{2}s^2,
\quad s\in[-1,1],
\label{log_potential}
\end{equation}
where $0 < \theta <\theta_0$ are given constants.
Note that smooth solutions to \eqref{E-I1}--\eqref{E-I5} subject to \eqref{BC}--\eqref{IC} conserve the total mass and the relative mass, namely
\begin{equation}
\label{CM}
\int_\Omega \rho(t) \, \md x=\int_\Omega \rho_0 \, \md x,
\quad
\int_\Omega (\rho \phi)(t) \, \md x=\int_\Omega \rho_0 \phi_0 \, \md x,
\quad \forall \, t \in [0,T],
\end{equation}
and satisfy the energy balance (see Section \ref{Energy balance} below)
\bq
\label{energy-equation}
E(\rho(t),\bfu(t), \phi(t)) + \int_0^t \!\!\int_{\Omega}\nu(\phi)|\mathbb{D}(\bfu)|^2 + m(\phi)|\nabla \mu|^2 \, \md x \, \md s = E(\rho_0,\bfu_0, \phi_0),
\quad \forall \, t \in [0,T],
\eq
where the total energy of the system is
\bq
E(\rho,\bfu, \phi)=  E_{\rm kin}(\rho, \bfu)+ E_{\rm free}(\rho, \phi)=
\int_{\Omega} \frac{1}{2}\rho |\bfu|^2 +  \frac{1}{2}\rho |\nabla\phi|^2  + \rho \Psi(\phi) \, \md x.
\eq

Compared with the nonhomogeneous NSCH system studied in \cite{GT20}, the density-weighted free energy \eqref{free-energy} gives rise to a major structural difficulty, namely the lack of second-order spatial regularity for $\phi$ at the level of weak solutions. This difficulty stems from the fact that the transport equation \eqref{E-I1} provides no control of the spatial derivatives of $\rho$ for weak solutions (see, for instance, \cite{PLLIONS}). Hence, the chemical potential is defined through the elliptic operator $-\operatorname{div}(\rho \nabla \cdot)$, whose coefficient $\rho$ is merely bounded, assuming only that the initial density is bounded. Consequently, unlike in \cite{AbelsARMA, GT20}, no $H^2$-estimate for $\phi$ is available. In turn, the Korteweg-type stress $\rho \nabla \phi \otimes \nabla \phi$ in \eqref{E-I2} is a priori controlled only in $L^\infty(0,T;L^1(\Omega; \mathbb{R}^{3\times 3}))$. Passing to the limit in this quadratic term therefore requires strong convergence of $\nabla \phi$, which can not be obtained through compactness in higher-order Sobolev spaces.

\noindent
\subsection{Main result and strategy.}
The main result of this work (Theorem \ref{MAIN RESULT}) is the existence of global weak solutions to \eqref{E-I1}--\eqref{E-I5}, subject to \eqref{BC}--\eqref{IC}, with the logarithmic potential \eqref{log_potential}, in bounded smooth domains in three dimensions, for general initial data with finite energy, density bounded away from zero, and $\phi_0$ taking values in $[-1,1]$. The solutions satisfy $\phi(x,t) \in (-1,1)$ almost everywhere. 
This appears to be the first global existence result for a nonhomogeneous incompressible NSCH system with density-weighted interfacial energy.

\medskip

The strategy of the proof can be summarized as follows.

\smallskip

\noindent
\emph{1. A structure-preserving regularization.} We approximate the logarithmic potential by smooth potentials with quadratic growth and regularize the transport velocity through the Stokes resolvent, $\bfv_k = \left( \mathrm{I} + \frac{1}{k}\bfA\right)^{-1} \bfu$, which is used to transport both the density and the concentration. We also regularize the capillary forcing in the momentum equation by exploiting the same self-adjoint operator. The resulting approximated problem is given by \eqref{EA-I1}--\eqref{EA-I5}.

These regularizations yield a transport velocity $\bfv_k \in L^2(0,T;W^{1,\infty}(\Omega;\mathbb{R}^3))$ and, consequently, $\nabla \rho_k \in L^\infty(\Omega \times (0,T); \mathbb{R}^3)$ at the approximate level, while preserving the energy identity of the original system (cf. \eqref{energy-equation}). The existence of solutions $(\rho_k, \mathbf u_k, \phi_k, \mu_k)$ to the system \eqref{EA-I1}--\eqref{EA-I5} is established by passing to the limit in a semi-Galerkin approximation. More precisely, we construct solutions $(\rho_m, \mathbf u_m, \phi_m, \mu_m)$ through a Schauder fixed-point argument, where the density is determined by the method of characteristics, while the remaining unknowns are obtained in finite-dimensional spaces.

\smallskip

\noindent
\emph{2. Density-weighted estimates.}
The energy estimates alone are insufficient to pass to the limit in the approximation scheme, owing to the presence of nonlinear coupling terms. Then,
adapting the strategy developed in \cite{BG25}, we exploit the conservation of mass \eqref{CM} and the structure of \eqref{EA-I5} to obtain a uniform estimate of the average of $\rho_k |F_k'(\phi_k)|$, which in turn yields a uniform control of the average of $\rho_k \mu_k$. This allows us to establish $\mu_k \in L^2(0,T;H^1(\Omega))$ and $F_k'(\phi_k) \in L^2(0,T;L^2(\Omega))$, with norms bounded uniformly with respect to the approximation parameter $k$.

Moreover, since $\rho_k$ is uniformly bounded but has no uniform spatial regularity, we can not rely on standard elliptic regularity to obtain an $H^2$-estimate for $\phi_k$. Instead, we resort to a Meyers-type estimate \cite{Mey63,Groger89}, which yields a uniform control of $\phi_k$
in $L^2(0,T;W^{1,p}(\Omega))$ for some $p>2$. This additional regularity improves the integrability of the capillary stress and enlarges the class of test functions in the momentum equation (see Remark \ref{rem:test}).

\smallskip

\noindent
\emph{3. Strong convergence.} The strong convergence of the density follows from the DiPerna--Lions theory of renormalized solutions \cite{DL89}, and that of the velocity from the compactness argument of Lions for nonhomogeneous fluids \cite{PLLIONS} (see also \cite{ADG13-b}). The key step for the Korteweg stress is the strong convergence of $\nabla \phi_k$ in $L^2(0,T;L^2(\Omega; \mathbb{R}^3))$. This is obtained by
following an argument in \cite{AF08}, in the spirit of the classical energy (Minty-type) arguments for elliptic problems, which exploits the structure of the elliptic equation for the chemical potential. This argument completely avoids any control of $\nabla \rho_k$ and of second-order derivatives of $\phi_k$ in the limit.

\smallskip

Finally, we point out that our assumption on the initial data is weaker than the one in \cite{GT20}, where it is required that
$$
-1<\frac{\overline{\rho_0\phi_0}}{\rho_*}<1, \qquad \text{that is,}\qquad
\left|\int_\Omega \rho_0\phi_0 \, \md x\right|<\rho_*|\Omega|.
$$
In the present work, we only assume that (cf. Theorem \ref{MAIN RESULT} below)
$$
-1<M_r<1, \quad \text{that is,}\quad
\left|\int_\Omega \rho_0\phi_0 \, \md x\right|<\int_\Omega\rho_0 \, \md x .
$$
Since $\int_\Omega\rho_0 \, \md x\ge\rho_*|\Omega|$, the latter condition is implied by the former, and the gap between them grows with the density ratio $\rho^*/\rho_*$. In fact, our assumption is optimal: given $|\phi_0|\le1$ and $\rho_0>0$ a.e. in $\Omega$, the equality $M_r=\pm1$ holds if and only if $\phi_0\equiv\pm1$ a.e. in $\Omega$, that is, if the mixture initially consists of a single pure phase. Our analysis can be easily extended to the simpler model considered in \cite{GT20}.

\section{Energy balance}\label{Energy balance}

We derive the energy balance associated with the system \eqref{E-I1}--\eqref{E-I5} subject to \eqref{BC}--\eqref{IC}. Let us assume that $(\rho,\bfu, \phi, \mu)$ is a smooth solution. Multiplying \eqref{E-I2} by $\bfu$, integrating over $\Omega$, and exploiting both \eqref{E-I1} and \eqref{BC}, we find
\bq
\frac{1}{2}\frac{ \md}{ \md t}\int_{\Omega} \rho |\bfu|^2 \, \md x 
+ \int_{\Omega}\nu(\phi)|\mathbb{D}(\bfu)|^2 \, \md x 
= \int_{\Omega} - \operatorname{div}(\rho \nabla\phi\otimes\nabla\phi)\cdot\bfu \, \md x.
\eq
A direct computation yields
\bal
\operatorname{div} (\rho \nabla\phi\otimes\nabla\phi)
&= \operatorname{div}(\rho\nabla\phi) \nabla\phi  + \rho\nabla\left(\frac{1}{2}|\nabla\phi|^2\right).
\label{formuladiv}
\eal
In light of \eqref{E-I5}, we deduce that
\begin{align}
-\operatorname{div} (\rho \nabla\phi\otimes\nabla\phi)
&=\rho \mu \nabla\phi- \rho \nabla \Psi(\phi) -  \rho\nabla\left(\frac{1}{2}|\nabla\phi|^2\right).
\label{formula-rhs}
\end{align}
Therefore, we obtain
\bq
\begin{aligned}
\frac{1}{2}\frac{ \md}{ \md t}\int_{\Omega} \rho |\bfu|^2 \, \md x &+ \int_{\Omega}\nu(\phi)|\mathbb{D}(\bfu)|^2 \, \md x=\int_{\Omega} \rho \mu \bfu\cdot\nabla\phi- \rho \bfu\cdot\nabla \Psi(\phi) - \rho\bfu\cdot\nabla\left(\frac{1}{2}|\nabla\phi|^2\right) \, \md x.\label{Kin}
\end{aligned}
\eq

Next, multiplying \eqref{E-I5} by $\partial_t \phi$ and integrating over $\Omega$, we have
\bq
\begin{aligned}
\int_{\Omega} \rho\mu \, \partial_t\phi \, \md x
 & =- \int_{\Omega} \operatorname{div}(\rho\nabla\phi) \, \partial_t \phi \, \md x+ \int_{\Omega}\rho \Psi^{\prime}(\phi)\partial_t\phi \, \md x\\
& =\int_{\Omega} \rho \nabla\phi \cdot \nabla(\partial_t\phi) \, \md x + \int_{\Omega} \rho \Psi^{\prime}(\phi) \partial_t \phi \, \md x
\\
&= \frac{\md}{\md t}\int_{\Omega} \frac{1}{2}\rho|\nabla\phi|^2 + \rho \Psi(\phi) \, \md x - \int_{\Omega} \left( \frac{1}{2}|\nabla\phi|^2 + \Psi(\phi) \right) \partial_t\rho \, \md x.
\end{aligned}\label{intern}
\eq
Here we have used the homogeneous Neumann boundary condition for $\phi$. Then, multiplying \eqref{E-I4} by $\mu$, integrating over $\Omega$, and using the Neumann boundary condition for $\mu$, we get
\bq
\int_{\Omega} \rho \mu \partial_t \phi \, \md x 
+ \int_{\Omega} \rho \mu  \bfu \cdot \nabla \phi \, \md x 
+ \int_{\Omega} m(\phi)|\nabla\mu|^2 \, \md x  = 0. \label{diff}
\eq

Finally, collecting \eqref{Kin}, \eqref{intern} and \eqref{diff} together, and exploiting \eqref{E-I1}, we end up with the following differential equation
\bq
\begin{aligned}
\frac{ \md}{ \md t}\int_{\Omega} \left( \frac{1}{2}\rho |\bfu|^2 +  \frac{1}{2}\rho |\nabla\phi|^2  + \rho \Psi(\phi)\right) \, \md x + \int_{\Omega}\nu(\phi)|\mathbb{D}(\bfu)|^2 + m(\phi)|\nabla \mu|^2 \, \md x  = 0.
\end{aligned}
\eq
The latter entails the energy equation \eqref{energy-equation} after integration in time.

\section{Main result}
\label{Main Results}

Let us now state the main result of this work. We refer the reader to the Section \ref{Func-set} for the notation.

\begin{theorem}
\label{MAIN RESULT}
Let $\Omega$ be a bounded domain of class $C^3$ in $\mathbb{R}^3$ and let $T$ be a positive time. Let $\nu$, $m$ be two continuous functions on $\mathbb{R}$ such that
\begin{equation}
\label{Ass-num}
0< \nu_\ast \leq \nu(s) \leq \nu^\ast, \quad
0< m_\ast \leq m(s) \leq m^\ast, \quad
\forall \, s \in \mathbb{R},
\end{equation}
where $ \nu_\ast$, $ \nu^\ast$,  $m_\ast$ and $m^\ast$ are positive constants.
Assume that
$$
\rho_0 \in L^\infty(\Omega), \quad
\bfu_0 \in \bfL_\sigma^2(\Omega), \quad
\phi_0 \in H^1(\Omega)\cap L^\infty(\Omega)
$$
are such that
\begin{equation}
\label{IC-assumption}
0 < \rho_\ast \leq \rho_0(x) \leq \rho^\ast,
\quad
-1  \leq \phi_0(x) \leq 1,
\quad \text{a.e. in } \Omega,
\end{equation}
and
\begin{equation}
\label{IC-assumption2}
M_r= \frac{M_c}{M}=\frac{\displaystyle \int_{\Omega} \rho_0 \phi_0 \, \md x}{\displaystyle \int_{\Omega} \rho_0 \, \md x} \in (-1,1).
\end{equation}
Then, there exists a weak solution $(\rho,\bfu,\phi,\mu)$ to system \eqref{E-I1}--\eqref{E-I5} subject to \eqref{BC}--\eqref{IC} in the following sense:
\medskip

\begin{enumerate}
\item[(i)] The solution $(\rho,\bfu,\phi,\mu)$ satisfies
\begin{align}\label{rho_sens}
\rho &\in C([0,T];L^r(\Omega))
\cap L^\infty(\Omega \times (0,T))
\cap W^{1,\infty}(0,T;H^{-1}(\Omega)),
\\[1ex]
\bfu &\in  L^\infty(0,T;\bfL_{\sigma}^2(\Omega))
\cap L^2(0,T;\bfH_{0,\sigma}^1(\Omega)),
\\[1ex]
\phi &\in L^\infty(0,T;H^1(\Omega))
\cap L^2(0,T;W^{1,p}(\Omega))
\cap B^{1/4}_{\infty,\infty}(0,T;L^2(\Omega)),
\\[1ex]
\mu &\in L^2(0,T;H^1(\Omega)), \quad F'(\phi)\in L^2(0,T;L^2(\Omega))
\end{align}
for any $r \in [1,\infty)$, and some $p \in (2,3)$.
In addition,
\begin{equation}
\rho_* \leq \rho(x,t) \leq \rho^*, \quad
-1< \phi(x,t) <1
\quad \text{a.e. in } \Omega \times (0,T).
\end{equation}

\item[(ii)] The system  \eqref{E-I1}--\eqref{E-I5} is satisfied as follows:
\begin{equation}
\label{transport_weak}
\int_0^T\!\! \int_\Omega \rho \partial_t \psi \, \md x \, \md t
+
\int_0^T \!\!\int_\Omega \rho \bfu \cdot \nabla \psi \, \md x \, \md t
=0
\end{equation}
for all $\psi \in C_c^\infty(\Omega \times (0,T));$
\begin{align}
\label{momentum_weak}
&-
\int_0^T \!\!\int_\Omega \rho \bfu \cdot \partial_t \bfw \, \md x \, \md t
-
\int_0^T \!\!\int_\Omega \rho \bfu \otimes \bfu : \nabla \bfw \, \md x \, \md t
+
\int_0^T\!\! \int_\Omega \nu(\phi) \mathbb{D}(\bfu) : \nabla \bfw \, \md x \, \md t
\nonumber
\\
&\quad
=
\int_\Omega \rho_0 \bfu_0 \cdot \bfw(0) \, \md x
+
\int_0^T\!\! \int_\Omega \rho \nabla \phi \otimes \nabla \phi : \nabla \bfw \, \md x \, \md t
\end{align}
for all $\bfw \in C_c^1([0,T);D(\bfA^{3/2}))$;
\begin{align}
\label{concentration_weak}
&-
\int_0^T \!\!\int_\Omega \rho \phi \partial_t w \, \md x \, \md t
-
\int_0^T \!\!\int_\Omega \rho \bfu \phi \cdot \nabla w \, \md x \, \md t
+
\int_0^T \!\!\int_\Omega m(\phi) \nabla \mu \cdot \nabla w \, \md x \, \md t
\nonumber
\\
&\quad =
\int_\Omega \rho_0 \phi_0 w(0) \, \md x
\end{align}
for all $w \in C_c^1([0,T);H^1(\Omega));$
\begin{equation}
\label{chemical_weak}
\int_\Omega \rho \nabla \phi \cdot \nabla v \, \md x
+ \int_\Omega \left( \rho F^{\prime}(\phi) - \theta_0 \rho \phi\right) v \, \md x
= \int_\Omega \rho \mu v \, \md x,
\end{equation}
for any $v \in H^1(\Omega)$, almost everywhere in $(0,T)$.

\smallskip

\item[(iii)] The solution satisfies $\phi\in C([0,T];L^2(\Omega))\cap C_w([0,T];H^1(\Omega))$, $\mathbb{P}_\sigma(\rho \bfu)\in C_w([0,T];\bfL^2_\sigma(\Omega))$, and the initial data are attained in the sense that
$$
\rho(0)=\rho_0,\quad \phi(0)=\phi_0,\quad \mathbb{P}_\sigma(\rho \bfu)(0)=\mathbb{P}_\sigma(\rho_0 \bfu_0).
$$


\item[(iv)] The conservation of total mass and of mass of fluids difference
holds as follows
\begin{equation}
\label{mass cons-final}
\int_\Omega \rho(t) \, \md x
=
\int_\Omega \rho_0 \, \md x,
\quad
\int_\Omega \rho(t)\phi(t) \, \md x
=
\int_\Omega \rho_0\phi_0 \, \md x,
\quad \forall \, t\in[0,T].
\end{equation}

\item[(v)] The energy inequality
\begin{equation}
\label{en-ineq-final}
E(\rho(t),\bfu(t),\phi(t))
+
\int_0^t \!\!\int_\Omega
\left(
\nu(\phi)|\mathbb{D}(\bfu)|^2 + m(\phi)|\nabla \mu|^2
\right)
\, \md x \, \md \tau
\leq
E(\rho_0,\bfu_0,\phi_0)
\end{equation}
holds for almost any $t\in[0,T]$.
\end{enumerate}
\end{theorem}

\begin{remark}[Integrability of the capillary stress and admissible test functions]
\label{rem:test}
Let $p\in(2,3)$ be the exponent given by Theorem~\ref{MAIN RESULT}. Since
$\nabla\phi\in L^\infty(0,T;L^2(\Omega; \mathbb{R}^3))\cap L^2(0,T;L^p(\Omega; \mathbb{R}^3))$,
interpolation in Lebesgue spaces yields, for every $\vartheta\in[0,1]$,
\begin{equation}
\label{interp}
\nabla\phi\in L^{\frac{2}{\vartheta}}\big(0,T; L^{s_\vartheta}(\Omega; \mathbb{R}^3)\big),
\qquad
\frac{1}{s_\vartheta}=\frac{1-\vartheta}{2}+\frac{\vartheta}{p}.
\end{equation}
Since $\rho\in L^\infty(\Omega\times(0,T))$, the capillary stress satisfies
\begin{equation}
\label{korteweg}
\rho\nabla\phi\otimes\nabla\phi\in L^{\frac{1}{\vartheta}}\Big(0,T;L^{\frac{s_\vartheta}{2}}(\Omega; \mathbb{R}^{3\times 3})\Big),
\qquad
\frac{s_\vartheta}{2}=\frac{p}{p(1-\vartheta)+2\vartheta}.
\end{equation}
For $\vartheta=1$, this implies that $\rho\nabla\phi\otimes\nabla\phi\in L^1(0,T;L^{p/2}(\Omega; \mathbb{R}^{3\times 3}))$.
The dual exponent of $p/2$ is
$$
r:=\frac{p}{p-2}\in(3,\infty).
$$
As a consequence, the class of test functions in the weak momentum equation \eqref{momentum_weak} can be enlarged: \eqref{momentum_weak} holds for all $\mathbf{w}\in C^1_c([0,T); \mathbf{W}^{1,r}_{0,\sigma}(\Omega))$, and not only for $\mathbf{w}\in C^1_c([0,T);D(\mathbf{A}^{3/2}))$. Indeed, all the terms in \eqref{momentum_weak} are well defined for such $\mathbf{w}$ and the claimed identity follows by density.
\end{remark}

\section{Functional setting}
\label{Func-set}

Throughout the paper, $\Omega \subset \mathbb{R}^3$ denotes a bounded domain of class $C^3$ with boundary $\partial\Omega$. Let $X$ be a Banach space. We denote by $X'$ its dual space and by
$\langle \cdot,\cdot\rangle$ the duality pairing between $X'$ and $X$.
The scalar product and norm in $L^2(\Omega)$ are denoted by
$(\cdot,\cdot)$ and $\|\cdot\|_{L^2(\Omega)}$, respectively. For $k\in\mathbb N$ and $1\leq p\leq \infty$, we denote by
$W^{k,p}(\Omega)$ the Sobolev space of real-valued functions $u: \Omega \to \mathbb{R}$ endowed with norm
$\|\cdot\|_{W^{k,p}(\Omega)}$.
In the particular case $p=2$, we set
$H^k(\Omega):=W^{k,2}(\Omega)$.
We denote by $H^{-1}(\Omega)$ the dual space of $H_0^1(\Omega)$. For any $u\in L^1(\Omega)$, we define its spatial average by
$$
\overline{u}
=
\frac{1}{|\Omega|}
\int_\Omega u \, \md x.
$$
For vector fields $\mathbf{u}:\Omega\to\mathbbm{R}^3$, the corresponding Sobolev spaces are denoted by $W^{k,p}(\Omega;\mathbbm{R}^3)$, where $k\in\mathbb{N}$ and $1\leq p\leq\infty$. For simplicity, we use the notation $\|\cdot\|_{W^{k,p}(\Omega)}$ for their norms, as in the scalar case. The same convention will also be used for Sobolev spaces of matrix-valued functions.

We introduce the divergence-free spaces
$$
\bfL_\sigma^2(\Omega)
=
\overline{
\left\{
\bfu\in C_c^\infty(\Omega; \mathbb{R}^3):
\operatorname{div}\bfu=0
\right\}
}^{\,L^2(\Omega; \mathbb{R}^3)},
$$
and
$$
\bfH_{0,\sigma}^1(\Omega)
=
\overline{
\left\{
\bfu\in C_c^\infty(\Omega; \mathbb{R}^3):
\operatorname{div}\bfu=0
\right\}
}^{\,H_0^1(\Omega; \mathbb{R}^3)}.
$$
More generally, for $1<r<\infty$, we set
$$
\mathbf{W}^{1,r}_{0,\sigma}(\Omega)
=\overline{\left\{\bfu\in C_c^\infty(\Omega; \mathbb{R}^3):\ \operatorname{div}\bfu=0\right\}}^{\,W^{1,r}(\Omega; \mathbb{R}^3)},
$$
so that $\bfH^1_{0,\sigma}(\Omega)=\mathbf{W}^{1,2}_{0,\sigma}(\Omega)$. Since $\Omega$ is bounded and Lipschitz, $\mathbf{W}^{1,r}_{0,\sigma}(\Omega)=\{\bfu\in W^{1,r}_0(\Omega;\mathbb{R}^3):\ \operatorname{div}\bfu=0\}$ (see, e.g., \cite[Chapter III]{Galdi11}).
The space $\bfH_{0,\sigma}^1(\Omega)$ is endowed with inner product and corresponding norm
$$
(\bfu,\bfv)_{\bfH_{0,\sigma}^1(\Omega)}
=
(\nabla\bfu,\nabla\bfv),
\quad
\|\bfu\|_{\bfH_{0,\sigma}^1(\Omega)}
=
\|\nabla\bfu\|_{L^2(\Omega)}.
$$
We denote by $(\bfH_{0,\sigma}^1(\Omega))'$ the dual space of
$\bfH_{0,\sigma}^1(\Omega)$. We recall that the Korn's inequality
entails
\begin{equation}
\label{KORN}
\|\nabla\bfu\|_{L^2(\Omega)} \leq \sqrt2\| \D(\bfu)\|_{L^2(\Omega)} \leq \sqrt2 \| \nabla \bfu\|_{L^2(\Omega)},
\quad \forall \, \bfu \in \bfH_{0,\sigma}^1(\Omega).
\end{equation}
Let
$$
\mathbb{P}_\sigma : L^2(\Omega;\mathbb{R}^3)\rightarrow \bfL_\sigma^2(\Omega)
$$
be the Leray projector onto the divergence-free subspace.
We define the Stokes operator
$\bfA=- \mathbb{P}_\sigma (\Delta)$,
with domain
$$
D(\bfA)
=
H^2(\Omega;\mathbb{R}^3) \cap\bfH_{0,\sigma}^1(\Omega).
$$
It is well known that $\bfA$ is a positive self-adjoint operator on
$\bfL_\sigma^2(\Omega)$ with compact inverse.
Consequently, for every $r\in\mathbb{R}$, the fractional powers
$\bfA^{r/2}$ are well defined and generate a scale of Hilbert spaces
$D(\bfA^{r/2})$ endowed with inner products and norms
\[
\l \bfu,\bfv\r_r
=
\left(
\bfA^{r/2}\bfu,
\bfA^{r/2}\bfv
\right),
\quad
\|\bfu\|_r
=
\|\bfA^{r/2}\bfu\|_{L^2(\Omega)}.
\]
We recall that for $r> 0$, $D(\bfA^{-r/2})=\left( D(\bfA^{r/2})\right)'$.
In particular,
$$
D(\bfA^{-1/2})
=
(\bfH_{0,\sigma}^1(\Omega))',
\quad
D(\bfA^0)
=
\bfL_\sigma^2(\Omega),
\quad
D(\bfA^{1/2})
=
\bfH_{0,\sigma}^1(\Omega).
$$
Moreover (see, e.g., \cite{BF2013}),
$$
D(\bfA^{r/2})
=
\bfH_{0,\sigma}^1(\Omega)\cap H^r(\Omega;\mathbb{R}^3),
\quad
1\le r\le 2,
$$
while
\begin{equation}
\label{injDr}
D(\bfA^{r/2})
\hookrightarrow
\bfH_{0,\sigma}^1(\Omega)\cap H^r(\Omega;\mathbb{R}^3),
\quad
2<r\le 3.
\end{equation}

For $p\in[1,\infty]$ and an interval $I \subseteq [0,\infty)$, the Lebesgue space $L^p(I;X)$ is the set of all strongly measurable functions $p$-integrable/essentially bounded from $I$ to $X$.
The set of continuous functions $f: [0,T]\to X$ is denoted by $C([0,T];X)$, endowed with the supremum norm.
For $0<s<1$ and $1\le p\le \infty$,
we introduce the Besov spaces of functions $f \in L^p (I ; X)$ with finite norm
$$
\| f\|_{ B^s_{p,\infty}(I ;X)}=
\|f \|_{L^p (I ;X)} + \sup_{0<h\leq 1}h^{-s}\|\Delta_h f \|_{L^p (I_h ;X)},
$$
where $\Delta_h f (t) = f (t + h) -f (t)$ and $I_h = \{t \in I\,: \,t + h \in I\}$.
We recall that  $B^s_{\infty,\infty}(I;X)=C^s(I;X)$. The space $C_w(I;X)$ consists of all functions $f\in L^\infty (I;X)$ such that the map $t\in I \mapsto \l \phi, f(t)\r$ is continuous, for all $\phi \in X'$.

\subsection{Auxiliary results}
Let us report the following variant of the Poincar\'{e} inequality from \cite[Lemma 2.1]{AF08}.
    \begin{lemma} \label{Generalized Poincare}
    Let $\Omega \subset \mathbb{R}^3$ be a bounded Lipschitz domain. Assume that $\varrho$ is a non-negative function such that
    $$
    0<M=\int_\Omega \varrho \, \md x, \quad \int_{\Omega} \varrho^\gamma \, \md x\leq R, \quad \text{with} \quad \gamma >\frac65.
    $$
    Then, there exists a constant $C=C(\gamma, M, R, \Omega)$ such that
    $$
    \left\| f- \frac{1}{M} \int_\Omega \varrho f \, \md x \right\|_{L^1(\Omega)} \leq
    C\| \nabla f\|_{L^2(\Omega)}, \quad \forall \, f \in W^{1,2}(\Omega).
    $$
    \end{lemma}
Next, we report a result concerning the regularization properties of the Stokes operator.
\begin{lemma}[Stokes regularization]
\label{STOKES-reg}
For any integer $k\geq 1$ and $\bfu \in \bfL_{\sigma}^2(\Omega)$, we define a solenoidal field
$\bfv_k \in D(\mathbf{A})$ as
\bq
\bfv_k = \bfA_k^{-1} \bfu, \quad \text{where} \quad \bfA_k^{-1}=\left( \mathrm{I} + \frac{1}{k}\bfA \right)^{-1}, \label{EA-I0}
\eq
where $\mathrm{I}$ denotes the identity operator and $\bfA$ is the Stokes operator. Then, there exists $P_k \in H^1(\Omega)$ with $\overline{P_k}=0$ such that $(\bfv_{k},P_k)$ is the unique solution of the Stokes problem
\[
\begin{cases}
-\dfrac{1}{k}\Delta \bfv_{k} + \bfv_{k} + \nabla P_{k} = \bfu & \text{in } \Omega,\\[6pt]
\operatorname{div} \bfv_{k} = 0 & \text{in } \Omega,\\[6pt]
\bfv_{k} = \mathbf{0} & \text{on } \partial\Omega.
\end{cases}
\]
Furthermore, the following properties hold:
\begin{equation}
    \label{Stokes-est}
    \| \bfv_k \|_{D(\bfA^{r/2})}\leq
    \| \bfu \|_{D(\bfA^{r/2})}, \quad \forall \, r \geq 0.
    \end{equation}
and
\begin{equation}
    \label{Stokes-est-k}
    \| \bfv_k \|_{D(\bfA^{r/2+1})}\leq C_k
    \| \bfu \|_{D(\bfA^{r/2})}, \quad \forall \, r \geq 0.
    \end{equation}
Besides, let $\{ \bfu_k\}$ be bounded in $L^2(0,T;\bfH^1_{0,\sigma}(\Omega))$ and set $\bfv_k=\bfA_k^{-1} \bfu_k$.
Then, if $\bfu_k \rightharpoonup \bfu$ weakly in $L^2(0,T; \bfH^1_{0,\sigma}(\Omega))$, then $\bfv_k\rightharpoonup \bfu$ weakly in $L^2(0,T;\bfH^1_{0,\sigma}(\Omega))$; if, in addition, $\bfu_k\to \bfu$ strongly in $L^2(0,T;\bfL^2_\sigma(\Omega))$, then $\bfv_k\to \bfu$ strongly in $L^2(0,T;\bfL^2_\sigma(\Omega))$.
\end{lemma}
Then, we report the following version of the Aubin-Lions-Simon lemma (see, e.g., \cite{BF2013}).
\begin{lemma}
\label{Lions-Simon}
Let $X, Y, Z$ be three Banach spaces such that $X \subset Y \subset Z$.
Assume that $X \overset{c}{\hookrightarrow} Y$ and $Y \hookrightarrow Z$.
Then, for all $1 \leq q \leq \infty$ and $0 < \sigma < 1$, we have
\begin{equation*}
\begin{aligned}
&L^q(0,T;X) \cap B^{\sigma}_{q,\infty}(0,T;Z) \overset{c}{\hookrightarrow}  L^q(0,T;Y),
&& 1 \leq q < \infty,\\
&L^\infty([0,T];X) \cap B^{\sigma}_{\infty,\infty}(0,T;Z) \overset{c}{\hookrightarrow}  C([0,T];Y),
&& q = \infty.
\end{aligned}
\end{equation*}
\end{lemma}

\section{Regularized system and semi-Galerkin scheme}
\label{Regularized System and its Semi-Galerkin Scheme}
In this section, we regularize system \eqref{E-I1}--\eqref{E-I5} by approximating the logarithmic potential and regularizing the transport velocity via the Stokes operator. We then prove the existence of global weak solutions to the resulting system using a semi-Galerkin scheme.

\subsection{The regularized system}
For any $k \in \mathbb{N}$, we proceed as follows:
\begin{itemize}
\item[(i)] We consider the classical approximations of the logarithmic potential $\Psi$
\begin{equation}
\label{appoxpsik}
    \Psi_k(s) = F_k(s) - \frac{\theta_0}{2} s^2,
\end{equation}
where
	\begin{align}
		F_{k}(s):= \begin{cases}
			\displaystyle\sum_{j=0}^{2} \frac{1}{j!} F^{(j)}\left(1-\frac1k\right) \left[ s- \left(1-\frac1k\right)\right]^j &\mbox{for } s > 1-\frac1k,
            \\[10pt]
            F(s) &\mbox{for } -1+\frac1k \leq s \leq 1-\frac1k,
            \\
			\displaystyle\sum_{j=0}^{2} \frac{1}{j!} F^{(j)}\left(-1+\frac1k\right)
			\left[ s- \left(-1+\frac1k \right) \right]^j &\mbox{for }
            s < -1+\frac1k.
		\end{cases}
        \label{def_Fk}
	\end{align}
It is easily seen that $F_{k} \in C^2(\mathbb{R})$ is an even function for any $k\geq 1$; additionally, $F_{k}'$ converges uniformly to $F'$ in every compact set of $(-1,1)$ as $k \to \infty$. Furthermore, there exists $k_0 \in \mathbb{N}$ such that for any $k \geq k_0$
\begin{equation}
\label{Psikbelow}
\Psi_k(s) \geq - C_0, \quad \forall \, s \in \mathbb{R},
\end{equation}
for some $C_0>0$ independent of $k$, and
\begin{equation}
\label{Psikabove}
-(\theta_0-\theta) \leq \Psi''_k(s)\leq L_k, \quad \forall \, s\in \mathbb{R},
\end{equation}
where $L_k$ is a positive constant that may depend on $k$. In particular, owing to \eqref{Psikabove}, there exists $C_k>0$ such that
\bq
\label{Psik-above2}
\Psi_k(s)\leq C_k(1+ s^2), \quad
|\Psi'_k(s)|\leq C_k(1+ |s|), \quad
\forall \, s \in \mathbb{R}.
\eq

\item[(ii)] We define the regularized velocity field $\bfv_k$ as follows
$$
\bfv_k = \bfA_k^{-1}\bfu= \left( \mathrm{I} + \frac{1}{k}\bfA\right)^{-1} \bfu.
$$

\item[(iii)] The regularized initial density $\rho_{0k}$ is constructed using the smoothing effect of the heat flow as follows
\begin{equation}
\rho_{0k}= \mathrm{e}^{\frac1k \Delta_N} \rho_0,
\end{equation}
where $\Delta_N$ is the Laplace operator with homogeneous Neumann boundary conditions. 
By the classical properties of the Neumann heat semigroup (see, e.g., \cite{Lunardi95}), for any $k\geq 1$ we have
\begin{equation}
\label{rho_0m-00}
\rho_{0k} \in W^{2,q}(\Omega) \hookrightarrow C^1(\overline{\Omega}), \quad \forall \, q >3,
\end{equation}
\begin{equation}
\label{rho_0m-0}
\int_\Omega \rho_{0k} \, \md x
=\int_\Omega \rho_{0} \, \md x
 \quad \text{and} \quad \rho_{*} \leq \rho_{0k}(x) \leq \rho^{*} \text{ for any } x \text{ in } \overline{\Omega}.
\end{equation}
Moreover, as $k \to \infty$,
\begin{equation}
\label{convrho0k}
   \rho_{0k} \rightarrow \rho_0 \text{ strongly in } L^q(\Omega), \quad  \forall \, 1\leq q < \infty \quad \text{and} \quad
      \rho_{0k} \rightharpoonup \rho_0 \text{ weak-star in } L^\infty(\Omega).
\end{equation}
\end{itemize}

Based on the above definitions, we consider the following approximation of system \eqref{E-I1}--\eqref{E-I5}:
\bal
\partial_t\rho + \bfv_k\cdot\nabla\rho &= 0, \label{EA-I1}
\\
\rho\partial_t\bfu +\rho (\bfv_k\cdot\nabla)\bfu -\operatorname{div}(\nu(\phi)\mathbb{D}(\bfu)) &= -\nabla\pi - \bfA^{-1}_k \mathbb{P}_\sigma \operatorname{div}(\rho\, \nabla \phi \otimes\nabla \phi),
\label{EA-I2}
\\
\operatorname{div} \bfu &= 0,
\label{EA-I3}\\
\rho \partial_t\phi + \rho \bfv_k\cdot\nabla\phi & =    {\operatorname{div}}(m(\phi)\nabla \mu),
\label{EA-I4}
\\
 \rho \mu & = - {\operatorname{div}} (\rho \nabla \phi )+ \rho \Psi_k^{\prime}(\phi),
\label{EA-I5}
\eal
supplemented with the same boundary and initial conditions \eqref{BC}--\eqref{IC}. We emphasize that, at this stage, the variables $(\rho,\bfu,\phi,\mu)$ depend on the parameter $k$. We will prove the following result.
\begin{theorem}
\label{Sol-reg-problem}
    Let $\Omega$ be a bounded domain of class $C^3$ in $\mathbb{R}^3$ and let $T$ be a positive time. Assume that
$$
\rho_{0k} \in W^{2,q}(\Omega), \ \forall \, q \in (3,\infty), \quad
\bfu_0 \in \bfL_\sigma^2(\Omega), \quad
\phi_0 \in H^1(\Omega)\cap L^\infty(\Omega)
$$
are such that
\begin{equation}
\label{IC-assumption-K}
0 < \rho_* \leq \rho_{0k}(x) \leq \rho^*,
\quad
-1  \leq \phi_0(x) \leq 1,
\quad \text{a.e. in } \Omega.
\end{equation}
Then, for any $k \geq k_0$, there exists a weak solution $(\rho_k,\bfu_k,\phi_k,\mu_k)$ to system \eqref{EA-I1}--\eqref{EA-I5} in the following sense:
\begin{enumerate}
\item[(i)] The solution $(\rho_k,\bfu_k,\phi_k,\mu_k)$ satisfies
\begin{align}
\rho_k &\in C([0,T];L^r(\Omega))
\cap L^\infty(0,T; W^{1,\infty}(\Omega))
\cap W^{1,\infty}(0,T;H^{-1}(\Omega)),
\\[1ex]
\bfu_k &\in  L^\infty(0,T;\bfL_{\sigma}^2(\Omega))
\cap L^2(0,T;\bfH_{0,\sigma}^1(\Omega))
\cap B_{2,\infty}^{\frac{1}{4}}(0,T;\bfL_{\sigma}^2(\Omega)),
\\[1ex]
\phi_k &\in L^\infty(0,T;H^1(\Omega)) \cap L^4(0,T;H^2(\Omega))
\cap B^{\frac14}_{\infty,\infty}(0,T;L^2(\Omega)),
\\[1ex]
\mu_k &\in L^4(0,T;L^2(\Omega))
\cap L^2(0,T;H^1(\Omega))
\end{align}
for any $r \in [1,\infty)$.
In addition,
\begin{equation}
\rho_* \leq \rho_k(x,t) \leq \rho^*
\quad \text{a.e. in } \Omega \times (0,T)
\end{equation}
and
\begin{equation}
    \mathbf{v}_k \in L^\infty(0,T;D(\bfA)) \cap L^2(0,T;D(\bfA^{3/2})).
\end{equation}

\item[(ii)] The system \eqref{EA-I1}--\eqref{EA-I5} is satisfied as follows:
\begin{equation}
\int_0^T\!\! \int_\Omega \rho_k \partial_t \psi \, \md x \, \md t
+
\int_0^T \!\!\int_\Omega \rho_k \bfv_k \cdot \nabla \psi \, \md x \, \md t
=0
\end{equation}
for all $\psi \in C_c^\infty(\Omega \times (0,T));$
\begin{align}
&-
\int_0^T \!\!\int_\Omega \rho_k \bfu_k \cdot \partial_t \bfw \, \md x \, \md t
-
\int_0^T \!\!\int_\Omega \rho_k \bfv_k \otimes \bfu_k : \nabla \bfw \, \md x \, \md t
+
\int_0^T \!\!\int_\Omega \nu(\phi_k) \mathbb{D}(\bfu_k) : \nabla \bfw \, \md x \, \md t
\nonumber
\\
&\quad
=
\int_\Omega \rho_{0k} \bfu_0 \cdot \bfw(0) \, \md x
+
\int_0^T \!\!\int_\Omega \rho_k \nabla \phi_k \otimes \nabla \phi_k : \nabla \bfA^{-1}_k \bfw \, \md x \, \md t
\end{align}
for all $\bfw \in C_c^1([0,T);\bfH_{0,\sigma}^1(\Omega));$
\begin{align}
&-
\int_0^T\!\! \int_\Omega \rho_k \phi_k \partial_t w \, \md x \, \md t
-
\int_0^T\!\! \int_\Omega \rho_k \mathbf{v}_k \phi_k \cdot \nabla w \, \md x \, \md t
+
\int_0^T\!\! \int_\Omega m(\phi_k) \nabla \mu_k \cdot \nabla w \, \md x \, \md t
\nonumber
\\
&\quad =
\int_\Omega \rho_{0k} \phi_0 w(0) \, \md x
\end{align}
for all $w \in C_c^1([0,T);H^1(\Omega));$
\begin{equation}
\rho_k\mu_k = -{\operatorname{div}} (\rho_k \nabla \phi_k )
+ \rho_k \Psi_k^{\prime}(\phi_k)
\quad \text{a.e. in } \Omega \times (0,T).
\end{equation}
Furthermore, $\partial_{\bfn} \phi_k = 0$ almost everywhere on
$\partial \Omega \times (0,T).$

\item[(iii)] The initial data are attained in the following sense: $\rho_k(0)=\rho_{0k}$ and $\phi_k\in C([0,T];L^2(\Omega))$ with $\phi_k(0)=\phi_0$.

\item[(iv)] The following properties hold
\begin{equation}\label{conslaw-sens}
\int_\Omega \rho_k(t) \, \md x
=
\int_\Omega \rho_{0k} \, \md x,
\qquad
\int_\Omega \rho_k(t)\phi_k(t) \, \md x
=
\int_\Omega \rho_{0k} \phi_0 \, \md x,
\quad \forall \, t\in[0,T].
\end{equation}

\item[(v)] The energy inequality
\begin{equation}\label{energy-sens}
E_k(\rho_k(t),\bfu_k(t),\phi_k(t))
+
\int_0^t \!\!\int_\Omega
\left(
\nu(\phi_k)|\mathbb{D}(\bfu_k)|^2 + m(\phi_k)|\nabla \mu_k|^2
\right)
\, \md x \, \md \tau
\leq
E_k(\rho_{0k},\bfu_0,\phi_0)
\end{equation}
holds for almost all $t\in[0,T]$, where
\begin{equation}
\label{E_k}
E_k(\rho,\bfu,\phi)
=
\int_\Omega
\left(
\frac12 \rho |\bfu|^2
+
\frac12 {\rho}|\nabla \phi|^2
+
\rho \Psi_k(\phi)
\right) \, \md x.
\end{equation}
\end{enumerate}
\end{theorem}

In the following subsections, we provide the proof of Theorem \ref{Sol-reg-problem}.

\subsection{Semi-Galerkin approximation scheme}
For any integer $m\geq 1$ we define the finite-dimensional subspace of $\bfH^1_{0,\sigma}(\Omega)$ and $H^1(\Omega)$, respectively, by $\bfV_m = \text{span}\{{\bfw_1,\ldots,\bfw_m}\} \subset D(\bfA^{3/2})$ and $H_m  = \text{span}\{w_1,\ldots,w_m\} \subset H^3(\Omega)$,  where the families of functions $\{\bfw_j\}_{j\geq 1}$ and $\{w_j\}_{j\geq 1}$ represent the eigenfunctions of the Stokes operator ${\bfA}$, and the Laplace operator ${-\Delta +I}$ with homogeneous Neumann boundary conditions, respectively.
We assume that $\{\bfw_j\}_{j\ge1}$ and $\{w_j\}_{j\ge1}$ are orthonormal in $\bfL^2_\sigma(\Omega)$ and $L^2(\Omega)$, respectively.
We denote by $(\lambda_1^s\le\lambda_2^s\le \ldots)$ and $(1=\lambda_1<\lambda_2\le \ldots)$ the corresponding eigenvalues of the Stokes operator and Laplace operator, respectively. We denote by $P_m^1$ and $P_m^2$ the orthogonal projection on $\bfV_m$ and $H_m$ with respect to the inner product in $\mathbf{L}^2_\sigma(\Omega)$ and $L^2(\Omega)$, respectively.
Furthermore, we report the Poincar\'{e} inequality
\begin{equation}
\label{Poincare}
\|\bfu\|_{\bfL_\sigma^2(\Omega)}
\leq
\frac{1}{\sqrt{\lambda_1^s}} \|\nabla\bfu\|_{L^2(\Omega)},
\quad \forall \, \bfu \in \bfH^1_{0,\sigma}(\Omega),
\end{equation}
as well as the reverse Sobolev inequalities
\begin{equation}
\label{rev_Sob}
\|\phi_m\|_{H^3(\Omega)} \leq K_m \|\phi_m\|_{L^2(\Omega)},
\quad \forall \, \phi_m \in H_m,
\quad
\|\bfu_m\|_{D(\bfA^{3/2})} \leq K_m \|\bfu_m\|_{\bfL_\sigma^2(\Omega)}
\quad \forall \, \bfu_m \in \bfV_m
\end{equation}
where $K_m$ is a positive constant depending on $m$. In particular, by \eqref{injDr}, 
\begin{equation}
\label{rev_Sob-2}
\|\bfu_m\|_{H^3(\Omega)}\le CK_m\|\bfu_m\|_{\bfL^2_\sigma(\Omega)}, \quad \forall \, \bfu_m\in\bfV_m.
\end{equation} 

For any $m \in \mathbb{N}$, we define the initial data $(\rho_{0m},\bfu_{0m},\phi_{0m})$ as follows
\begin{equation}
 \label{uphi_0m-0}
 \rho_{0m}=\rho_{0k},
 \quad
 \bfu_{0m} = P_m^1\bfu_0
 \quad  \text{and} \quad
 \phi_{0m} = P_m^{2}\phi_0.
\end{equation}
The constructed initial data satisfy the following convergences:
\bal
&\bfu_{0m} \rightarrow \bfu_0 \text{ strongly in } \mathbf{L}^2_\sigma(\Omega),
\label{u_0m}\\
&\phi_{0m} \rightarrow \phi_0 \text{ strongly in }  H^1(\Omega)\label{phi_0m}.
\eal

We will now prove the following result regarding the existence of regular approximating solutions.
\begin{theorem}
\label{Local-approx}
For any $k\geq k_0$, there exists $m_k \in \mathbb{N}$ such that,  for any $m \geq m_k$, there exists a quadruplet $(\rho_m,\bfu_m,\phi_m,\mu_m): \overline{\Om}\times [0,\infty) \to \mathbb{R}\times \mathbb{R}^3 \times \mathbb{R} \times \mathbb{R}$ such that
\bq
\begin{aligned}
&\rho_m \in C^1(\overline{\Omega}\times[0,T]),\quad \bfu_m\in C^1([0,T];\bfV_m),\\
&\phi_m\in C^1([0,T];H_m), \quad \mu_m\in C([0,T];H_m),
\end{aligned}
\eq
for any $T>0$, and satisfies
\bq
\partial_t\rho_m +  {\bfv_m}\cdot\nabla\rho_m = 0 \text{ in } \Omega\times(0,T) \label{density_T},
\eq
where $\bfv_m=\bfA_k^{-1}\bfu_m \in  C^1([0,T];\bfV_m)$,
and
\begin{align}
&(\rho_m\partial_t \bfu_m,{\bfw}) + (\rho_m({\bfv_m}\cdot\nabla)\bfu_m,{\bfw}) + (\nu(\phi_m)\mathbb{D}\bfu_m,\nabla{\bfw})
\notag
\\
&\qquad = \frac{1}{2}(\nabla\rho_m |\nabla\phi_m|^2,\bfA_k^{-1} \bfw) + (\rho_m\mu_m\nabla\phi_m,\bfA_k^{-1}\bfw)-(\rho_m\nabla(\Psi_k(\phi_m)),\bfA_k^{-1}\bfw),\label{velocity_T}
\\
&(\rho_m\partial_t\phi_m,w) + (\rho_m {\bfv_m} \cdot\nabla\phi_m,w)+ (m(\phi_m) \nabla\mu_m,\nabla w) = 0,
\label{concentration_T}
\\
&(\rho_m\mu_m, w) =(\rho_m\nabla\phi_m,\nabla w)  + (\rho_m \Psi_k^{\prime}(\phi_m), w),
\label{chemical_T}
\end{align}
for all ${\bfw}\in \bfV_m$, $w\in H_m$ and for all $t\in [0,T]$.
Furthermore, the approximate solution satisfies the boundary conditions
\bq
\bfu_m = 0, \quad\partial_{\bfn}\mu_m = \partial_{\bfn}\phi_m = 0 \text{ on } \partial\Omega\times(0,T),
\eq
as well as $\rho_m(0)=\rho_{0k}$, $
 \bfu_m(0)=\bfu_{0m}$,
 and
 $\phi_m(0)=\phi_{0m}.$
\end{theorem}
\begin{proof} The proof is divided in two parts.
\medskip

\textbf{1. Existence of local approximate solutions.}
We perform a fixed point argument. For any $m\geq 1$, we fix $(\widetilde{\bfu}_m,\widetilde{\phi}_m)$ such that
\bq
\widetilde{\bfu}_m \in C([0,T];\bfV_m),\quad \widetilde{\phi}_m\in C([0,T];H_m),\label{init_iteration}
\eq
where we take $T=1$. The fixed-point argument below will be carried out on a subinterval $[0,\widetilde{T}]\subset[0,1]$. 
We consider the transport equation
\begin{equation}
\label{transport-fix}
\partial_t\rho_m +  \widetilde{\bfv}_m\cdot\nabla\rho_m = 0 \text{ in } \Omega\times(0,T), \quad \rho_m(0)=\rho_{0k} \text{ in } \Omega
\end{equation}
driven by the given velocity
$$
\widetilde{\bfv}_m:= \bfA_k^{-1} \widetilde{\mathbf{u}}_m \in C([0,T];\bfV_m) \subset C([0,T]; \bfH_{0,\sigma}^1(\Omega)\cap H^3(\Omega; \mathbb{R}^3)).
$$
The solution to \eqref{transport-fix} is determined explicitly as
\bq
\rho_m(x,t) = \rho_{0k}(\widetilde{y}_m(0,t,x)),\quad \rho_m \in C^1 (\overline{\Omega}\times[0,T]),\label{regularity-density}
\eq
where $\widetilde{y}_m$ is the unique solution to the following Cauchy Problem
\bq
\frac{\md \widetilde{y}_m}{\md \tau}(\tau,t,x) = {\widetilde{\bfv}_m}(\widetilde{y}_m(\tau,t,x),\tau),\quad\quad \widetilde{y}_m(t,t,x) = x,
\eq
We report the following well-known estimates \cite[Lemma 1.3]{LS78}:
\bq
\label{estim_density0}
0<\rho_*\leq \rho_m(x,t)\leq\rho^* \text{ for any } (x,t)\in \overline{\Omega}\times[0,T],
\eq
\bq
\max_{t\in [0,T]} \|\nabla\rho_m(t) \|_{L^{\infty}(\Omega)}\leq \sqrt{3} \|\nabla\rho_{0k}\|_{L^{\infty}(\Omega)}\exp\left(\int_0^T \|{\widetilde{\bfv}_m(\tau)} \|_{W^{1,\infty}(\Omega)} \, \md \tau\right).
\label{estim_density}
\eq
Now, we look for a triplet $(\bfu_m,\phi_m,\mu_m)$ such that
$$
\bfu_m(x,t) = \sum_{j=1}^m {\alpha}_j^m(t) \bfw_j(x),\quad \phi_m(x,t) = \sum_{j=1}^m  {\beta}_j^m(t) w_j(x),\quad \mu_m(x,t) = \sum_{j=1}^m  {\gamma}_j^m(t) w_j(x),
$$
which solves the following system
\begin{align}
&(\rho_m\partial_t \bfu_m,{\bfw}_i) + (\rho_m({\widetilde{\bfv}_m}\cdot\nabla)\bfu_m,{\bfw}_i) + (\nu(\widetilde{\phi}_m)\mathbb{D}\bfu_m,\nabla{\bfw}_i)
\notag
\\
&\qquad
= \frac{1}{2} (\nabla\rho_m |\nabla\phi_m|^2, \bfA_k^{-1} {\bfw}_i) + (\rho_m\mu_m\nabla\widetilde{\phi}_m, \bfA_k^{-1} {\bfw}_i)
-(\rho_m\nabla(\Psi_k(\phi_m)), \bfA_k^{-1} {\bfw}_i),
\label{velocity}
\\
&(\rho_m\partial_t\phi_m,w_i)
+ (\rho_m \bfv_m\cdot\nabla\widetilde{\phi}_m,w_i)+ (m(\widetilde{\phi}_m)\nabla\mu_m,\nabla w_i) = 0,
\label{concentration}
\\
&(\rho_m\mu_m,w_i) = (\rho_m\nabla\phi_m,\nabla w_i) + (\rho_m \Psi_k^{\prime}(\phi_m),w_i),
\label{chemical}
\end{align}
for any $i=1, \dots, m$, where $\bfv_m= \bfA_k^{-1}\bfu_m$. The above system is equivalent to a system of ODEs of the form
\begin{equation}
\label{ODE}
\left\{\begin{array}{l}
\mathbf{M}_1^m(t) \frac{\mathrm{d}}{\mathrm{d} t} \mathbf{A}^m=\mathbf{L}_1^m(t) \mathbf{A}^m+\mathbf{L}_2^m(t) \mathbf{C}^m+\mathbf{F}_1^m\left(t, \mathbf{B}^m\right) \\[5pt]
\mathbf{M}_2^m(t) \frac{\mathrm{d}}{\mathrm{d} t} \mathbf{B}^m=\mathbf{L}_3^m(t) \mathbf{A}^m+\mathbf{L}_4^m(t) \mathbf{C}^m \\[5pt]
\mathbf{M}_2^m(t) \mathbf{C}^m
=\mathbf{L}_5^m (t)\mathbf{B}^m+\mathbf{F}_2^m\left(t, \mathbf{B}^m\right)
\end{array}\right.
\end{equation}
where
$$
\begin{aligned}
& \left(\mathbf{M}_1^m(t)\right)_{i, j}=\int_{\Omega} \rho_m(x, t) {\bfw}_j(x) \cdot {\bfw}_i(x) \, \md x, \\
&\left(\mathbf{M}_2^m(t)\right)_{i, j}=\int_{\Omega} \rho_m(x, t) w_j(x) w_i(x) \, \md x,
\\
& \left(\mathbf{L}_1^m(t)\right)_{i, j}=-\int_{\Omega} \rho_m(x, t)\left({\widetilde{\bfv}_m(x, t) }\cdot \nabla\right) {\bfw}_j(x) \cdot {\bfw}_i(x)
+\nu(\widetilde{\phi}_m(x, t))
\mathbb{D} {\bfw}_j(x): \nabla {\bfw}_i(x) \, \md x, \\
& \left(\mathbf{L}_2^m(t)\right)_{i, j}=\int_{\Omega} \rho_m(x, t) w_j(x) \nabla \widetilde{\phi}_m(x, t) \cdot \bfA_k^{-1} {\bfw}_i(x) \, \md x, \\
&\left(\mathbf{L}_3^m(t)\right)_{i, j}= -
\int_{\Omega} \rho_m(x,t) \bfA_k^{-1}\bfw_j (x) \cdot \nabla \widetilde{\phi}_m (x,t) w_i(x) \, \md x, \\
& \left(\mathbf{L}_4^m(t)\right)_{i, j}=-\int_{\Omega} m(\widetilde{\phi}_m(x,t))\nabla w_j(x) \cdot \nabla w_i(x) \, \md x,
\\
&\left(\mathbf{L}_5^m(t)\right)_{i, j}=\int_{\Omega} \rho_m(x,t) \nabla w_j(x) \cdot \nabla w_i(x) \, \md x
\end{aligned}
$$
for any $i, j=1, \ldots, m$, and the nonlinear vector terms are
$$
\begin{aligned}
\left(\mathbf{F}_1^m\left(t, \mathbf{B}^m\right)\right)_i & =\int_{\Omega} \frac{1}{2}\nabla\rho_m (x,t) |\nabla\phi_m(x,t)|^2 \cdot\bfA_k^{-1}{\bfw}_i(x) - \rho_m(x, t) \nabla \Psi_k\left(\phi_m(x, t)\right) \cdot\bfA_k^{-1} {\bfw}_i(x) \, \md x, \\
\left(\mathbf{F}_2^m\left(t, \mathbf{B}^m\right)\right)_{i} & =\int_{\Omega} \rho_m(x, t) \Psi_k^{\prime}\left(\phi_m(x, t)\right) w_{i}(x) \, \md x
\end{aligned}
$$
for any $i=1, \ldots, m$.
Furthermore, the initial conditions are given by
$$
\mathbf{A}^m(0)=\left(\left({\bfu}_{0 m}, {\bfw}_1\right), \ldots,\left({\bfu}_{0 m}, {\bfw}_m\right)\right), \quad \mathbf{B}^m(0)=\left(\left(\phi_{0 m}, w_1\right), \ldots,\left(\phi_{0 m}, w_m\right)\right) .
$$
Thanks to the regularity properties of $\widetilde{\bfu}_m, \widetilde{\phi}_m$ and $\rho_m$ given by \eqref{init_iteration}--\eqref{regularity-density}, the matrices $\mathbf{M}_1^m$ and $\mathbf{M}_2^m$ are continuous on $[0, T]$ and invertible for all $t \in[0, T]$, $\mathbf{L}_1^m, \mathbf{L}_2^m,\mathbf{L}_3^m, \mathbf{L}_4^m, \mathbf{L}_5^m$ are continuous on $[0, T]$, and $\mathbf{F}_1^m$ and $\mathbf{F}_2^m$ are continuous on $[0, T] \times \mathbb{R}^m$ and locally Lipschitz in $\mathbb{R}^m$ uniformly in $t$. The classical Cauchy-Lipschitz theorem entails the existence and uniqueness of a local solution $\left(\mathbf{A}^m, \mathbf{B}^m\right) \in C^1\left(\left[0, T_0\right); \mathbb{R}^m \times \mathbb{R}^m\right), \mathbf{C}^m \in C\left(\left[0, T_0\right); \mathbb{R}^m\right)$.

Multiplying \eqref{velocity} by $\alpha_i^m$ and summing over $i$, we find
\begin{align}
&\frac{ \md}{ \md t}\int_{\Omega} \frac{1}{2}\rho_m |\bfu_m|^2 \, \md x + \int_{\Omega}\nu(\widetilde{\phi}_m)|\mathbb{D}(\bfu_m)|^2 \, \md x \notag
\\
&\quad =\int_{\Omega}\frac{1}{2} \nabla\rho_m |\nabla\phi_m|^2 \cdot {\bfv_m} \, \md x
+\int_{\Omega} \rho_m \mu_m \nabla\widetilde{\phi}_m \cdot {\bfv_m} \, \md x
-\int_{\Omega} \rho_m \nabla \Psi_k(\phi_m)\cdot {\bfv_m} \, \md x.
\label{KIN2}
\end{align}
Here we have used that the density $\rho_m$ is the solution to the transport equation with velocity ${\widetilde{\bfv}_m}$. Now, multiplying
\eqref{concentration} by $\gamma_i^m$ and \eqref{chemical} by $\frac{\md }{\md t} \beta_i^m$, respectively, and summing over $i$, we infer that
\begin{align}
\frac{\md }{\md t} \int_{\Omega}\frac{1}{2}\rho_m|\nabla\phi_m|^2 + \rho_m \Psi_k(\phi_m) \, \md x &+ \int_{\Omega}\rho_m {\bfv_m}\cdot\nabla\widetilde{\phi}_m\mu_m \, \md x + \int_{\Omega} m(\widetilde{\phi}_m)|\nabla\mu_m|^2 \, \md x
\notag
\\
&= \int_{\Omega} \partial_t \rho_m \left( \frac{1}{2}|\nabla \phi_m|^2 + \Psi_k(\phi_m) \right) \, \md x. \label{Pot}
\end{align}
By summing the previous equations \eqref{KIN2} and \eqref{Pot}, we obtain
\bq
\frac{\md }{\md t} E_k(\rho_m,\bfu_m,\phi_m) + \int_{\Omega} \nu(\widetilde{\phi}_m)| \mathbb{D}(\bfu_m)|^2 + m(\widetilde{\phi}_m) |\nabla \mu_m|^2 \, \md x = \mathcal{R}_m,\label{Energy_Rest}
\eq
where $E_k$ is defined in \eqref{E_k} and $\mathcal{R}_m$ is given by
\begin{align*}
\mathcal{R}_m
&= \int_{\Omega} \Psi_k(\phi_m)({\bfv_m} - {\widetilde{\bfv}_m})\cdot\nabla\rho_m \, \md x + \int_{\Omega}\frac{1}{2}|\nabla\phi_m|^2({\bfv_m} - {\widetilde{\bfv}_m})\cdot\nabla\rho_m \, \md x
\\
&= \int_{\Omega} \left( \frac{1}{2}|\nabla\phi_m|^2+ \left(\Psi_k(\phi_m)+C_0\right) \right) ({\bfv_m} - {\widetilde{\bfv}_m})\cdot\nabla\rho_m \, \md x.
\end{align*}
Here, the constant $C_0$ is defined in \eqref{Psikbelow}.
We note that $\mathcal{R}_m$ vanishes at the fixed point. In addition, recalling once more \eqref{Psikbelow} and that $\int_\Omega\rho_m \, \md x$ is constant in time, we deduce that
\begin{align}
    \frac{\md }{\md t} \overline{E}_k(\rho_m,\bfu_m,\phi_m)
    + \int_{\Omega} \nu(\widetilde{\phi}_m)|\mathbb{D}(\bfu_m)|^2 + m(\widetilde{\phi}_m) |\nabla \mu_m|^2 \, \md x = \mathcal{R}_m,
    \label{Energy_Rest2}
\end{align}
for any $t \in [0,T_0)$, where
\begin{equation}
\label{E_k def}
\overline{E}_k(\rho_m,\bfu_m,\phi_m)
=\int_\Omega \left(
\frac12 \rho_m |\bfu_m|^2
+
\frac12 {\rho_m}|\nabla \phi_m|^2
+
\rho_m \left(\Psi_k(\phi_m)+C_0 \right)
\right) \, \md x.
\end{equation}

In what follows, $C$ denotes a generic positive constant depending only on $\Omega$, while $Q(\cdot)$ is a generic positive increasing function of its argument. For both $C$ and $Q(\cdot)$, their values may change from line to line. For instance, $sQ(s)$ or $Q^2(s)$ may simply become $Q(s)$ in the subsequent line.

Let $K_0>0$ be a constant to be chosen later, and assume that $(\widetilde{\bfu}_m,\widetilde{\phi}_m)$ satisfies
\begin{equation}
\label{bound-tilde}
\|\widetilde{\bfu}_m\|_{C([0,T];\bfL_\sigma^2(\Om))}
+ \|\widetilde{\phi}_{m}\|_{C([0,T];H^1(\Omega))}
\leq K_0.
\end{equation}
By using \eqref{rev_Sob-2}, we notice that
\bq
\|\widetilde{\bfu}_m\|_{C([0,T]; H^3(\Omega))}
\leq C K_m \|\widetilde{\bfu}_m\|_{C([0,T];\bfL_\sigma^2(\Omega))}
\leq C K_m K_0.
\eq
Exploiting \eqref{injDr}, \eqref{Stokes-est} and
\eqref{rev_Sob}, we also have
\bq
\label{v_m_tilde}
\|\widetilde{\bfv}_m\|_{C([0,T];H^3(\Omega))}
\leq
C \|\widetilde{\bfu}_m\|_{C([0,T];D(\bfA^{3/2}))}
\leq
C K_m \|\widetilde{\bfu}_m\|_{C([0,T];\bfL_\sigma^2(\Omega))}
 \leq C K_m K_0.
\eq
In a similar way, we observe that
\begin{align}
\|{\widetilde{\bfv}_m}(t) - {\bfv_m}(t) \|_{L^{\infty}(\Omega)}
\leq
C \|\widetilde{\bfu}_m(t)- \bfu_m(t) \|_{D(\bfA^{3/2})}
\leq
C K_m \|\widetilde{\bfu}_m(t) - \bfu_m(t)\|_{\bfL_\sigma^2(\Omega)},
\label{diff-vm}
\end{align}
for all $t\in[0,T_0)$.
According to \eqref{estim_density}, in light of the Sobolev embedding
$H^3(\Omega) \hookrightarrow  W^{1,\infty}(\Omega)$, we deduce that
\begin{align}
\max_{t\in [0,T]} \|\nabla\rho_m(t)\|_{L^{\infty}(\Omega)}&\leq \sqrt{3} \|\nabla\rho_{0k}\|_{L^{\infty}(\Omega)}\operatorname{exp}\left( C \int_0^T \|\widetilde{\bfv}_m(\tau)\|_{H^3(\Omega)} \, \md \tau \right)
\notag
\\
&\leq \sqrt{3} \|\nabla\rho_{0k}\|_{L^{\infty}(\Omega)}\operatorname{exp}\left(C K_m K_0 \right):= Q(K_0).\label{rho-inf}
\end{align}
Here, we have used that $T=1$.
Then, by exploiting \eqref{diff-vm} and \eqref{rho-inf}, we control the quantity $\mathcal{R}_m$ as follows
\begin{align*}
|\mathcal{R}_m|
&\leq \frac{1}{\rho_{*}} \left(\int_{\Omega} \rho_m \left(\frac{1}{2} |\nabla\phi_m|^2
+  \left(\Psi_k(\phi_m)+C_0\right) \right) \, \md x \right)
\|{\widetilde{\bfv}_m} - {\bfv_m} \|_{L^{\infty}(\Omega)}
\| \nabla\rho_m \|_{L^{\infty}(\Omega)}
\notag \\
& \leq \frac{C{K_{m}} Q(K_0)}{\rho_{*}} \overline{E}_k(\rho_m,\bfu_m,\phi_m)
\|\widetilde{\bfu}_m - \bfu_m \|_{\bfL_\sigma^2(\Omega)}
\notag \\
& \leq \frac{C K_{m} Q(K_0) }{ \rho_{*}}\overline{E}_k(\rho_m,\bfu_m,\phi_m)
\|\bfu_m \|_{\bfL_\sigma^2(\Omega)}
+ \frac{C K_{m} Q(K_0) K_0}{\rho_{*}}
\overline{E}_k(\rho_m,\bfu_m,\phi_m)
\notag
\\
&\leq \frac{C K_{m} Q(K_0)}{\rho_{*} \sqrt{\lambda_1^s}}
\overline{E}_k(\rho_m,\bfu_m,\phi_m) \|\nabla\bfu_m\|_{L^2(\Omega)}
 + \frac{C K_{m} Q(K_0)}{\rho_{*}}
\overline{E}_k(\rho_m,\bfu_m,\phi_m)
\notag
\\
& \leq \frac{\sqrt{2} C K_{m} Q(K_0)}{\rho_{*}\sqrt{\nu_\ast \lambda_1^s} } \overline{E}_k(\rho_m,\bfu_m,\phi_m)
\sqrt{\nu_\ast}\|\mathbb{D}(\bfu_m)\|_{L^2(\Omega)} + \frac{C K_{m} Q(K_0)}{\rho_{*}}
\overline{E}_k(\rho_m,\bfu_m,\phi_m)
\notag
\\
&\leq \int_{\Omega}\frac{\nu(\widetilde{\phi}_m)}{2}|\mathbb{D}\bfu_m|^2 \, \md x
+ \frac{2 C K^2_{m} Q(K_0)}{\rho_*^2 \nu_* \lambda_1^s} \overline{E}_k^2(\rho_m,\bfu_m,\phi_m) + \frac{C K_{m} Q(K_0)}{\rho_{*}}
\overline{E}_k(\rho_m,\bfu_m,\phi_m).
\end{align*}
According to \eqref{Energy_Rest2}, we infer that
$$
\begin{aligned}
&\frac{\md }{\md t} \overline{E}_k(\rho_m,\bfu_m,\phi_m) + \int_{\Omega}\frac{\nu(\widetilde{\phi}_m)}{2}|\mathbb{D}(\bfu_m)|^2 + m(\widetilde{\phi}_m)|\nabla \mu_m|^2 \, \md x
\\
&\quad \leq C_1 \overline{E}_k^2(\rho_m,\bfu_m,\phi_m) + C_2 \overline{E}_k(\rho_m,\bfu_m,\phi_m)
\end{aligned}
$$
for any $t \in  [0, T_0')$, where $T'_0:= \min \lbrace 1, T_0\rbrace$, $T_0$ denotes the maximal existence time of the solution to \eqref{ODE}, and
$$ C_1 : = \frac{2 C K^2_{m} Q(K_0)}{\rho_*^2 \nu_* \lambda_1^s},\qquad
C_2:= \frac{C K_{m} Q(K_0)}{\rho_{*}}.
$$
In light of \eqref{Psik-above2}, \eqref{rho_0m-0}, \eqref{u_0m} and \eqref{phi_0m}, it is easily seen that
\bq
\label{bound-Ek0}
\overline{E}_k(\rho_{0m},\bfu_{0m},\phi_{0m})
\leq E^0_k,
\end{equation}
where $E^0_k$ is independent of $m$.

Setting $y(t):=\overline{E}_k (\rho_m,\bfu_m,\phi_m)\ge 0$ (cf. \eqref{E_k def} and \eqref{Psikbelow}), we have
\begin{equation}
\label{cmp-1}
\frac{{\rm d}}{{\rm d}t} y(t) \le A\,\big(1+y(t)\big)^2,
 \quad \forall\, t\in[0,T'_0),
\quad \text{where} \quad
A=C_1+C_2.
\end{equation}
 We point out that $A$ depends only on $m$, $k$, $K_0$, $\Omega$ and the parameters of the system, but not on the particular choice of  $(\widetilde{\bfu}_m,\widetilde{\phi}_m)$.
We define $z(t)=1+y(t)\ge 1$, which belongs to $C^1([0,T'_0))$.
By \eqref{cmp-1}, we derive that
$$
\frac{{\rm d}}{{\rm d}t} \frac{1}{z(t)}=-\frac{z'(t)}{z(t)^2}\ge -A, \quad \forall\, t\in[0,T'_0).
$$
Recalling \eqref{bound-Ek0}, we define
\begin{equation}
\label{cmp-2}
T^*:=\frac{1}{2A\,(1+E_k^0)} .
\end{equation}
Integrating over $[0,t]$, 
$$
z(t)\leq \frac{z(0)}{1-At \, z(0)}, \quad \forall\, t\in[0,T'_0)\cap [0,T^\ast].
$$
Then, for any $t\in[0,\min(T'_0,T^*)]$, it holds
\begin{equation}
\label{cmp-3}
\overline{E}_k(\rho_m,\bfu_m,\phi_m)(t)\le 1+2E_k^0, \quad \forall\, t\in[0,\min(T'_0,T^*)).
\end{equation}
Since
\begin{equation}
\label{E-k_below}
\overline{E}_k(\rho_m,\bfu_m,\phi_m) \geq \frac{\rho_\ast}{2} \| \bfu_m\|_{\bfL_\sigma^2(\Omega)}^2 + \frac{\rho_\ast}{2} \| \nabla \phi_m\|_{L^2(\Omega)}^2,
\end{equation}
we deduce that
\begin{equation}
\label{cmp-4}
\|\bfu_m(t)\|_{\bfL^2_\sigma(\Omega)}^2+\|\nabla\phi_m(t)\|_{L^2(\Omega)}^2\le \frac{2}{\rho_*}\big(1+2E_k^0\big), \quad \forall\, t\in[0,\min(T'_0,T^*)).
\end{equation}

Next, by taking $i=1$ in \eqref{concentration} and exploiting \eqref{transport-fix}, we find
\begin{align*}
\frac{\md }{\md t} \int_\Omega \rho_m \phi_m \, \md x
&=
- \int_\Omega  \phi_m \widetilde{\bfv}_m \cdot  \nabla \rho_m \, \md x
- \int_\Omega \rho_m \bfv_m \cdot \nabla \widetilde{\phi}_m \, \md x
\\
&
=
- \int_\Omega  \left(\phi_m-\overline{\phi}_m \right) \widetilde{\bfv}_m \cdot  \nabla \rho_m \, \md x
- \int_\Omega \rho_m \bfv_m \cdot \nabla \widetilde{\phi}_m \, \md x.
\end{align*}
By the Poincar\'e--Wirtinger inequality, \eqref{Stokes-est}, \eqref{bound-tilde} and \eqref{rho-inf}, we infer that
$$
\left| \frac{{\rm d}}{{\rm d}t}\int_\Omega \rho_m\phi_m \, \md x \right|
\le C  Q(K_0)\,\|\nabla\phi_m\|_{L^2(\Omega)}+\rho^* K_0\,\| \bfu_m\|_{L^2_\sigma(\Omega)} .
$$
Hence, owing to \eqref{cmp-4} and $\|\phi_{0m}\|_{L^2(\Omega)}\le\|\phi_0\|_{L^2(\Omega)}$, we obtain
\begin{equation}
\label{cmp-5}
\left| \int_\Omega (\rho_m\phi_m)(t) \, \md x\right|
\le \rho^*|\Omega|^{\frac12}\|\phi_0\|_{L^2(\Omega)} + C Q(K_0)\big(1+2E_k^0\big)^{\frac12}\, t,
\quad \forall\, t\in[0,\min(T'_0,T^*)).
\end{equation}
Since
\begin{equation}
\label{mass-rho-m}
\int_\Omega \rho_m(t) \, \md x =
\int_\Omega \rho_{0k} \, \md x=
\int_\Omega \rho_0 \, \md x=M>0,
\end{equation}
an application of Lemma \ref{Generalized Poincare} entails that there exists $C_P=C_P(\rho_*,\rho^*,\Omega)$ such that
\begin{equation}
\label{cmp-6}
\|\phi_m(t)\|_{H^1(\Omega)}\le C_P\|\nabla\phi_m(t)\|_{L^2(\Omega)}+\frac{C_P}{M}\Big|\int_\Omega(\rho_m\phi_m)(t) \, \md x\Big|,
\quad \forall\, t\in[0,\min(T'_0,T^*)).
\end{equation}

We now claim that the solution to \eqref{ODE} exists on the whole interval $[0,\min(1,T^*)]$.
Assume by contradiction that its maximal interval of existence $[0,T_0)$ satisfies $T_0\le \min(1,T^*)$.
By \eqref{cmp-4}, \eqref{cmp-5} and \eqref{cmp-6}, there exists
$C^\star>0$, depending on $m$, $k$, $K_0$, $E_k^0$, $\rho_*$, $\rho^*$, $M$, $\Omega$ and $\|\phi_0\|_{L^2(\Omega)}$, but independent of $t$ and of $(\widetilde \bfu_m,\widetilde\phi_m)$, such that
$$
\|\bfu_m(t)\|_{\bfL^2_\sigma(\Omega)}+\|\phi_m(t)\|_{H^1(\Omega)}\le C^\star, \quad \forall\, t\in[0,T_0),
$$
which, in turn, implies
$$
|\mathbf{A}^m(t)|+| \mathbf{B}^m(t)|\leq
C^\star, \quad \forall\, t\in[0,T_0).
$$
Since $\mathbf{M}_2^m(t)$ is globally invertible on $[0,1]$ by \eqref{estim_density0} (cf. $\xi\cdot \mathbf{M}_2^m(t)\xi\ge \rho_*|\xi|^2$ for all $\xi\in\mathbb{R}^m$), \eqref{ODE} reduces to a system of ODEs for $(\mathbf{A}^m,\mathbf{B}^m)$ whose right-hand side is continuous in $t\in[0,1]$ and locally Lipschitz in $(\mathbf{A}^m,\mathbf{B}^m)$, uniformly in $t$. Since the trajectory remains in a compact subset of $\mathbb{R}^{2m}$ on $[0,T_0)$, the solution can be extended to $[0,T_0]$ and, if $T_0<1$, beyond $T_0$, which contradicts the maximality of $T_0$. Therefore, the solution exists on $[0,\min(1,T^*)]$, and the estimates \eqref{cmp-3}--\eqref{cmp-6} hold on $[0,\min(1,T^*)]$ for every
$(\widetilde \bfu_m,\widetilde\phi_m)$ satisfying \eqref{bound-tilde}.

Let $\widetilde T\in(0,\min(1,T^*)]$.
Collecting \eqref{cmp-4}, \eqref{cmp-5} and \eqref{cmp-6}, we obtain
$$
\|\bfu_m\|_{C([0,\widetilde T]; \bfL^2_\sigma(\Omega))}^2
+\|\phi_m\|_{C([0,\widetilde T];H^1(\Omega))}^2
\le \widetilde{C}_0 + \frac{4C_P^2}{M^2} \,Q(K_0)^2\big(1+2E_k^0\big)\,\widetilde T^{\,2},
$$
where
$$
\widetilde{C}_0:=\frac{2+4C_P^2}{\rho_*}\big(1+2E_k^0\big)+\frac{4C_P^2}{M^2}\,(\rho^*)^2|\Omega|\,\|\phi_0\|_{L^2(\Omega)}^2
$$
depends neither on $m$ nor on $K_0$. We first choose $K_0$ such that $K_0^2\ge 4 \widetilde{C}_0$. Then, we choose $\widetilde T=\widetilde T(K_0)\in(0,\min(1,T^*)]$ sufficiently small such that
\[
\frac{8C_P^2}{M^2} \,Q(K_0)^2\big(1+2E_k^0\big)\,\tilde T^{\,2}\le \frac{K_0^2}{2}.
\]
Since $(\alpha+\beta)^2\le 2(\alpha^2+\beta^2)$, we conclude that
\begin{equation}
\label{claimk0}
\|\bfu_m\|_{C([0,\widetilde T];\bfL^2_\sigma(\Omega))}
+\|\phi_m\|_{C([0,\widetilde T];H^1(\Omega))}\le K_0 .
\end{equation}
Notice that $\widetilde T$ depends only on $m$, $k$, $K_0$, $E_k^0$ and the parameters of the system, but not on $(\widetilde \bfu_m,\widetilde\phi_m)$.
As a consequence, for any $m \geq 1$, we introduce the set
$$
\mathcal{S}_m = \left\lbrace (\bfu ,\phi) \in C([0,\widetilde{T}];\bfV_m\times H_m) : \|\bfu\|_{C([0,\widetilde{T}];\bfL_\sigma^2(\Omega))} + \|\phi\|_{C([0,\widetilde{T}];H^1(\Omega))}\leq K_0
\right\rbrace,
$$
which is closed, convex and bounded, and we consider the map $\Lambda: \mathcal{S}_m \rightarrow \mathcal{S}_m$ defined by
$$
\Lambda(\widetilde{\bfu}_m,\widetilde{\phi}_m)= (\bfu_m,\phi_m).
$$

Next, we show that the time derivatives of $\bfu_m$ and $\phi_m$ are also bounded on $[0,\widetilde{T}]$. Multiplying \eqref{velocity} by $\frac{\md}{\md t}\alpha_i(t)$ and summing over $i$, we find
\begin{align*}
\rho_*  \|\partial_t \bfu_m\|_{\bfL_\sigma^2(\Omega)}^2
& \leq  -\int_{\Omega} \rho_m\left({\widetilde{\bfv}_m} \cdot \nabla\right) \bfu_m \cdot \partial_t \bfu_m \, \md x-\int_{\Omega} \nu(\widetilde{\phi}_m) \mathbb{D} (\bfu_m): \nabla \partial_t \bfu_m \, \md x \\
&\quad  +\int_{\Omega}\frac{1}{2}\nabla\rho_m |\nabla\phi_m|^2 \cdot \bfA_k^{-1}\partial_t{\bfu_m} \, \md x
+\int_{\Omega} \rho_m \mu_m \nabla \widetilde{\phi}_m \cdot \bfA_k^{-1}\partial_t {\bfu_m} \, \md x\\
&\quad -\int_{\Omega} \rho_m \Psi_k^{\prime}\left(\phi_m\right) \nabla \phi_m \cdot \bfA_k^{-1}\partial_t {\bfu_m} \, \md x \\
&\leq
 \rho^* \|{\widetilde{\bfv}_m}\|_{L^{\infty}(\Omega)}
\|\nabla \bfu_m\|_{L^2(\Omega)}
\|\partial_t \bfu_m\|_{\bfL_\sigma^2(\Omega)}
+\nu^*\|\mathbb{D} (\bfu_m)\|_{L^2(\Omega)}
\|\nabla \partial_t \bfu_m\|_{\bfL_\sigma^2(\Omega)}
\\
&\quad  +\frac{1}{2} \|\nabla\rho_m\|_{L^6(\Omega)}
\|\nabla \phi_m \|^2_{L^6(\Omega)}
\|\bfA_k^{-1}\partial_t{\bfu_m}\|_{\bfL_\sigma^2(\Omega)}
\\
& \quad +\rho^* \|\mu_m\|_{L^2(\Omega)}
\|\widetilde{\phi}_m\|_{W^{1,\infty}(\Omega)}
\|\bfA_k^{-1}\partial_t {\bfu_m}\|_{\bfL_\sigma^2(\Omega)}
\\
&\quad +\rho^* \|\Psi_k^{\prime}\left(\phi_m\right)\|_{L^3(\Omega)}
\|\phi_m\|_{W^{1,6}(\Omega)}
\|\bfA_k^{-1} \partial_t {\bfu_m}\|_{\bfL_\sigma^2(\Omega)}.
\end{align*}
By using Lemma \ref{STOKES-reg} and \eqref{rev_Sob}, together with the Sobolev embeddings and \eqref{claimk0}, we have
\begin{align*}
\rho_*  \|\partial_t \bfu_m\|_{\bfL_\sigma^2(\Omega)}^2
&\leq
 \rho^* C_m \|\widetilde{\bfu}_m\|_{D(\mathbf{A})}
\|\bfu_m\|_{\bfL_\sigma^2(\Omega)}
\|\partial_t \bfu_m\|_{\bfL_\sigma^2(\Omega)}
+\nu^* C_m \|\bfu_m\|_{\bfL_\sigma^2(\Omega)}
\|\partial_t \bfu_m\|_{\bfL_\sigma^2(\Omega)} \\
&\quad +C\|\nabla\rho_m\|_{L^{\infty}(\Omega)} \|\phi_m\|^2_{H^2(\Omega)}
\|\partial_t\bfu_m\|_{\bfL_\sigma^2(\Omega)}
+ \rho^*  \|\mu_m\|_{L^2(\Omega)}
 \|\widetilde{\phi}_m\|_{H^3(\Omega)}
 \| \partial_t \bfu_m \|_{\bfL_\sigma^2(\Omega)}\\
&\quad +\rho^* C_k (1+\|\phi_m\|_{H^1(\Omega)})
\| \phi_m\|_{H^2(\Omega)}
\|\partial_t \bfu_m\|_{\bfL_\sigma^2(\Omega)}
\\
&\leq \left(\rho^* C_m K_m K_0^2 + \nu^\ast C_m K_0 +C Q(K_0) K_m^2 + \rho^\ast C_k (1+K_0)^2K_m \right) \|\partial_t \bfu_m\|_{\bfL_\sigma^2(\Omega)}
 \\
 &\quad
 + \rho^\ast K_m K_0 \| \mu_m \|_{L^2(\Omega)}
 \|\partial_t \bfu_m\|_{\bfL_\sigma^2(\Omega)}.
\end{align*}
On the other hand, multiplying \eqref{chemical} by $\gamma_i(t)$ and summing over $i$, we obtain
\begin{align}
\rho_{*} \|\mu_m\|^2_{L^2(\Omega)}
&\leq
\rho^\ast \|\nabla\phi_m\|_{L^2(\Omega)}
\| \nabla\mu_m\|_{L^2(\Omega)}
+
\rho^* \|\Psi_k^{\prime} (\phi_m)\|_{L^2(\Omega)}
\|\mu_m\|_{L^2(\Omega)}
\notag
\\
&\leq \left( \rho^* K_m \|\phi_m\|_{H^1(\Omega)} +
\rho^\ast C_k \left( 1+ \| \phi_m\|_{L^2(\Omega)}\right)
\right)\|\mu_m\|_{L^2(\Omega)}.
\label{stima_mu_m}
\end{align}
According to \eqref{claimk0}, we derive that
\bq
\|\mu_m\|_{C([0,\widetilde{T}]; L^2(\Omega))} \leq K_1
\label{estim_mu}
\eq
for some $K_1>0$ depending on $m$ and $K_0$. 
Then, we directly infer from the above estimate that 
\bq
\label{pt bfum}
\|\partial_t\bfu_m\|_{C([0,\widetilde{T}];\bfL_\sigma^2(\Omega))}\leq K_2,
\eq
for some $K_2>0$ depending on $m$ and $K_0$.
In a similar way, multiplying \eqref{concentration} by $\frac{\mathrm{d}}{\mathrm{d} t} \beta_i^m$ and summing over $i$, we obtain
$$
\begin{aligned}
\rho_* \|\partial_t \phi_m\|^2_{L^2(\Omega)}
& \leq - \int_{\Omega} \rho_m {\bfv_m} \cdot \nabla \widetilde{\phi}_m \, \partial_t \phi_m \, \md x
-\int_{\Omega} m(\widetilde{\phi}_m) \nabla \mu_m \cdot \nabla \partial_t \phi_m \, \md x \\
& \leq \rho^*
\|\bfv_m\|_{\bfL_\sigma^2(\Omega)}
\|\nabla \widetilde{\phi}_m\|_{L^\infty(\Omega)} \|\partial_t \phi_m\|_{L^2(\Omega)}
+m^\ast \|\nabla \mu_m\|_{L^2(\Omega)}
\|\nabla \partial_t \phi_m\|_{L^2(\Omega)}
\\
& \leq
\rho^* \| \bfu_m \|_{\bfL_\sigma^2(\Omega)} \|\widetilde{\phi}_m\|_{H^3(\Omega)}\|\partial_t \phi_m\|_{L^2(\Omega)}
+m^\ast K_m^2 \|\mu_m\|_{L^2(\Omega)}
\|\partial_t \phi_m\|_{L^2(\Omega)} \\
& \leq\left( \rho^* K_m K_0^2 +m^\ast K_m^2 K_1 \right)\|\partial_t \phi_m\|_{L^2(\Omega)},
\end{aligned}
$$
which, in turn, implies that there exists a constant $K_3$ such that
\bq
\label{pt phim}
\|\partial_t \phi_m\|_{C([0,\widetilde{T}]; L^2(\Omega))} \leq K_3.
\eq
Let us set $\widetilde{K}_0=K_2+K_3$. We consider the subset $\widetilde{\mathcal{S}}_m$ of $\mathcal{S}_m$ defined as
$$
\begin{aligned}
\widetilde{\mathcal{S}}_m=\left\{(\bfu, \phi) \in C^1\left([0, \widetilde{T}] ; \mathbf{V}_m \times H_m\right)\cap \mathcal{S}_m:
\|\partial_t\bfu\|_{C([0,\widetilde{T}];\bfL_\sigma^2(\Omega))} +
\|\partial_t \phi\|_{C([0,\widetilde{T}]; L^2(\Omega))} \leq \widetilde{K_0} \right\}.
\end{aligned}
$$
Thanks to the above estimates \eqref{pt bfum} and \eqref{pt phim}, we  conclude that the map $\Lambda: \mathcal{S}_m \rightarrow \widetilde{\mathcal{S}}_m \subset \mathcal{S}_m$.
In addition, by the Ascoli-Arzelà theorem, we notice that  the set $\widetilde{\mathcal{S}}_m$ is relatively compact in $\mathcal{S}_m$.

In order to apply the Schauder fixed point theorem, it remains to show that $\Lambda$ is continuous on $\mathcal{S}_m$. 
We consider the sequence
$$
\{(\widetilde{\bfu}_m^n,\widetilde{\phi}_m^n)\}_{n=1}^\infty
\subset \mathcal{S}_m
\quad \text{such that}
\quad
(\widetilde{\bfu}_m^n,\widetilde{\phi}_m^n) \rightarrow (\widetilde{\bfu}_m,\widetilde{\phi}_m) \text{ in }
C([0, \widetilde{T}];\bfV_m\times H_m) \text{ as } n\rightarrow \infty.
$$
By the formula \eqref{regularity-density}, we find $\rho_m^n$ and $\rho_m$ in $C^1(\overline{\Omega} \times [0,\widetilde{T}])$ corresponding to $\widetilde{\bfv}_m^n=\bfA_k^{-1}\widetilde{\bfu}_m^n$ and $\widetilde{\bfv}_m =\bfA_k^{-1}\widetilde{\bfu}_m$, respectively. We consider $\delta\rho_m = \rho_m^n - \rho_m$, which solves
$$
\partial_t \delta\rho_m + \widetilde{\bfv}_m^n \cdot\nabla\delta\rho_m + (\widetilde{\bfv}_m^n - \widetilde{\bfv}_m)\cdot\nabla \rho_m = 0 \quad
\text{in } \Omega \times (0,\widetilde{T}).
$$
Multiplying the above equation by $|\delta \rho_m|^{r-2} \delta \rho_m$ for $r\geq 2$, integrating over $\Omega$, using \eqref{estim_density} with $\widetilde{\bfv}_m$, \eqref{v_m_tilde}, and $\delta\rho_m(\cdot,0)=0$, we infer that
\bq
\max_{t \in [0,\widetilde{T}]}
\|\delta\rho_m(t)\|_{L^r(\Omega)} \leq C \int_0^{\widetilde{T}} \|\widetilde{\bfv}_m^n (t)- \widetilde{\bfv}_m(t)\|_{L^r(\Omega)} \, \md t,
\eq
where $C$ is a constant independent of $n$. Thus, in light of \eqref{diff-vm} and \eqref{rho-inf}, we deduce that $\rho_m^n\to\rho_m$ strongly in $C([0,\widetilde{T}];L^r(\Omega))$ for all $r\ge2$ and that, along a subsequence $\{ \rho^{n_k}_m \}$,
\begin{align}
\label{conv0-n_k}
\nabla \rho_m^{n_k} \rightharpoonup \nabla \rho_m 
\text{ weak-star in } L^\infty(\Omega \times (0,\widetilde{T}); \mathbb{R}^3).
\end{align}
Consider now
$$
(\bfu_m^n , \phi_m^n)
=\Lambda(\widetilde{\bfu}_m^n,\widetilde{\phi}_m^n),
\quad
(\bfu_m , \phi_m)=\Lambda (\widetilde{\bfu}_m,\widetilde{\phi}_m).
$$
By the properties of $\Lambda$, the following estimates hold
\bq
\|\bfu_m^n\|_{C([0,\widetilde{T}];\bfL_\sigma^2(\Omega))} + \|\phi_m^n\|_{C([0,\widetilde{T}];H^1(\Omega))}\leq K_0,
\label{estim_K1}
\eq
\bq
\|\partial_t\bfu_m^n\|_{C([0,\widetilde{T}];\bfL_\sigma^2(\Omega))} +
\|\partial_t \phi_m^n\|_{C([0,\widetilde{T}]; L^2(\Omega))} \leq \widetilde{K}_0.
\label{estim_k2}
\eq
By Ascoli-Arzelà theorem, there exist a subsequence $\{ (\bfu_m^{n_k} , \phi_m^{n_k})\}$ and $(U,\Phi)$ such that
\begin{align}
\label{conv1-n_k}
&\bfu_m^{n_k}\rightarrow U \text{  strongly in } C([0,\widetilde{T}];\bfV_m),
\quad \phi_m^{n_k}\rightarrow \Phi \text{
strongly in } C([0,\widetilde{T}];H_m),
\\
\label{conv2-n_k}
&\partial_t \bfu_m^{n_k}\rightharpoonup \partial_t U \text{  weak-star in } L^{\infty}([0,\widetilde{T}];\bfV_m),
\quad \partial_t\phi_m^{n_k}\rightharpoonup \partial_t\Phi \text{ weak-star in } L^{\infty}([0,\widetilde{T}];H_m).
\end{align}
Owing to \eqref{Psikabove} and \eqref{rev_Sob},
we deduce that
\begin{align}
\label{conv3-n_k}
&\phi_m^{n_k}\rightarrow \Phi \text{
strongly in } C([0,\widetilde{T}];H^3(\Omega)),&
\quad
& \Psi'_k(\phi_m^{n_k})
\rightarrow \Psi'_k(\Phi) \text{
strongly in } C([0,\widetilde{T}]; L^2(\Omega)).
\end{align}
Furthermore, by arguing as in \eqref{stima_mu_m}--\eqref{estim_mu}, we also infer that
\begin{equation}
\label{conv4-n_k}
\mu_m^{n_k}  \rightharpoonup \Upsilon \text{  weakly in } L^2(0,\widetilde{T};H_m).
\end{equation}
We recall that $(\bfu_m^{n_k} , \phi_m^{n_k})$ satisfies
\begin{align}
&(\rho_m^{n_k}\partial_t \bfu_m^{n_k},{\bfw}_i) + (\rho_m^{n_k}( \widetilde{\bfv}_m^{n_k} \cdot\nabla)\bfu_m^{n_k},{\bfw}_i) + (\nu(\widetilde{\phi}_m^{n_k})\mathbb{D}(\bfu_m^{n_k}),\nabla{\bfw}_i)
\notag
\\
&\qquad
= \frac{1}{2} (\nabla\rho_m^{n_k} |\nabla\phi_m^{n_k}|^2, \bfA_k^{-1} {\bfw}_i) + (\rho_m^{n_k}\mu_m^{n_k}\nabla\widetilde{\phi}_m^{n_k}, \bfA_k^{-1} {\bfw}_i)
-(\rho_m^{n_k}\nabla(\Psi_k(\phi_m^{n_k})), \bfA_k^{-1} {\bfw}_i),
\label{velocity-n_k}
\\
&(\rho_m^{n_k}\partial_t\phi_m^{n_k},w_i)
+ (\rho_m^{n_k} \bfA_k^{-1}\bfu_m^{n_k} \cdot\nabla\widetilde{\phi}_m^{n_k},w_i)+ (m(\widetilde{\phi}_m^{n_k})\nabla\mu_m^{n_k},\nabla w_i) = 0,
\label{concentration-n_k}
\\
&(\rho_m^{n_k}\mu_m^{n_k},w_i) = (\rho_m^{n_k}\nabla\phi_m^{n_k},\nabla w_i) + (\rho_m^{n_k} \Psi_k^{\prime}(\phi_m^{n_k}),w_i),
\label{chemical-n_k}
\end{align}
for all $i = 1,\ldots,m$ and $t \in [0,\widetilde{T}]$.
Thanks to the above convergences \eqref{conv0-n_k}, \eqref{conv1-n_k}--\eqref{conv4-n_k},
we can pass to the limit $n_k \rightarrow \infty$ in $\mathcal{D}^{\prime}(0,\widetilde{T})$. As a result, we obtain
\begin{align}
&(\rho_m\partial_t U,{\bfw}_i) + (\rho_m( \widetilde{\bfv}_m  \cdot\nabla)U,{\bfw}_i) + (\nu(\widetilde{\phi}_m)\mathbb{D}(U),\nabla{\bfw}_i)
\notag
\\
&\qquad
= \frac{1}{2} (\nabla\rho_m |\nabla\Phi|^2, \bfA_k^{-1} {\bfw}_i)
+ (\rho_m \Upsilon \nabla\widetilde{\phi}_m, \bfA_k^{-1} {\bfw}_i)
-(\rho_m \nabla(\Psi_k(\Phi)), \bfA_k^{-1} {\bfw}_i),
\label{velocity-n_k-lim}
\\
&(\rho_m \partial_t\Phi,w_i)
+ (\rho_m \bfA_k^{-1} U \cdot\nabla\widetilde{\phi}_m,w_i)+ (m(\widetilde{\phi}_m)\nabla\Upsilon,\nabla w_i) = 0,
\label{concentration-n_k-lim}
\\
&(\rho_m \Upsilon ,w_i)
= (\rho_m \nabla\Phi,\nabla w_i)
+ (\rho_m \Psi_k^{\prime}(\Phi),w_i),
\label{chemical-n_k-lim}
\end{align}
in $\mathcal{D}'(0,\widetilde{T})$, for all $i = 1,\ldots,m$ and $t \in [0,\widetilde{T}]$.
On the other hand, since by definition $(\bfu_m , \phi_m)=\Lambda(\widetilde{\bfu}_m,\widetilde{\phi}_m)$, the couple $(\bfu_m,\phi_m)$ solves
\begin{align}
&(\rho_m\partial_t \bfu_m,{\bfw}_i) + (\rho_m({\widetilde{\bfv}_m}\cdot\nabla)\bfu_m,{\bfw}_i) + (\nu(\widetilde{\phi}_m)\mathbb{D}(\bfu_m),\nabla{\bfw}_i)
\notag
\\
&\qquad
= \frac{1}{2} (\nabla\rho_m |\nabla\phi_m|^2, \bfA_k^{-1} {\bfw}_i) + (\rho_m\mu_m\nabla\widetilde{\phi}_m, \bfA_k^{-1} {\bfw}_i)
-(\rho_m\nabla(\Psi_k(\phi_m)), \bfA_k^{-1} {\bfw}_i),
\label{velocity-mc}
\\
&(\rho_m\partial_t\phi_m,w_i)
+ (\rho_m \bfA_k^{-1} \bfu_m\cdot\nabla\widetilde{\phi}_m,w_i)+ (m(\widetilde{\phi}_m)\nabla\mu_m,\nabla w_i) = 0,
\label{concentration-mc}
\\
&(\rho_m\mu_m,w_i) = (\rho_m\nabla\phi_m,\nabla w_i) + (\rho_m \Psi_k^{\prime}(\phi_m),w_i),
\label{chemical-mc}
\end{align}
for all $i = 1,\ldots,m$ and $t \in [0,\widetilde{T}]$.
We observe that both systems \eqref{velocity-n_k-lim}--\eqref{chemical-n_k-lim} and \eqref{velocity-mc}--\eqref{chemical-mc} can be rewritten as systems of ODEs as in \eqref{ODE}, with same initial conditions.
By uniqueness of \eqref{ODE}, it follows that $(U,\Phi,\Upsilon) = (\bfu_m,\phi_m,\mu_m)$. Thus, every subsequence of $\Lambda(\widetilde{\bfu}_m^n,\widetilde{\phi}_m^n)$ admits a subsequence whose limit coincides with $\Lambda(\widetilde{\bfu}_m,\widetilde{\phi}_m)$, so the whole sequence $\Lambda(\widetilde{\bfu}_m^n,\widetilde{\phi}_m^n)$ converges strongly in $C([0,\widetilde{T}]; \bfV_m\times H_m)$ and its limit is exactly $\Lambda(\widetilde{\bfu}_m,\widetilde{\phi}_m)$. We deduce that the map $\Lambda$ is continuous.

Finally, by an application of the Schauder fixed point theorem, we conclude that, for any $m\in \mathbb{N}$, the map $\Lambda$ has a fixed point $(\bfu_m,\phi_m)$ on $C^1([0,\widetilde{T}];\bfV_m\times H_m)$, which solves the system \eqref{density_T}--\eqref{chemical_T} on $[0,\widetilde{T}]$.
\medskip

\textbf{2. Global existence of the approximate solution.}
We now show that the solution $(\rho_m, \bfu_m, \phi_m, \mu_m)$ constructed above can be extended from the local interval $[0,\widetilde{T}]$ to the whole interval $[0,T]$, for any fixed $T>0$. To this end, we first establish the following result.
\begin{proposition}
\label{Pro-EEm}
For any $k\geq k_0$,
let $(\rho_{m},\bfu_{m},\phi_{m},\mu_{m})$ be the solution to \eqref{density_T}--\eqref{chemical_T} defined in $[0,\widetilde{T}]$.
Then, there exist $m_k \in \mathbb{N}$ and a positive constant
$C_E$, depending on $\rho_{*}$, $\rho^{*}$, $\nu_\ast$, $m_\ast$, $\Omega$, $\|\bfu_{0}\|_{\bfL_\sigma^2(\Omega)}$, $\|\phi_{0}\|_{H^1(\Omega)}$, but independent of $m$, $k$ and $\widetilde{T}$, such that
\bq
\|\bfu_{m}\|_{C([0,\widetilde{T}]; \bfL_\sigma^2(\Omega))} + \|\phi_{m}\|_{C([0,\widetilde{T}];H^1(\Omega))}
\leq C_E,
\eq
for $m \geq m_k$.
\end{proposition}
\begin{proof}
First, we recall that the density $\rho_{m}$ satisfies
\bq\label{rhom-bel-abo}
0<\rho_*\leq \rho_m(x,t)\leq\rho^* \text{ for any } (x,t)\in \overline{\Omega}\times[0,\widetilde{T}].
\eq
By reasoning exactly as in the proof of Theorem \ref{Local-approx} to derive \eqref{Energy_Rest}, we obtain
\bq
\frac{\md }{\md t} E_k(\rho_m,\bfu_m,\phi_m) + \int_{\Omega} \nu(\phi_m)|\mathbb{D}(\bfu_m)|^2 + m(\phi_m) |\nabla \mu_m|^2 \, \md x = 0,
\label{Energy_m}
\eq
where $E_k$ is defined in \eqref{E_k}. We recall that the right-hand side $\mathcal{R}_m$ in \eqref{Energy_Rest} vanishes for fixed points of the map $\Lambda$. In particular, we immediately deduce that
\bq
    \frac{\md }{\md t} \overline{E}_k(\rho_m,\bfu_m,\phi_m)
    + \int_{\Omega} \nu(\phi_m)|\mathbb{D}(\bfu_m)|^2 + m(\phi_m) |\nabla \mu_m|^2 \, \md x = 0,
\label{Energy_m-1}
\eq
where $\overline{E}_k$ is defined in \eqref{E_k def}.
Integrating over the time interval $[0, t]$, for $t \leq \widetilde{T}$, we infer that
\begin{align}
&\int_{\Omega} \frac{1}{2} \rho_m(t)\left|\bfu_m(t)\right|^2  +\frac{1}{2}\rho_m (t) \left|\nabla \phi_m(t)\right|^2+\rho_m(t) \left(\Psi_k\left(\phi_m(t)\right) + C_0 \right) \, \md x
\notag
\\
&\qquad +\int_0^t \!\!\int_{\Omega} \nu\left(\phi_m\right)\left|\mathbb{D}(\bfu_m) \right|^2 \, \md x \, \md \tau
 +\int_0^t \!\!\int_{\Omega} m(\phi_m) \left|\nabla \mu_m\right|^2 \, \md x \, \md \tau
 \notag
\\
&\quad =\int_{\Omega} \frac{1}{2} \rho_{0 k}\left|\bfu_{0 m}\right|^2+\frac{1}{2}\rho_{0k} \left|\nabla \phi_{0 m}\right|^2+\rho_{0 k} \left(\Psi_k\left(\phi_{0 m}\right) + C_0 \right) \, \md x.
\label{Enrg_m}
\end{align}
Using the properties of the projector operator $P_m^1$ and $P_m^2$, together with \eqref{Psik-above2} and \eqref{rhom-bel-abo}, we find
$$
\begin{aligned}
\int_{\Omega} \frac{1}{2} \rho_{0 k}\left|\bfu_{0 m}\right|^2 & +\frac{1}{2}\rho_{0 k}\left|\nabla \phi_{0 m}\right|^2+\rho_{0 k} (\Psi_k\left(\phi_{0 m}\right) +C_0) \, \md x \\
& \leq \frac{\rho^*}{2}\|\bfu_0\|_{\bfL_\sigma^2(\Omega)}^2
+\frac{\rho^*}{2}\|\phi_0\|_{H^1(\Omega)}^2
+\rho^\ast \int_\Omega \Psi_k(\phi_{0m}) + C_0 \, \md x.
\end{aligned}
$$
By \eqref{Psik-above2}, we have $|\Psi_k(s_1)-\Psi_k(s_2)|\le C_k(1+|s_1|+|s_2|)|s_1-s_2|$ for all $s_1,s_2\in\mathbb{R}$. Hence,
$$
\int_\Omega |\Psi_k(\phi_{0m})-\Psi_k(\phi_0)| \, \md x\le C_k\left(|\Omega|^{\frac12}+\|\phi_{0m}\|_{L^2(\Omega)}+\|\phi_0\|_{L^2(\Omega)}\right)\|\phi_{0m}-\phi_0\|_{L^2(\Omega)}\to 0
$$
as $m\to\infty$, owing to \eqref{phi_0m}. Hence, there exists $m_k$ sufficiently large such that, for any $m \geq m_k$,
$$
\int_\Omega \Psi_k(\phi_{0m}) + C_0 \, \md x \leq
1+ \int_\Omega \Psi_k(\phi_{0}) + C_0 \, \md x.
$$
On the other hand, recalling that $|\phi_0| \leq 1$ almost everywhere in $\Omega$ and $F_k(s)\le F(s)$ for any $s \in [-1,1]$, we deduce that
$$
\int_\Omega \Psi_k(\phi_{0m}) + C_0 \, \md x \leq
1+ \int_\Omega \Psi(\phi_{0}) + C_0 \, \md x, \quad \forall \, m \geq m_k.
$$
Setting
$$
\widetilde{C}_E:= \rho^*+ \frac{\rho^*}{2}\|\bfu_0\|_{\bfL_\sigma^2(\Omega)}^2
+\frac{\rho^*}{2}\|\phi_0\|_{H^1(\Omega)}^2 + \rho^* \int_\Omega \Psi(\phi_{0}) + C_0 \, \md x,
$$
and using \eqref{Ass-num} and \eqref{KORN}, the following estimate
$$
\begin{aligned}
\frac{\rho_*}{2}\|\bfu_m(t)\|_{\bfL_\sigma^2(\Omega)}^2 & +\frac{\rho_*}{2} \|\nabla \phi_m(t)\|_{L^2(\Omega)}^2
+ \frac{\nu_\ast}{2}\int_0^t\!\! \int_{\Omega} \left|\nabla \bfu_m \right|^2 \, \md x \, \md \tau
+ m_\ast \int_0^t \!\!\int_{\Omega} \left|\nabla \mu_m\right|^2 \, \md x \, \md \tau
\leq \widetilde{C}_E
\end{aligned}
$$
holds for any $t \leq \widetilde{T}$ and any $m \geq m_k$.

Next, in light of \eqref{density_T} and \eqref{concentration_T} with $w=1$, it follows that
\bq
\label{relmasscons-m}
\int_\Omega (\rho_m \phi_m) (t) \, \md x =
\int_\Omega \rho_{0k} \phi_{0m} \, \md x, \quad \forall \, t \leq \widetilde{T}
\eq
Hence, owing to \eqref{uphi_0m-0} and \eqref{phi_0m}, we deduce that
$$
\left| \int_\Omega (\rho_m \phi_m) (t) \, \md x \right|=
\left|
\int_\Omega \rho_{0k} \phi_{0m} \, \md x\right|
\leq \rho^\ast \sqrt{|\Omega|} \| \phi_0\|_{L^2(\Omega)},
$$
for any $t \leq \widetilde{T}$.
Therefore, recalling \eqref{mass-rho-m}, an application of Lemma \ref{Generalized Poincare} entails that there exists a positive constant $C_E$
 depending on $\rho_*$, $\rho^*$, $\Omega$, $\nu_\ast$, $m_\ast$,
 $\| \bfu_0 \|_{\bfL_\sigma^2(\Omega)}$, $ \|\phi_0\|_{H^1(\Omega)}$ such that
$$
\max _{0 \leq t \leq \widetilde{T}} \|\bfu_m(t)\|_{\bfL_\sigma^2(\Omega)}
+\max _{0 \leq t \leq \widetilde{T}} \|\phi_m(t) \|_{H^1(\Omega)}
\leq C_E
$$
and
$$
\int_0^{\widetilde{T}} \!\!\int_{\Omega} \left|\nabla \bfu_m \right|^2 \, \md x \, \md \tau
+ \int_0^{\widetilde{T}} \!\!\int_{\Omega} \left|\nabla \mu_m\right|^2 \, \md x \, \md \tau \leq C_E,
$$
for any $m \geq m_k$.
\end{proof}

We now extend the solution to an arbitrary interval $[0,T]$. Assume that a solution to \eqref{density_T}--\eqref{chemical_T} exists on $[0,t_0]$, for some $t_0\in(0,T)$. Since \eqref{Energy_m-1} and \eqref{relmasscons-m} hold on any interval of existence, the bounds in Proposition \ref{Pro-EEm} are valid on $[0,t_0]$ with the same constant $C_E$. In addition, by \eqref{injDr}, \eqref{Stokes-est}, \eqref{rev_Sob} and \eqref{estim_density},
$$
\max_{t\in[0,t_0]}\|\nabla\rho_m(t)\|_{L^\infty(\Omega)}\le \sqrt3\,\|\nabla\rho_{0k}\|_{L^\infty(\Omega)}\exp\left(CK_mC_E T\right).
$$
Since these bounds are independent of $t_0$, the argument of Part 1 can be repeated with initial time $t_0$. The corresponding existence time $\delta$ is chosen as $\widetilde{T}$ in Part 1, with $\|\nabla\rho_{0k}\|_{L^\infty(\Omega)}$ replaced by the right-hand side of the above estimate. Hence, $\delta>0$ depends on $m$, $k$ and $T$, but not on $t_0$, and we obtain a solution on $[t_0,t_0+\delta]$. After finitely many steps, we obtain a solution on $[0,T]$. Since $T>0$ is arbitrary, the approximate solution exists on $[0,\infty)$ for any $m\geq m_k$.
The proof of Theorem \ref{Local-approx} is complete.
\end{proof}

\subsection{Uniform estimates}
In this subsection, we establish several estimates on the semi-Galerkin approximation $(\rho_m,\bfu_m,\phi_m,\mu_m)$ that are uniform with respect to the parameter $m$, for any $m \geq m_k$.
These estimates provide the compactness framework needed in the next subsection to pass to the limit as $m\to\infty$.

First, we recall that
\bq\label{rhom-bel-abo-2}
0<\rho_*\leq \rho_m(x,t)\leq\rho^* \text{ for any } (x,t)\in \overline{\Omega}\times[0,T].
\eq
Besides,
from Proposition \ref{Pro-EEm}, there exists a constant $C_E>0$ such that
\bq
\label{eq_279}
\|\bfu_m\|_{L^{\infty}(0,T;\bfL_\sigma^2(\Omega))}
\leq C_E,
\quad
\|\bfu_m\|_{L^2(0,T;\bfH^1_{0,\sigma}(\Omega))}\leq  C_E,
\eq
and
\bq
\| \phi_m\|_{L^{\infty}(0,T;H^1(\Omega))}\leq C_E,
\quad
\|\nabla\mu_m\|_{L^2(0,T;L^2(\Omega))}\leq C_E.
\label{eq_280}
\eq
Here, $C_E$ depends on the parameters of the system, $\|\bfu_{0}\|_{\bfL_\sigma^2(\Omega)}$, $\|\phi_{0}\|_{H^1(\Omega)}$, but is independent of $m$, $k$ and $T$.

\begin{proposition}
\label{Prop-boundm}
For any $T>0$,
the sequence $(\rho_m, \bfu_m,\phi_m,\mu_m)$ satisfies the following estimates:
\begin{align}
&\|\nabla\rho_m\|_{L^{\infty}(0,T;L^{\infty}(\Omega))} \leq C,
\label{rhoW1inf-m}
\\
&\| \partial_t \rho_m\|_{L^{\infty}(0,T;L^2(\Omega))} \leq C,
\label{par_rho_L2-m}
\\
&\|\mu_m\|_{L^{4}(0,T;L^2(\Omega))} \leq C,
\\
&\|\mu_m\|_{L^{2}(0,T;H^1(\Omega))} \leq C,
\\
&\| \phi_m \|_{L^4(0,T;H^2(\Omega))} \leq C,
\label{E7_phi_m}
\\
\label{Psik-mL6}
&\|\Psi_k^{\prime}(\phi_m)\|_{L^{\infty}(0,T;L^6(\Om))}
\leq C,
\\
&\|\bfu_m\|_{B_{2,\infty}^{\frac{1}{4}}(0,T;\bfL_{\sigma}^2(\Omega))} \leq C
\label{E9_u_m}
\end{align}
for some positive constant $C$ depending on $T$, $k$, the norms of the initial datum and the parameters of the system.  Furthermore, there exists a positive constant $\widetilde{C}$ independent of $m$ and $k$ such that
\begin{equation}
\|\phi_m\|_{B_{\infty,\infty}^{\frac{1}{4}}(0,T;L^2(\Omega))} \leq \widetilde{C}. \label{E8_phi_m}
\end{equation}
\end{proposition}

\begin{proof} The argument is divided in several steps. Throughout this proof, $C$ denotes a generic constant that may depend on $k$.
\medskip

\textbf{1. Estimates of the density $\rho_m$}. Since $\bfu_m$ is uniformly bounded in $L^{\infty}(0,T;\bfL_\sigma^2(\Omega))$ and in $L^2(0,T;\bfH_{0,\sigma}^1(\Omega))$,
the property \eqref{Stokes-est-k} of the Stokes regularization $\bfA_k^{-1}$ yields that
\bq
\| \bfv_m\|_{L^\infty(0,T; D(\bfA))} \leq  C_k
\|\bfu_m\|_{L^\infty(0,T;\bfL^2_{\sigma}(\Omega))} \leq C_k C_E
\eq
and
\bq
\| \bfv_m\|_{L^2(0,T; D(\bfA^{3/2}))} \leq  C_k
\|\bfu_m\|_{L^2(0,T;\bfH^1_{0,\sigma}(\Omega))} \leq C_k C_E.
\eq
By \eqref{injDr} and the Sobolev embedding
$H^3(\Omega) \hookrightarrow W^{1,\infty}(\Omega)$,
we infer that
\bq
\label{vm-w1inf}
\| \bfv_m\|_{L^\infty(0,T; H^2(\Omega))} \leq C,
\quad
\| \bfv_m\|_{L^2(0,T; W^{1,\infty}(\Omega))} \leq C,
\eq
for some $C$ depending on $k$, $\Omega$ and $C_E$.
Then, according to \eqref{uphi_0m-0} and \eqref{density_T}, we also deduce that
\bq
\max_{0\leq t \leq T} \|\nabla\rho_m(t)\|_{L^{\infty}(\Omega)}
\leq \sqrt{3} \|\nabla\rho_{0k}\|_{L^{\infty}(\Omega)}
\exp\left(\int_0^T \|{{\bfv}_m(\tau)}\|_{W^{1,\infty}(\Omega)} \, \md \tau\right)\leq C
\label{density_L^infity_T_x},
\eq
for some constant $C$ depending on $k$, $T$, $C_E$ and $\| \nabla \rho_{0k}\|_{L^\infty(\Omega)}$.

Moreover, by using \eqref{density_T} together with \eqref{vm-w1inf} and \eqref{density_L^infity_T_x}, we immediately obtain
$$
\|\partial_t\rho_m\|_{L^\infty(0,T;L^2(\Omega))}
\le
\|\bfv_m\cdot\nabla\rho_m\|_{L^\infty(0,T;L^2(\Omega))}
\le C.
$$

\textbf{2. Estimates of the chemical potential $\mu_m$ and concentration $\phi_m$}. Taking $w = \mu_m$ in \eqref{chemical_T}, and using \eqref{Psik-above2}, we have
\begin{align*}
\rho_* \|\mu_m\|_{L^2(\Omega)}^2
&\le \rho^*\|\nabla \phi_m\|_{L^2(\Omega)} \|\nabla \mu_m\|_{L^2(\Omega)}
    + \rho^* \|\Psi_k'(\phi_m)\|_{L^2(\Omega)} \|\mu_m\|_{L^2(\Omega)}
    \\
&\le \rho^*\|\nabla \phi_m\|_{L^2(\Omega)} \|\nabla \mu_m\|_{L^2(\Omega)}
    + 2 \rho^\ast C_k \bigl( 1 + \|\phi_m\|_{L^2(\Omega)} \bigr) \|\mu_m\|_{L^2(\Omega)}.
\end{align*}
In light of \eqref{eq_280}, we get
\[
\|\mu_m\|_{L^2(\Omega)}^2
\le C \bigl( 1 + \|\nabla \mu_m\|_{L^2(\Omega)} \bigr),
\]
which entails that
\bq
\label{mum-L4}
\|\mu_m\|_{L^4(0,T;L^2(\Om))}\le C.
\eq
The latter, together with \eqref{eq_280}, also yields
\bq
\label{mum-H1}
\|\mu_m\|_{L^2(0,T;H^1(\Om))}\le C.
\eq
Furthermore, by a direct application of \eqref{Psik-above2}, \eqref{eq_280} also implies that
\bq
\label{Psik-mL2}
\|\Psi_k^{\prime}(\phi_m)\|_{L^{\infty}(0,T;L^6(\Om))}
\leq C.
\eq

We now choose $w=-\Delta \phi_m$ in \eqref{chemical_T}. After integrating by parts, we find
$$
(\rho_m\mu_m,-\Delta \phi_m)
= ( \rho_m \Delta \phi_m ,\Delta \phi_m )
+ (\nabla \rho_m \cdot \nabla \phi_m, \Delta \phi_m)
+(\rho_m \Psi_k^{\prime}(\phi_m),-\Delta \phi_m),
$$
By \eqref{rhom-bel-abo-2}, 
\begin{align*}
    \rho_\ast \| \Delta \phi_m\|_{L^2(\Omega)}^2
    &\leq
    |(\rho_m\mu_m,\Delta \phi_m)|
    +|(\rho_m \Psi_k^{\prime}(\phi_m),\Delta \phi_m)|
    +|( \nabla \rho_m \cdot \nabla \phi_m, \Delta \phi_m)|
    \\
    &\leq \rho^\ast \| \mu_m\|_{L^2(\Omega)} \| \Delta \phi_m\|_{L^2(\Omega)} +
     \rho^\ast \| \Psi_k^{\prime}(\phi_m)\|_{L^2(\Omega)} \| \Delta \phi_m\|_{L^2(\Omega)}
     \\
     &\quad
    + \| \nabla \rho_m\|_{L^\infty(\Omega)}
    \| \nabla \phi_m\|_{L^2(\Omega)}
\| \Delta \phi_m\|_{L^2(\Omega)}.
\end{align*}
Hence, we derive from \eqref{eq_280}, \eqref{density_L^infity_T_x}, \eqref{mum-L4} and \eqref{Psik-mL2} that
\begin{equation}
    \| \phi_m\|_{L^4(0,T;H^2(\Omega))} \leq C.
\end{equation}

\textbf{3. Time-translation estimates of the velocity $\bfu_m$}. We multiply \eqref{density_T} by $\bfu_m\cdot\bfw$, where $\bfw\in\bfV_m$, and integrate over $\Om$, obtaining
\bq
\int_\Omega \partial_t\rho_m \bfu_m\cdot \bfw \, \md x
+  \int_\Omega \operatorname{div}(\bfv_m\rho_m)
\bfu_m \cdot \bfw \, \md x = 0.
\label{Density_uw}
\eq
By summing \eqref{Density_uw} and \eqref{velocity_T}, we find
\bal
\int_{\Omega} & \partial_t(\rho_m \bfu_m)\cdot \bfw \, \md x
+ \int_{\Omega} \operatorname{div}(\rho_m \bfv_m \otimes \bfu_m)\cdot \bfw \, \md x
+ \int_{\Omega} \nu(\phi_m) \mathbb{D} (\bfu_m) : \nabla \bfw \, \md x\nn \\
&= \int_{\Omega} \frac{1}{2}\nabla\rho_m |\nabla\phi_m|^2 \cdot \bfA_k^{-1} \bfw  + \rho_m\mu_m\nabla\phi_m\cdot\bfA_k^{-1} \bfw -\rho_m \nabla \Psi_k(\phi_m)\cdot\bfA_k^{-1} \bfw \, \md x.\label{Density+velocity}
\eal
Integrating \eqref{Density+velocity} on the time interval $(t,t+h)$, where $t \in [0,T-h]$,
and subsequently taking $\bfw = \bfu_m(t+h) - \bfu_m(t)$,
we arrive at
\bal
&\int_\Omega \rho_m(t+h) |\bfu_m(t+h) - \bfu_m(t)|^2 \, \md x \notag
\\
&\quad = \int_\Omega -(\rho_m(t+h) - \rho_m(t)) \bfu_m(t)\cdot (\bfu_m(t+h) - \bfu_m(t)) \, \md x
\nn\\
&\qquad +   \int_t^{t+h} \!\!\int_\Omega -\operatorname{div}(\rho_m(\tau) \bfv_m(\tau) \otimes \bfu_m(\tau))\cdot (\bfu_m(t+h) - \bfu_m(t)) \, \md x \, \md \tau
\nn\\
&\qquad +  \int_t^{t+h}\!\! \int_\Omega -\nu(\phi_m(\tau)) \mathbb{D} (\bfu_m)(\tau) : \nabla (\bfu_m(t+h) - \bfu_m(t)) \, \md x \, \md \tau
\nn\\
&\qquad  + \int_t^{t+h}\!\!\int_{\Omega} \frac{1}{2}\nabla\rho_m(\tau) |\nabla\phi_m(\tau)|^2 \cdot \bfA_k^{-1} (\bfu_m(t+h)-\bfu_m(t)) \, \md x \, \md \tau
\nn\\
&\qquad + \int_t^{t+h} \!\!\int_\Omega \rho_m(\tau)\mu_m(\tau)\nabla \phi_m(\tau) \cdot \bfA_k^{-1} (\bfu_m(t+h) - \bfu_m(t)) \, \md x \, \md \tau
\nn \\
&\qquad + \int_t^{t+h} \!\!\int_\Omega -\rho_m(\tau)\Psi_k'(\phi_m(\tau)) \nabla \phi_m(\tau)  \cdot \bfA_k^{-1}(\bfu_m(t+h) - \bfu_m(t)) \, \md x \, \md \tau
\nn
\\
&  \quad =I_1(t)+I_2(t)+I_3(t)+I_4(t)+I_5(t)+I_6(t). \label{Translation}
\eal
It follows along the same lines of \cite[page 210]{GT20} that
$$
\int_{0}^{T-h} |I_j(t)| \, \md t \leq C h^{\frac{1}{2}} \quad \text{for } j=1,2,3,
$$
where $C$ is a constant independent of $m$. Concerning $I_4(t)$, by using \eqref{eq_280}, \eqref{vm-w1inf} and \eqref{density_L^infity_T_x}, we have
\begin{align*}
    |I_4(t)| &= \left|\int_t^{t+h}\!\!\int_{\Omega} \frac{1}{2}\nabla\rho_m(\tau) |\nabla\phi_m(\tau)|^2 \cdot \bfA_k^{-1}(\bfu_m(t+h)-\bfu_m(t)) \, \md x \, \md \tau\right|\\
    &\leq \int_t^{t+h} \frac{1}{2}\|\nabla\rho_m(\tau)\|_{L^{\infty}(\Om)} \|\nabla\phi_m(\tau)\|_{L^2(\Om)}^2 \, \md \tau \, \| \bfA_k^{-1}(\bfu_m(t+h)-\bfu_m(t))\|_{L^{\infty}(\Om)}
    \\
    &\leq \frac{1}{2} \|\nabla\rho_m\|_{L^{\infty}(0,T; L^{\infty}(\Om))} \|\phi_m\|_{L^\infty(0,T;H^1(\Om))}^2 h \left(\| \bfv_m(t+h)\|_{L^{\infty}(\Om)}+\|\bfv_m(t)\|_{L^{\infty}(\Om)}\right)
    \\
    &\leq C h.
\end{align*}
Hence, we immediately deduce that
\bq
\int_0^{T-h} |I_4(t)| \, \md t\leq C h. \label{u_I_3}
\eq
Next, by exploiting \eqref{rhom-bel-abo-2}, \eqref{eq_280}, \eqref{vm-w1inf}, \eqref{mum-L4} and \eqref{Psik-mL2}, we obtain
\begin{align*}
    |I_5(t)+I_6(t)|
    &\leq
    \left| \int_t^{t+h} \!\!\int_\Omega \rho_m(\tau)\mu_m(\tau)\nabla \phi_m(\tau) \cdot \bfA_k^{-1} (\bfu_m(t+h) - \bfu_m(t)) \, \md x \, \md \tau \right|
    \\
    &\quad + \left|\int_t^{t+h}\!\! \int_\Omega -\rho_m(\tau)\Psi_k'(\phi_m(\tau)) \nabla \phi_m(\tau)  \cdot \bfA_k^{-1}(\bfu_m(t+h) - \bfu_m(t)) \, \md x \, \md \tau \right |\\
    &\leq
    \rho^* \int_t^{t+h}  \|\mu_m(\tau)\|_{L^2(\Om)} 
    \|\nabla \phi_m(\tau) \|_{L^2(\Om)} \, \md \tau \, \|\bfA_k^{-1} (\bfu_m(t+h) - \bfu_m(t))\|_{L^{\infty}(\Om)}\\
    &\quad +
    \rho^* \int_t^{t+h}  \|\Psi_k^{\prime}(\phi_m(\tau))\|_{L^2(\Om)} \|\nabla \phi_m(\tau)  \|_{L^2(\Om)} \, \md \tau \, \|\bfA_k^{-1}(\bfu_m(t+h) - \bfu_m(t))\|_{L^{\infty}(\Om)}\\
    &\leq \rho^* C \int_t^{t+h} \left( 1+ \|\mu_m(\tau)\|_{L^2(\Om)} \right) \, \md \tau \,(\|\bfv_m(t+h)\|_{L^{\infty}(\Om)} + \|\bfv_m(t)\|_{L^{\infty}(\Om)})\\
    &\leq C h^\frac34,
\end{align*}
which, in turn, gives
\bq
\int_0^{T-h} |I_5(t)+I_6(t)| \, \md t \leq C h^\frac34.\label{u_I_6}
\eq
We conclude from the previous estimates that
\bq
\|\bfu_m\|_{B_{2,\infty}^{\frac{1}{4}}(0,T;\bfL_{\sigma}^2(\Omega))} \leq C.
\eq

\textbf{4. Time-translation estimate of the concentration $\phi_m$}. We multiply \eqref{density_T} by
$\phi_m w$, where $w\in H_m$, and integrate over $\Omega$. This gives
\bal
\int_\Omega \partial_t\rho_m \phi_m w \, \md x
+
\int_\Omega \operatorname{div} (\rho_m\bfv_m) \, \phi_m w
\, \md x
=0, \quad \forall \, t \in (0,T).
\label{rho_phi_transport}
\eal
By summing \eqref{concentration_T} and \eqref{rho_phi_transport}, we obtain
\bal
\int_\Omega \partial_t(\rho_m\phi_m) w \, \md x
+
\int_\Omega \operatorname{div}(\rho_m\bfv_m\phi_m) w \, \md x
+
\int_\Omega m (\phi_m)  \nabla\mu_m\cdot\nabla w \, \md x
=0, \quad \forall \, t \in (0,T).
\label{rho_phi_sum}
\eal
Integrating \eqref{rho_phi_sum} on the time interval $(t,t+h)$, where
$t\in[0,T-h]$, we find
\bal
&(\rho_m(t+h)\phi_m(t+h)-\rho_m(t)\phi_m(t),w)
\nn \\
&\quad =
-\int_t^{t+h}\!\! \int_\Omega
\operatorname{div}
\bigl(
\rho_m(\tau)\bfv_m(\tau)\phi_m(\tau)
\bigr)
w \, \md x \, \md \tau
-\int_t^{t+h} \!\!\int_\Omega
m(\phi_m) \nabla\mu_m(\tau)\cdot\nabla w
\, \md x \, \md \tau
\nn\\
&\quad =
\int_t^{t+h} \!\!\int_\Omega
\rho_m(\tau)\bfv_m(\tau)\phi_m(\tau)\cdot\nabla w
\, \md x \, \md \tau
-\int_t^{t+h} \!\!\int_\Omega
m(\phi_m) \nabla\mu_m(\tau)\cdot\nabla w
\, \md x \, \md \tau .
\label{Translation_phi}
\eal
We take \( w=\phi_m(t+h)-\phi_m(t)\), and we rewrite the above equation as follows
\bal
&\int_\Omega
\rho_m(t+h)
|\phi_m(t+h)-\phi_m(t)|^2
\, \md x
\nn\\
&\quad =
- \int_\Omega
(\rho_m(t+h)-\rho_m(t))
\phi_m(t)
(\phi_m(t+h)-\phi_m(t))
\, \md x
\nn\\
&\qquad
+
\int_t^{t+h}\!\!
\int_\Omega
\rho_m(\tau)\bfv_m(\tau)\phi_m(\tau)
\cdot
\nabla(\phi_m(t+h)-\phi_m(t))
\, \md x \, \md \tau
\nn\\
&\qquad
-
\int_t^{t+h}\!\!
\int_\Omega
m(\phi_m) \nabla\mu_m(\tau)
\cdot
(\nabla\phi_m(t+h)-\nabla\phi_m(t))
\, \md x \, \md \tau
\nn \\
&\quad =J_1(t)+J_2(t)+J_3(t).
\label{Translation_phi_2}
\eal
By exploiting the transport equation, we rewrite $J_1(t)$ as follows
\bal
J_1(t)
&=
\int_\Omega
\int_t^{t+h}
\operatorname{div}
(\rho_m(\tau)\bfv_m(\tau))
\, \md \tau\,
\phi_m(t)
(\phi_m(t+h)-\phi_m(t))
\, \md x
\nn\\
&=
-\int_t^{t+h} \!\!
\int_\Omega
\rho_m(\tau)\bfv_m(\tau)
\cdot
\nabla
\Bigl(
\phi_m(t)
(\phi_m(t+h)-\phi_m(t))
\Bigr)
\, \md x \, \md \tau.
\eal
Following \cite[page 211]{GT20}, it easily follows from \eqref{rhom-bel-abo-2}, \eqref{eq_279}, and \eqref{eq_280} that
\begin{align*}
|J_1(t)|+|J_2(t)|&\le C\rho^*\int_t^{t+h}\|\nabla \bfv_m(\tau)\|_{L^2(\Omega)} \, \md \tau\;\Big(\sup_{s\in[0,T]}\|\phi_m(s)\|_{H^1(\Omega)}\Big)^2\\
&\le C h^{\frac12}\|\nabla \bfu_m\|_{L^2(0,T;L^2(\Omega))}\le
\widetilde{C} h^{\frac12},
\end{align*}
and
\begin{align*}
|J_3(t)|&\le 2m^*\sup_{s\in[0,T]}\|\nabla\phi_m(s)\|_{L^2(\Omega)}\int_t^{t+h}\|\nabla\mu_m(\tau)\|_{L^2(\Omega)} \, \md \tau
\\
& \le C h^{\frac12}\|\nabla\mu_m\|_{L^2(0,T;L^2(\Omega))}\le
\widetilde{C} h^{\frac12},
\end{align*}
where $\widetilde{C}$ only depends on $C_E$, $\Omega$ and the parameters of the system.
Here, we have also used that $\| \bfv_m\|_{L^3(\Omega)}\le C\|\nabla \bfv_m\|_{L^2(\Omega)}$ by Sobolev embedding and $\|\nabla \bfv_m\|_{L^2(\Omega)} \leq \| \nabla \bfu_m\|_{L^2(\Omega)}$ by \eqref{Stokes-est} with $r=1$.
Therefore,
\begin{equation}
\label{transl-est-phi}
\sup_{0\leq t\leq T-h}
\|\phi_m(t+h)-\phi_m(t)\|_{L^2(\Omega)}
\leq
\widetilde{C} \, h^{\frac14},
\end{equation}
which entails that
\bq
\label{phim-besov}
\|\phi_m\|_{B^{\frac14}_{\infty,\infty}(0,T;L^2(\Om))}
\leq
\widetilde{C},
\eq
where $\widetilde{C}$ depends only on $\Omega$, $\rho_*$, $\rho^*$, $m^*$, $C_E$ and $T$. In particular, $\widetilde{C}$ is independent of $m$, $k$ and $h$.

This concludes the proof of Proposition \ref{Prop-boundm}.
\end{proof}

\subsection{Passing to the limit in $m$.}
In this subsection, we pass to the limit as $m\to\infty$ in the semi-Galerkin approximation. The uniform bounds derived above yield the necessary compactness properties to obtain a global weak solution to the regularized problem
\eqref{EA-I1}--\eqref{EA-I5}.

Passing to  suitable subsequences as the case may be, the following convergences hold:
\bal
\rho_m &\rightharpoonup \rho_k  \quad \text{ weak-star in } L^\infty(\Omega \times (0,T)),\\
\nabla\rho_m &\rightharpoonup \nabla\rho_k  \quad\text{ weak-star in } L^\infty(\Omega \times (0,T); \mathbb{R}^3),\\
\partial_t \rho_m &\rightharpoonup \partial_t \rho_k \quad\text{ weak-star in } L^\infty(0,T; L^2(\Omega)),\\
\bfu_m &\rightharpoonup \bfu_k \quad \text{ weak-star in } L^\infty(0,T; \bfL_{\sigma}^2(\Omega)),\\
\bfu_m &\rightharpoonup \bfu_k \quad\text{ weakly in } L^2(0,T; \bfH^1_{0,\sigma}(\Omega)),\\
\phi_m &\rightharpoonup \phi_k \quad \text{ weak-star in } L^\infty(0,T; H^1(\Omega)),\\
\phi_m &\rightharpoonup \phi_k \quad \text{ weakly in } L^4(0,T; H^2(\Omega)),\\
\mu_m &\rightharpoonup \mu_k  \quad\text{ weakly in } L^4(0,T; L^2(\Omega)),\\
\mu_m &\rightharpoonup \mu_k \quad \text{ weakly in } L^2(0,T; H^1(\Omega)).
\eal
In light of \eqref{eq_279}, \eqref{E7_phi_m}, \eqref{E9_u_m} and \eqref{E8_phi_m}, we deduce from Lemma \ref{Lions-Simon} that
\bal
\label{strong_u_m}
\bfu_m &\to \bfu_k \quad \text{ strongly in } L^2(0,T; L^q(\Omega; \mathbb{R}^3)),\ \forall \, q \in [2,6), \\
\label{strong_phi_m-1}
\phi_m &\to \phi_k\quad \text{ strongly in } L^4(0,T; W^{1,q}(\Omega)),\ \forall \, q \in [2,6), \\
\label{strong_phi_m-2}
\phi_m &\to \phi_k \quad \text{ strongly in } C([0,T]; L^q(\Omega)),\ \forall \, q \in [2,6).
\eal
Thanks to \eqref{rho_0m-0}, \eqref{rhoW1inf-m} and \eqref{par_rho_L2-m}, the strong convergence of the density is obtained from the Aubin-Lions lemma which entails that
\bq
\label{strong_rho_m}
\rho_m \to \rho_k \quad \text{strongly in } C([0,T];L^r(\Omega)), \ \forall \, r \in [1,\infty).
\eq
As a consequence of the above convergences, we deduce that
\bal
\rho_m \bfu_m &\to \rho_k \bfu_k
&& \text{strongly in } L^2(0,T;L^q(\Omega; \mathbb{R}^3)),\ \forall \, q \in [2,6),\\
\rho_m \phi_m &\to \rho_k \phi_k
&& \text{strongly in } C([0,T];L^q(\Omega)),\ \forall \, q \in [2,6),\\
\nabla\rho_m |\nabla\phi_m|^2 &\rightharpoonup \nabla\rho_k|\nabla\phi_k|^2 && \text{weakly in } L^2(0,T;L^2(\Omega; \mathbb{R}^3)),\\
\nu(\phi_m)\mathbb{D}(\bfu_m) &\rightharpoonup \nu(\phi_k)\mathbb{D}(\bfu_k) && \text{weakly in } L^2(0,T;L^2(\Omega; \mathbb{R}^{3\times 3})),\\
\rho_m \mu_m &\rightharpoonup \rho_k \mu_k && \text{weakly in } L^2(0,T;L^2(\Omega)),\\
\rho_m \mu_m \nabla \phi_m &\rightharpoonup \rho_k \mu_k \nabla \phi_k && \text{weakly in } L^{\frac{4}{3}}(0,T;L^{2}(\Omega; \mathbb{R}^3)),\\
\rho_m \Psi_k^{\prime}(\phi_m) &\rightharpoonup  \rho_k \Psi_k^{\prime}(\phi_k) && \text{weak-star in }  L^\infty(0,T;L^2(\Omega)),\\
\rho_m \Psi_k^{\prime}(\phi_m)\nabla \phi_m &\rightharpoonup \rho_k \Psi_k^{\prime}(\phi_k)\nabla \phi_k && \text{weakly in } L^2(0,T;L^{2}(\Omega; \mathbb{R}^3)),\\
m(\phi_m)\nabla \mu_m &\rightharpoonup m(\phi_k)\nabla \mu_k && \text{weakly in } L^2(0,T;L^2(\Omega; \mathbb{R}^3)).
\eal
Since the operator $\mathbf A_k^{-1}$ is linear, bounded from $\bfL^2_\sigma(\Omega)$ into $D(\bfA)$, we infer from \eqref{strong_u_m} that
\bal
\bfv_m=\mathbf A_k^{-1} \bfu_m &\to \bfv_k=\mathbf A_k^{-1} \bfu_k \qquad \text{strongly in } L^2(0,T; D(\bfA)),
\eal
which, together with \eqref{strong_u_m}, \eqref{strong_phi_m-1}, and \eqref{strong_rho_m}, also implies
\bal
\rho_m \bfv_m \otimes \bfu_m &\to \rho_k \bfv_k \otimes \bfu_k \quad \text{ strongly in } L^{1}(0,T;L^2(\Omega; \mathbb{R}^{3\times 3})),\\
\rho_m \bfv_m \phi_m &\to \rho_k \bfv_k \phi_k \quad \text{ strongly in } L^2(0,T;L^2(\Omega; \mathbb{R}^3)).
\eal
Passing to the limit as $m \to \infty$ in \eqref{density_T}, \eqref{velocity_T}, \eqref{concentration_T} and \eqref{chemical_T},
we obtain
\bq
\int_0^T \!\!\int_\Omega \rho_k \partial_t \psi \, \md x \, \md t
+
\int_0^T \!\!\int_\Omega \rho_k \bfv_k \cdot \nabla \psi \, \md x \, \md t
=0
\label{trasport_k}
\eq
for all $\psi \in C_c^\infty(\Omega \times (0,T))$,
\begin{align}
&- \int_0^T \!\! \int_{\Omega} \rho_k \bfu_k \cdot \partial_t \bfw \, \md x \, \md t
- \int_0^T \!\!\int_{\Omega} \rho_k \bfv_k \otimes \bfu_k: \nabla \bfw \, \md x \, \md t
+\int_0^T\!\! \int_{\Omega} \nu(\phi_k) \D(\bfu_k): \nabla \bfw \, \md x \, \md t
\nn
\\
&\quad =
\int_{\Omega} \rho_{0k} \bfu_{0} \cdot \bfw(0) \, \md x
+\int_0^T \!\!\int_{\Omega} \frac12 \nabla \rho_k |\nabla \phi_k|^2 \cdot \bfA^{-1}_k \bfw \, \md x \, \md t
\nn
\\
&\qquad +\int_0^T \!\!\int_{\Omega}  \rho_k \mu_k \nabla \phi_k \cdot \bfA^{-1}_k \bfw \, \md x \, \md t
- \int_0^T \!\!\int_{\Omega} \rho_k \Psi_k'(\phi_k) \nabla \phi_k \cdot \bfA^{-1}_k \bfw \, \md x \, \md t
\label{velocity_K}
\end{align}
for all $\bfw \in C_c^1([0,T); H^2(\Omega; \mathbb{R}^3) \cap \bfH^1_{0,\sigma}(\Omega))$,
\begin{align}
&-\int_0^T \!\!\int_{\Omega} \rho_k \phi_k \partial_t w \, \md x \, \md t
- \int_0^T \!\!\int_{\Omega} \rho_k \bfv_k \phi_k \cdot \nabla w  \, \md x \, \md t  + \int_0^T \!\!\int_{\Omega} m(\phi_k) \nabla \mu_k \cdot \nabla w \, \md x \, \md t \nn \\
&\quad = \int_{\Omega} \rho_{0k} \phi_{0} w(0) \, \md x
\label{concentration_k}
\end{align}
for all $w \in C_c^1([0,T); H^1(\Omega))$,
and
\begin{align}
\int_0^T\!\!\int_\Omega \rho_k\mu_k  v \, \md x \, \md t =\int_0^T \!\!\int_\Omega \rho_k\nabla\phi_k\cdot \nabla v \, \md x \, \md t  +
\int_0^T \!\!\int_\Omega \rho_k \Psi_k^{\prime}(\phi_k) v \, \md x \, \md t
\label{chemical_K}
\end{align}
for any $v\in L^2(0,T; H^1(\Omega))$.

Now, thanks to the regularity of $\phi_k$ and $\rho_k$, we can infer from \eqref{chemical_K} that
\begin{align}
\label{MU_K}
&- \operatorname{div}(\rho_k \na \phi_k)+
\rho_k F_k^{\prime} (\phi_k) - \theta_0 \rho_k \phi_k
=  \rho_k \mu_k  \quad \text{a.e. in } \Omega \times (0,T),
\end{align}
and
\begin{align}
&\p_{\bfn} \phi_k = 0 \quad \text{a.e. in } \partial\Omega \times (0,T).
\label{MU_K_2}
\end{align}
As a consequence, by recalling \eqref{formuladiv}, we can rewrite
\begin{align*}
\rho_k \mu_k \nabla \phi_k
&=
- \operatorname{div}(\rho_k \na \phi_k) \nabla \phi_k +
\rho_k \Psi_k^{\prime} (\phi_k) \nabla \phi_k
\\
&=
- \operatorname{div}(\rho_k \nabla \phi_k \otimes \nabla \phi_k) + \rho_k \nabla \left( \frac12 |\nabla \phi_k|^2 \right) +
\rho_k \nabla \Psi_k (\phi_k),
\end{align*}
and 
$$
\frac12|\nabla\phi_k|^2\nabla\rho_k+\rho_k\nabla\left(\frac12|\nabla\phi_k|^2\right)=\nabla\left(\frac12\rho_k|\nabla\phi_k|^2\right).
$$ 
Since $\bfA_k^{-1}\bfw$ is divergence-free and vanishes on $\partial\Omega$, we have $\int_\Omega\nabla\left(\frac12\rho_k|\nabla\phi_k|^2\right)\cdot\bfA_k^{-1}\bfw \, \md x=0$. Then, integrating by parts the term involving $\operatorname{div}(\rho_k \nabla \phi_k \otimes \nabla \phi_k)$, we deduce that
\eqref{velocity_K} is equivalent to
\bal
&- \int_0^T \!\!\int_{\Omega} \rho_k \bfu_k \cdot \partial_t \bfw \, \md x \, \md t
- \int_0^T \!\!\int_{\Omega} \rho_k \bfv_k \otimes \bfu_k: \nabla \bfw \, \md x \, \md t
+\int_0^T \!\!\int_{\Omega} \nu(\phi_k) \D(\bfu_k): \nabla \bfw \, \md x \, \md t
\nn
\\
&\quad =
\int_{\Omega} \rho_{0k} \bfu_{0} \cdot \bfw(0) \, \md x
+\int_0^T\!\!\int_{\Omega}  \rho_k \nabla  \phi_k\otimes \nabla \phi_k : \nabla \bfA^{-1}_k \bfw \, \md x \, \md t
\label{velocity_K-2}
\eal
for all
$\bfw \in C_c^1([0,T); H^2(\Omega; \mathbb{R}^3) \cap \bfH^1_{0,\sigma}(\Omega))$. 
By a standard density argument, \eqref{velocity_K-2} holds for all $\bfw \in C_c^1([0,T);\bfH^1_{0,\sigma}(\Omega))$, as stated in Theorem \ref{Sol-reg-problem}.

\subsection{Conservation of mass and energy inequality}
\label{5.5}
By exploiting the convergences \eqref{strong_phi_m-2} and \eqref{strong_rho_m}, we deduce that
\begin{equation}
    \int_\Omega \rho_k (x,t) \, \md x = \int_\Omega \rho_{0k}(x) \, \md x, \quad \forall \, t \in [0,T],
    \label{mass-M_k}
\end{equation}
and
\begin{equation}
    \int_\Omega (\rho_k \phi_k) (x,t) \, \md x = \int_\Omega (\rho_{0k} \phi_0)(x) \, \md x, \quad \forall \, t \in [0,T].
    \label{mass-Mc_k}
\end{equation}
Furthermore, we multiply \eqref{Enrg_m} by $\psi(t)$, where $\psi\in C_c^\infty(0,T)$ such that $\psi(t)\geq 0$. After integrating in time, we can pass to the limit by using the above convergences. As a result we have
\begin{align}
&\int_0^T\!\!\int_{\Omega} \frac{1}{2} \rho_k(t)\left|\bfu_k(t)\right|^2  +\frac{1}{2}\rho_k (t) \left|\nabla \phi_k(t)\right|^2+\rho_k(t) \left(\Psi_k\left(\phi_k(t)\right) + C_0 \right) \, \md x
\, \psi (t) \, \md t
\notag
\\
&\qquad + \int_0^T\!\!\int_0^t\!\!\int_{\Omega} \nu\left(\phi_k\right)\left| \mathbb{D}(\bfu_k) \right|^2 \, \md x \, \md \tau \, \psi(t) \, \md t
 +\int_0^T\!\!\int_0^t\!\!\int_{\Omega} m(\phi_k) \left|\nabla \mu_k\right|^2 \, \md x \, \md \tau \, \psi(t) \, \md t
 \notag
\\
&\quad \leq  \int_0^T\!\!\int_{\Omega} \frac{1}{2} \rho_{0 k}\left| \bfu_{0} \right|^2+\frac{1}{2} \rho_{0k} \left|\nabla \phi_{0}\right|^2
+\rho_{0 k} \left(\Psi_k\left(\phi_{0}\right) + C_0 \right) \, \md x  \, \psi(t) \, \md t,
\label{Enrg_k}
\end{align}
which, in turn, implies \eqref{energy-sens}. Finally, the properties (iii) in Theorem \ref{Sol-reg-problem} follow from \eqref{strong_phi_m-2}, \eqref{strong_rho_m}, $\rho_m(0)=\rho_{0k}$ and $\phi_m(0)=\phi_{0m}\to\phi_0$ in $L^2(\Omega)$.
This concludes the proof of Theorem \ref{Sol-reg-problem}.

\section{Existence of global weak solutions: proof of Theorem \ref{MAIN RESULT}}
\label{Uniform estimate with respect to k}
For any $k \geq k_0$, we consider the family $\lbrace (\rho_k, \bfu_k, \phi_k, \mu_k) \rbrace_k$ provided by Theorem \ref{Sol-reg-problem}.
In this section, we derive uniform estimates for the solutions $(\rho_k,\bfu_k,\phi_k,\mu_k)$ which are independent of the parameter $k$. These estimates provide the compactness framework needed to pass to the limit as $k\to \infty$, thereby removing the regularization and recovering a weak solution to the original system \eqref{E-I1}--\eqref{E-I5}.

\subsection{Uniform estimate with respect to the parameter $k$}
In this subsection, we denote by $C$ a positive constant depending on the parameters of the system, such as $\rho_\ast$, $\rho^\ast$, $\nu_\ast$, $\nu^\ast$, $m_\ast$, $m^\ast$, and $\Omega$, but it is independent of $k$. Its value may change from line to line. Further dependencies will be stated below.

\textbf{1. Density estimates.} Since $\rho_k$ is the solution to \eqref{trasport_k}, we have
\begin{equation}
\label{rho_k}
\rho_\ast\leq \rho_{k}(x,t) \leq \rho^\ast \quad \forall \, (x,t) \in \overline{\Omega} \times [0,T].
\end{equation}

\textbf{2. Energy estimates.}
We observe that
$$
E_k(\rho_{0k}, \bfu_0, \phi_0)
\leq \frac{\rho^\ast}{2} \| \bfu_0\|_{\bfL_\sigma^2(\Omega)}^2
+ \frac{\rho^\ast}{2} \| \nabla \phi_0\|_{L^2(\Omega)}^2
+ \rho^\ast \int_\Omega F(\ph_0) \, \md x =: E_0,
$$
where we have used \eqref{appoxpsik} and the fact $F_k(s)\leq F(s)$ for all $s \in [-1,1]$.
Thanks to the energy inequality \eqref{energy-sens} for $(\rho_k, \bfu_k, \phi_k, \mu_k)$, and recalling \eqref{KORN}, there exist a constant $C = C(E_0)$ such that
\bq
\label{Un-k-UL2}
\| \bfu_k \|_{L^{\infty}(0,T;\bfL^2_{\sigma}(\Omega)
)}\leq C,
\eq
\bq
\label{Un-k-UH1}
\|\bfu_k \|_{L^2(0,T; \bfH^1_{0,\sigma}(\Omega))}\leq C,
\eq
\bq
\label{Un-k-PhH1}
\|\nabla\phi_k \|_{L^{\infty}(0,T;L^2(\Omega))}\leq C,
\eq
\bq
\|\nabla\mu_k\|_{L^2(0,T;L^2(\Omega))}\leq C. \label{nabla-muk}
\eq
In addition, in light of \eqref{Stokes-est}, we infer from \eqref{Un-k-UL2} and \eqref{Un-k-UH1} that
\bq
\label{Un-k-Vk}
\|\bfv_k \|_{L^{\infty}(0,T;\bfL^2_{\sigma}(\Omega)
)}\leq C,
\quad
\|\bfv_k \|_{L^2(0,T; \bfH^1_{0,\sigma}(\Omega))}\leq C.
\eq
Define (cf. \eqref{IC-assumption2})
$$
M^k_r= \frac{M^k_c}{M}=\frac{\displaystyle \int_{\Omega} \rho_{0k} \phi_0 \, \md x}{\displaystyle \int_{\Omega} \rho_0 \, \md x}.
$$
By \eqref{convrho0k}, it follows that $M_c^k \rightarrow M_c$ and $M_r^k \rightarrow M_r \in (-1,1)$. In particular, there exist $K^\ast \in (0,1)$ and $k^\ast \in \mathbb{N}$ such that, for any
$k \geq k^\ast$, there hold
\begin{equation}
\label{MRK}
| M_r^k | \leq K^\ast < 1.
\end{equation}
In the sequel, we will always assume that the approximation parameter $k$ satisfies $k \geq \max \{ k^\ast, k_0 \} $.
Thanks to \eqref{mass-M_k}, \eqref{mass-Mc_k}, \eqref{rho_k} and \eqref{Un-k-PhH1}, an application of the generalized Poincaré inequality in Lemma \ref{Generalized Poincare} yields
\bq
\label{Un-k-PhH1-2}
\| \phi_k\|_{L^{\infty}(0,T;H^1(\Omega))}
\leq
C\left(M, K^\ast, \rho^\ast, E_0\right).
\eq

\noindent
\textbf{3. Estimate of the chemical potential.}
We now perform some uniform estimates by following the strategy introduced in \cite{BG25}.
From the conservation of the total mass \eqref{mass-M_k}
and relative mass \eqref{mass-Mc_k}, we obtain that the identity
\begin{equation} \label{KEY}
\int_{\Omega} (\rho_k \phi_k)(\tau, \cdot) \, \md x - M^k_r \int_{\Omega}\rho_k(\tau, \cdot) \, \md x  = M^k_c - M^k_r \, M =0
\end{equation}
holds for any $\tau \in [0,T]$. Since $F'_{k}$ is an increasing function,
we learn that
\begin{equation} \label{F2}
  \int_{\Omega} \rho_k F_{k}'(\phi_{k}) (\phi_k-M^k_r) \, \md x
  = \int_{\Omega} \rho_{k} \left[ F_{k}'(\phi_{k}) -F_{k}'(M^k_r)  \right]
             (\phi_{k}-M^k_r) \, \md x \geq 0.
		\end{equation}
Then, testing \eqref{MU_K} by $\phi_k(\tau, \cdot) - M^k_r$
and integrating by parts, we find
\begin{align}
\int_{\Omega} &\rho_{k} F_{k}'(\phi_{k})(\phi_{k}- M^k_r ) \, \md x +\int_{\Omega} \rho_k |\nabla \phi_k|^2 \, \md x
\notag
 \\
&= \int_{\Omega} \rho_k \mu_k (\phi_k-M^k_r) \, \md x
    + \theta_0 \int_{\Omega} \rho_{k} \phi_k(\phi_k-M^k_r) \, \md x.
          \label{F1}
 \end{align}
By using \eqref{KEY}, and by subsequently exploiting the Poincaré inequality as well as the estimates \eqref{rho_k}, \eqref{MRK}, and \eqref{Un-k-PhH1-2}, we infer that
\begin{align}
 \int_{\Omega} \rho_k
          \mu_k (\phi_k-M^k_r) \, \md x
 &=
 \int_{\Omega} \rho_k
  \left( \mu_k - \overline{\mu_k}\right) (\phi_k-M^k_r) \, \md x
  \notag
  \\
 &\leq C \rho^\ast \| \mu_k - \overline{\mu_k} \|_{L^2(\Omega)}
 \| \phi_k-M^k_r \|_{L^2(\Omega)}
 \leq C \| \nabla \mu_k\|_{L^2(\Omega)}.
\end{align}
On the other hand, by using again \eqref{rho_k}, \eqref{MRK} and \eqref{Un-k-PhH1-2}, it is easily seen that
$$
\left| \theta_0 \int_{\Omega} \rho_{k} \phi_k(\phi_k-M^k_r) \, \md x \right|
\leq C.
$$
Hence, collecting the above estimates, we have
\begin{equation}
\label{Fk-1}
   	\left\| 	\int_{\Omega} \rho_{k} F_{k}'(\phi_{k}) (\phi_{k}- M^k_r) \, \md x \right\|_{L^2(0,T)}^2 \leq C.
\end{equation}
Following \cite[Subsection 4.3]{BG25}, we can show that
$$
\int_\Omega \rho_k |F_k'(\phi_k)| \, \md x \leq C_1 \int_\Omega \rho_k F_k'(\phi_k)(\phi_k-M_r^k) \, \md x + C_2,
\quad \text{for a.e. } t\in(0,T).
$$
where $C_1$ and $C_2$ are two positive constants defined as
$$
C_1= \frac{1}{\widetilde{K}- K^\ast}, \quad C_2=\left(\frac{2}{\widetilde{K}-K^\ast}+1\right) M  \, F'(\widetilde{K})
$$
for some $\widetilde{K} \in (K^\ast, 1)$. Thus, by exploiting \eqref{Fk-1}, we obtain
\begin{equation}
 \label{Fk-2}
   \left\| \int_{\Omega} \rho_{k} |F_{k}'(\phi_{k})| \, \md x \right\|_{L^2(0,T)}^2  \leq C.
\end{equation}

Next, integrating \eqref{MU_K} and exploiting the boundary condition on $\phi_k$, we obtain the integral identity
		\begin{equation*}
			\int_{\Omega} \rho_{k}\mu_{k} \, \md x = \int_{\Omega} \rho_{k} F_{k}'(\phi_{k}) \, \md x -\theta_0 \int_{\Omega} \rho_{k} \phi_{k} \, \md x.
		\end{equation*}
It immediately follows  that
		\begin{equation*}
			\left| \int_{\Omega} \rho_{k}\mu_{k} \, \md x \right| \leq \int_{\Omega} \rho_{k} |F_{k}'(\phi_{k})| \, \md x + \theta_0 \rho^\ast \| \phi_k\|_{L^1(\Omega)}.
		\end{equation*}
Then, integrating over $(0,T)$ the previous inequality squared, we deduce from \eqref{Un-k-PhH1-2} and \eqref{Fk-2} that
		\begin{equation*}
			\left\| \int_{\Omega} \rho_{k} \mu_{k} \, \md x \right\|_{L^2(0,T)}^2 \leq \left\| \int_{\Omega} \rho_{k} |F_{k}'(\phi_{k})| \, \md x \right\|_{L^2(0,T)}^2 + C \leq C.
		\end{equation*}
		In light of \eqref{nabla-muk} and the above inequality, an application of Lemma \ref{Generalized Poincare} entails that
\begin{equation} \label{mu_k-H1}
	\| \mu_{k} \|_{L^2(0,T; W^{1,2}(\Omega))} \leq C.
\end{equation}

\noindent
\textbf{4. Estimate of the singular potential.}
Testing \eqref{MU_K} by $F_k'(\phi_k)$ and integrating by parts, we have
\bal
\int_\Omega \rho_k F_k''(\phi_k) |\nabla \phi_k|^2 \, \md x
+
\int_\Omega \rho_k |F_k'(\phi_k)|^2 \, \md x
= \int_\Omega \left(\rho_k \mu_k + \theta_0 \rho_k \phi_k\right) F_k'(\phi_k) \, \md x.
\eal
Here we have exploited the boundary condition on $\phi_k$ as well as that $F_k'$ is globally Lipschitz on $\mathbb{R}$. We observe that the first term on the left-hand side is non-negative. On the other hand, by the Cauchy-Schwarz inequality, we immediately obtain
$$
\left|  \int_\Omega \left(\rho_k \mu_k + \theta_0 \rho_k \phi_k\right) F_k'(\phi_k) \, \md x \right|
\leq
C \left(1+ \| \mu_k\|_{L^2(\Omega)} \right) \| \sqrt{\rho_k} F'_k(\phi_k)\|_{L^2(\Omega)}.
$$
Hence, by using \eqref{mu_k-H1}, we end up with
\begin{equation}
   \int_0^T\!\!\int_\Omega \rho_k |F_k'(\phi_k)|^2 \, \md x \, \md t
   \leq C,
\end{equation}
which, in turn, thanks to \eqref{rho_k}, implies
\begin{equation}
\label{F'k-L2}
   \int_0^T\!\!\int_\Omega |F_k'(\phi_k)|^2 \, \md x \, \md t
   \leq C.
\end{equation}

\noindent
\textbf{5. Sobolev estimate of the concentration.}
In order to improve the spatial integrability for $\nabla \phi_k$, we recall the following result from \cite{Mey63} (see also \cite{Groger89} and \cite{kalousek2023existence} for the Neumann problem).
\begin{lemma}
Let $\Omega$ be a bounded domain of class $C^1$ in $\mathbb{R}^3$.
Assume that $A: \Omega \to \mathbb{R}^+$ is a measurable function satisfying
\begin{equation}
0 < c_1 \le A(\cdot) \le c_2 \quad \text{on } \Omega,
\end{equation}
for some $c_1, c_2 > 0$.
Then, there exists $2 < p < 3$, depending only on $c_1$, $c_2$ and $\Omega$, such that any weak solution $v \in W^{1,2}(\Omega)$
of the elliptic problem with homogeneous Neumann boundary condition
\begin{equation}
\operatorname{div}(A \nabla v) = g \quad \text{in } \Omega,
\qquad
\partial_{\bfn} v = 0 \quad \text{on } \partial \Omega,
\end{equation}
where $g \in L^s(\Omega)$ with
$$
s \ge \frac{3 p'}{3(p'-1) + p'}
\quad (p' \text{ being the conjugate exponent of } p)
$$
satisfies
\begin{equation}
\| v \|_{W^{1,p}(\Omega)} \le C \left( \| g \|_{L^s(\Omega)} + \| v \|_{W^{1,2}(\Omega)} \right),
\end{equation}
where the constant $C$ depends on $c_1$, $c_2$, and the domain $\Omega$.\label{Lemma_3}
\end{lemma}

Let us set the function $g:= -\rho_k  \mu_k + \rho_k F_k^{\prime}(\phi_k)- \theta_0 \rho_k \phi_k$ and $s=2$. Since $2<p<3$, we have $\tfrac32<p'<2$, and therefore,
$$
\frac{3p'}{3(p'-1)+p'} < 2,
$$
Hence, $s=2$ is admissible.
An application of Lemma \ref{Lemma_3} with $A=\rho_k(t)$, $c_1=\rho_*$ and $c_2=\rho^*$ entails, for some $2<p<3$ independent of $k$ and $t$, that
\begin{align*}
\| \phi_k \|_{W^{1,p}(\Omega)}
&\leq
C \left( \| -\rho_k  \mu_k + \rho_k F_k^{\prime}(\phi_k)- \theta_0 \rho_k \phi_k \|_{L^2(\Omega)} + \| \phi_k \|_{H^1(\Omega)} \right)
\\
&\leq
C \rho^\ast \left( \|  \mu_k \|_{L^2(\Omega)} + \| F_k^{\prime}(\phi_k)\|_{L^2(\Omega)} + \| \phi_k \|_{H^1(\Omega)} \right).
\end{align*}
As a consequence, we deduce from \eqref{Un-k-PhH1-2}, \eqref{mu_k-H1} and \eqref{F'k-L2} that
\bal
\label{phik-W1p}
\| \phi_k \|_{L^2(0,T;W^{1,p}(\Omega))} &\leq C.
\eal


\medskip

\noindent
\textbf{6. Time translation estimate of the concentration.}
First, we recall the estimate \eqref{E8_phi_m} at the level of the semi-Galerkin approximation, with constant independent of both $m$ and $k$.

By \eqref{strong_phi_m-2}, $\phi_m\to\phi_k$ strongly in $C([0,T];L^2(\Omega))$ along a subsequence. Thus, for every $t\in[0,T-h]$ and $h\in(0,1]$, we have $\phi_m(t+h)-\phi_m(t)\to\phi_k(t+h)-\phi_k(t)$ in $L^2(\Omega)$, and \eqref{transl-est-phi} yields
\begin{equation}
\label{tr-4}
\sup_{t\in[0,T-h]}\|\phi_k(t+h)-\phi_k(t)\|_{L^2(\Omega)}\le \widetilde{C} h^{\frac14}, \quad \forall\, h\in(0,1].
\end{equation}
Together with \eqref{Un-k-PhH1-2}, this entails
\begin{equation}
\label{tr-5}
\|\phi_k\|_{B^{1/4}_{\infty,\infty}(0,T;L^2(\Omega))}\le C,
\end{equation}
where $C$ is independent of $k$.

\medskip

\subsection{Convergences}
By compactness arguments, we derive the sufficient convergence properties of the sequence $(\rho_k, \bfu_k, \phi_k, \mu_k)$ aiming to pass to the limit as $k \to \infty$ in the formulation \eqref{trasport_k}--\eqref{MU_K}.
\medskip

\noindent
\textbf{1. Weak convergences.} By the Banach-Alaoglu theorem, we infer from \eqref{rho_k}, \eqref{Un-k-UL2}, \eqref{Un-k-UH1}, \eqref{Un-k-PhH1-2}, \eqref{mu_k-H1} and \eqref{phik-W1p} that
\begin{align}\label{rhok_Linfty(omT)}
&\rho_k \rightharpoonup \rho \quad \text{ weak-star in } L^\infty(\Omega \times (0,T)),\\
&\bfu_k \rightharpoonup \bfu \quad\text{ weak-star in } L^\infty(0,T; \bfL^2_\sigma(\Omega)),
\label{uk-weakstar}\\
&\bfu_k \rightharpoonup \bfu  \quad\text{ weakly in } L^2(0,T;\bfH_{0,\sigma}^1(\Omega)),
\label{uk-weak}\\
&\phi_k \rightharpoonup \phi  \quad\text{ weak-star in } L^\infty(0,T;H^1(\Omega)),\label{phi_k-weak-star}\\
&\phi_k \rightharpoonup \phi  \quad\text{ weakly in } L^2(0,T;W^{1,p}(\Omega)),\\
&\mu_k  \rightharpoonup \mu  \quad\text{ weakly in } L^2(0,T;H^1(\Omega)),\label{muk-weak-L2H1}
\end{align}
for some $p \in (2,3)$.

\noindent
\textbf{2. Strong convergence of the density.}
By Lemma \ref{STOKES-reg} and \eqref{uk-weak}, $\bfv_k\rightharpoonup\bfu$ weakly in $L^2(0,T;\bfH^1_{0,\sigma}(\Omega))$. Then, the strong convergence of the density is obtained from \cite[Theorem 2.4]{PLLIONS}, which entails that
\bq
\label{rhok-strong}
\rho_k \to \rho \quad \text{strongly in } C([0,T];L^r(\Omega)), \ \forall \, r \in [1,\infty).
\eq

\noindent
\textbf{3. Strong convergence of the concentration.}
Thanks to \eqref{Un-k-PhH1-2} and  \eqref{tr-5}, we infer from Lemma \ref{Lions-Simon} that
\begin{align}
\label{phik-strong1}
\phi_k \rightarrow \phi \quad \text{strongly in } C([0,T];L^q(\Omega)), \ \forall \, q \in [2,6).
\end{align}
As a consequence, and up to a subsequence, it follows that
\begin{align}
\label{phik-point}
\phi_k \rightarrow \phi \quad \text{a.e. in } \Omega \times (0,T).
\end{align}

\noindent
\textbf{4. Weak convergence of the singular free energy.}
We now claim that the limit function $\phi$ satisfies
\begin{align}
\phi\in L^\infty(\Omega\times(0,T))\quad\text{and}\quad |\phi(x,t)|<1 \quad \text{a.e. in } \Omega \times (0,T).\label{Linfvp}
\end{align}
First, we notice that, by definition \eqref{def_Fk}, $F'_k(s)$ is monotone
increasing for $s\in\mathbb{R}$.
For any $\gamma\in (0,\frac12)$, let us introduce the sets
\begin{align*}
&M^{k}_{\gamma}=\left\lbrace (x,t)\in \Omega \times (0,T):
\ |\phi_k(x,t)|>1-\gamma \right\rbrace, \quad \frac{1}{k} \in(0,\gamma], \\
&M_{\gamma}=\left\lbrace (x,t)\in \Omega \times (0,T):
\ |\phi(x,t)|>1-\gamma \right\rbrace.
\end{align*}
From the pointwise convergence \eqref{phik-point}
and Fatou's Lemma, we have for any fixed $\gamma$
$$
\mathrm{meas}(M_\gamma)
\leq \liminf_{ k\rightarrow \infty}
\mathrm{meas}( M_\gamma^k).
$$
On the other hand, thanks to \eqref{F'k-L2}, we deduce that
$$
  F'(1-\gamma)\,
  \mathrm{meas}(M^k_\gamma)
  \leq \|F'_k(\phi_k)
  \|_{L^1{(\Omega \times (0,T)})}\leq C,
$$
where the constant $C$ is independent of $\gamma$ and $k$. Here we have used that $F_k'$ is odd and increasing, and that $F_k'=F'$ on $[-1+\frac1k,1-\frac1k]$.
This immediately entails that
$$
\mathrm{meas}(M_\gamma)\leq \frac{C}
{F'(1-\gamma)}.
$$
Passing to the limit as $\gamma \rightarrow 0^+$, we deduce that
$
\mathrm{meas}(\left\lbrace (x,t)\in \Omega \times (0,T): |\phi(x,t)|\geq 1 \right\rbrace )=0,
$
which yields the conclusion \eqref{Linfvp}. As a consequence, since
$F'_k$ converge uniformly to $F'$ on every
compact set in $(-1,1)$, we obtain
$$
F'_k(\phi_k)
\rightarrow F'(\phi) \quad \text{a.e. } (x,t) \in \Omega \times (0,T),
$$
as $k \to \infty$.
Thus, up to a subsequence, we conclude that
\bq \label{F'k-weak-L2L2}
F'_k(\phi_k)
\rightharpoonup F'(\phi) \quad  \text{ weakly in } L^2(0,T;L^2(\Omega)).
\eq

\noindent
\textbf{5. Strong convergence of the velocity.}
We adapt an argument from \cite[Theorem 2.4]{PLLIONS} (see also \cite[Section 5.1]{ADG13-b}).
Let $\mathbf w \in D(\bfA^{3/2}) \subset \bfH^1_{0,\sigma}(\Omega)$.
Recalling that
$$
\partial_t\rho_k +  \bfv_k \cdot\nabla\rho_k = 0 \text{ in } \Omega\times(0,T) \label{density_T_k}, \quad  \text{ where }\, \bfv_k=(I+ \frac{1}{k} \mathbf{A})^{-1}\bfu_k
$$
we rewrite \eqref{velocity_K-2} as follows
\bal
&\langle\partial_t {\mathbb{P}_\sigma }\left(\rho_k \bfu_k \right),\bfw\rangle - (\rho_k \bfv_k \otimes \bfu_k, \nabla \bfw) + (\nu(\phi_k)\mathbb{D}(\bfu_k),\nabla \bfw)
\nn
= \int_\Omega   \rho_k \nabla \phi_k \otimes \nabla \phi_k  : \nabla  \bfA_k^{-1} \bfw \, \md x
\label{velocity_k-2}
\eal
for all $\bfw \in D(\bfA^{3/2})$. By using \eqref{Un-k-UL2} and \eqref{Un-k-PhH1}, we obtain
\begin{align*}
    \left| \langle\partial_t \mathbb{P}_\sigma \left(\rho_k \bfu_k \right),\bfw\rangle \right|
    &\leq
    \left| (\rho_k \bfv_k \otimes \bfu_k, \nabla \bfw) \right|
    + \left| (\nu(\phi_k)\mathbb{D}(\bfu_k),\nabla \bfw) \right|
    + \left| \int_\Omega   \rho_k \nabla \phi_k \otimes \nabla \phi_k  : \nabla  \bfA_k^{-1} \bfw \, \md x \right|
    \\
    &\leq
    \|\rho_k \|_{L^\infty(\Omega)}
    \| \bfu_k\|_{L^3(\Omega)}
    \| \bfv_k\|_{L^3(\Omega)}
    \| \nabla \bfw\|_{L^3(\Omega)}
    + \nu^\ast \| \nabla \bfu_k\|_{L^2(\Omega)}
    \| \nabla \bfw\|_{L^2(\Omega)}
    \\
    &\quad + \|\rho_k \|_{L^\infty(\Omega)}
    \| \nabla \phi_k\|_{L^2(\Omega)}^2 \| \nabla \bfA_k^{-1} \bfw \|_{L^\infty(\Omega)}
    \\
    &\leq
    C(\rho^\ast,\Omega)
    \| \bfu_k\|_{L^2(\Omega)}^\frac12
    \| \nabla \bfu_k\|_{L^2(\Omega)}^\frac12
    \| \bfv_k\|_{L^2(\Omega)}^\frac12
    \| \nabla \bfv_k\|_{L^2(\Omega)}^\frac12
    \| \bfw\|_{D(\bfA)}
    \\
    &\quad +
    \nu^\ast \| \nabla \bfu_k\|_{L^2(\Omega)}
    \| \nabla \bfw\|_{L^2(\Omega)}
    +C(\rho^\ast,\Omega)
    \| \nabla \phi_k\|_{L^2(\Omega)}^2
    \| \bfA_k^{-1} \bfw \|_{H^3(\Omega)}
    \\
    &\leq
    C(\rho^\ast,\nu^\ast, E_0, \Omega)
    \left(
    1+
    \| \nabla \bfu_k\|_{L^2(\Omega)}
    \right) \| \bfw\|_{D(\bfA^\frac32)}.
\end{align*}
Here, we have used that
$$
D(\bfA^\frac32) \hookrightarrow H^3(\Omega) \hookrightarrow W^{1,\infty}(\Omega)
\quad \text{and}
\quad
\| \bfA_k^{-1} \bfw \|_{D(\bfA^{3/2})}
\leq \| \bfw \|_{D(\bfA^{3/2})}
$$
Then, it follows that
\begin{equation}
\label{der-rhou}
\| \partial_t \mathbb{P}_\sigma \left(\rho_k \bfu_k \right)\|_{L^2(0,T; \left( D(\bfA^\frac32)\right)' )}
\leq C.
\end{equation}
Since $\mathbb{P}_\sigma\left( \rho_k \bfu_k \right)$ is uniformly bounded in $L^\infty(0,T; \bfL_\sigma^2(\Omega))$ with respect to $k$, we can infer from \eqref{der-rhou} and the Aubin-Lions compactness theorem that
\bal
\label{Prhouk}
\mathbb{P}_\sigma\left( \rho_k \bfu_k \right)
\to \mathbf{g}
\quad \text{strongly in } C([0,T]; \bfH_{0,\sigma}^1(\Omega)'),
\eal
Additionally, by \eqref{uk-weakstar}, \eqref{uk-weak} and \eqref{rhok-strong}, we have that
\bal
\label{rhouk}
\rho_k \bfu_k \rightharpoonup \rho \bfu \quad \text{weakly in } L^2(0,T; L^2(\Omega; \mathbb{R}^3)).
\eal
Since $\mathbb{P}_\sigma: L^2(0,T; L^2(\Omega; \mathbb{R}^3)) \to L^2(0,T; \bfL_\sigma^2(\Omega))$ is weakly continuous, we deduce that $\mathbf{g} =\mathbb{P}_\sigma(\rho \bfu)$.
Next, we show the strong convergence of $\bfu_k$.
First, by arguing as above, thanks to \eqref{uk-weakstar}, \eqref{uk-weak} and \eqref{rhok-strong}, we know that
\bal
\label{rhouk-2}
\sqrt{\rho_k} \bfu_k \rightharpoonup \sqrt{\rho} \bfu \quad \text{weakly in } L^2(0,T; L^2(\Omega; \mathbb{R}^3)).
\eal
In fact, exploiting \eqref{uk-weak} and \eqref{Prhouk}, we observe that
\bal
\int_0^T\!\!\int_\Omega \rho_k |\bfu_k|^2 \, \md x \, \md t
&=
\int_0^T\!\!\int_\Omega \mathbb{P}_\sigma \left(\rho_k  \bfu_k \right) \cdot \bfu_k \, \md x \, \md t
\\
& \to
\int_0^T\!\!\int_\Omega \mathbb{P}_\sigma \left(\rho  \bfu \right) \cdot \bfu \, \md x \, \md t
=
\int_0^T\!\!\int_\Omega \rho |\bfu|^2 \, \md x \, \md t,
\eal
which, together with \eqref{rhouk-2}, entails that
\bal
\label{strong-rhouk}
\sqrt{\rho_k} \bfu_k \to \sqrt{\rho} \bfu \quad \text{strongly in } L^2(0,T; L^2(\Omega; \mathbb{R}^3)).
\eal
Relying on this fact, we infer that
\bal\label{uk-Strong-L2}
 \bfu_k = \frac{1}{\sqrt{\rho_k}} \sqrt{\rho_k} \bfu_k  \to \bfu \quad \text{strongly in } L^2(0,T; \bfL_\sigma^2(\Omega)).
\eal

Furthermore, by Lemma \ref{STOKES-reg}, \eqref{uk-weak} and \eqref{uk-Strong-L2}, we have
\begin{equation}
\label{lim-1}
\bfv_k\rightharpoonup \bfu \ \text{ weakly in } L^2(0,T;\bfH^1_{0,\sigma}(\Omega)),\qquad
\bfv_k\to \bfu \ \text{ strongly in } L^2(0,T;\bfL^2_\sigma(\Omega)).
\end{equation}
Since $\bfu_k$ and $\bfv_k$ are bounded in $L^2(0,T;L^6(\Omega))$ by \eqref{Un-k-UH1}, \eqref{Un-k-Vk} and the Sobolev embedding, the interpolation in Lebesgue spaces gives
\begin{equation}
\label{lim-2}
\bfu_k\to \bfu,\quad \bfv_k\to \bfu \quad \text{strongly in } L^2(0,T;L^s(\Omega; \mathbb{R}^3)),\quad \forall\, s\in[2,6).
\end{equation}

\medskip

\noindent
\textbf{6. Strong convergence of the concentration gradient.}
We first observe that, by \eqref{phi_k-weak-star}, $\nabla\phi_k\rightharpoonup\nabla\phi$ weakly in $L^2(0,T;L^2(\Omega; \mathbb{R}^3))$.
In addition, by \eqref{rhok-strong}, up to a subsequence, $\rho_k\to\rho$ almost everywhere in $\Omega\times(0,T)$, and $\rho_\ast
\le \rho\le\rho^\ast$. As a consequence, for any $f\in L^2(0,T;L^2(\Omega))$ (possibly vector-valued), the dominated convergence theorem entails
\begin{equation}
\label{grad-0}
\rho_k f\to \rho f \quad \text{strongly in } L^2(0,T;L^2(\Omega)),
\end{equation}
since $\rho_k f\to\rho f$ almost everywhere in $\Omega\times(0,T)$ and $|\rho_k f-\rho f|^2\le 4(\rho^*)^2|f|^2\in L^1(\Omega\times(0,T))$. Moreover, we have
\begin{equation}
\label{grad-1}
\rho_k\phi_k\to\rho\phi \quad \text{strongly in } L^2(0,T;L^2(\Omega)).
\end{equation}
Indeed,
$$
\|\rho_k\phi_k-\rho\phi\|_{L^2(0,T;L^2(\Omega))}\le \rho^*\|\phi_k-\phi\|_{L^2(0,T;L^2(\Omega))}+\|(\rho_k-\rho)\phi\|_{L^2(0,T;L^2(\Omega))},
$$
where the first term vanishes by \eqref{phik-strong1} and the second one by \eqref{grad-0} with $f=\phi$.

Multiplying \eqref{MU_K} by $\psi\in L^2(0,T;H^1(\Omega))$, integrating over $\Omega\times(0,T)$ and exploiting \eqref{MU_K_2}, we obtain
\begin{equation}
\label{grad-2}
\int_0^T\!\!\int_\Omega \rho_k\nabla\phi_k\cdot\nabla\psi \, \md x \, \md t
=\int_0^T\!\!\int_\Omega \rho_k\big(\mu_k-F_k'(\phi_k)+\theta_0\phi_k\big)\psi \, \md x \, \md t .
\end{equation}
We pass to the limit in each term of \eqref{grad-2}.
Since $\rho_k\nabla\psi\to\rho\nabla\psi$ strongly in $L^2(0,T;L^2(\Omega; \mathbb{R}^3))$ by \eqref{grad-0} and $\nabla\phi_k\rightharpoonup\nabla\phi$ weakly in $L^2(0,T;L^2(\Omega; \mathbb{R}^3))$, we have
$$
\int_0^T\!\!\int_\Omega\rho_k\nabla\phi_k\cdot\nabla\psi \, \md x \, \md t
\to
\int_0^T\!\!\int_\Omega\rho\nabla\phi\cdot\nabla\psi \, \md x \, \md t.
$$
On the other hand, $\rho_k\psi\to\rho\psi$ strongly in $L^2(0,T;L^2(\Omega))$ by \eqref{grad-0}, $\rho_k\phi_k\to\rho\phi$ strongly in $L^2(0,T;L^2(\Omega))$ by \eqref{grad-1}, and $\mu_k\rightharpoonup\mu$, $F_k'(\phi_k)\rightharpoonup F'(\phi)$ weakly in $L^2(0,T;L^2(\Omega))$ by \eqref{muk-weak-L2H1} and \eqref{F'k-weak-L2L2}, respectively. Then, we infer that
$$
\int_0^T\!\!\int_\Omega\rho_k\big(\mu_k-F'_k(\phi_k)\big)\psi
\, \md x \, \md t
\to
\int_0^T\!\!\int_\Omega\rho\big(\mu-F'(\phi)\big)\psi \, \md x \, \md t.
$$
Therefore, we deduce that
\begin{equation}
\label{grad-3}
\int_0^T\!\!\int_\Omega \rho\nabla\phi\cdot\nabla\psi \, \md x \, \md t
=\int_0^T\!\!\int_\Omega \rho\big(\mu-F'(\phi)+\theta_0\phi\big)\psi \, \md x \, \md t,
\quad \forall\,\psi\in L^2(0,T;H^1(\Omega)).
\end{equation}

On the other hand, by taking $\psi=\phi_k\in L^2(0,T;H^1(\Omega))$ in \eqref{grad-2}, we also find
\begin{equation}
\label{grad-4}
\int_0^T\!\!\int_\Omega \rho_k|\nabla\phi_k|^2 \, \md x \, \md t
=\int_0^T\!\!\int_\Omega\left( \mu_k - F'_k(\phi_k) + \theta_0 \phi_k \right) \,(\rho_k\phi_k) \, \md x \, \md t.
\end{equation}
Passing to the limit in the right-hand side of \eqref{grad-4} as above, and then using \eqref{grad-3} with $\psi=\phi\in L^2(0,T;H^1(\Omega))$, we obtain
\begin{equation}
\label{grad-5}
\lim_{k\to\infty}\int_0^T\!\!\int_\Omega \rho_k|\nabla\phi_k|^2 \, \md x \, \md t
=\int_0^T\!\!\int_\Omega \rho\big(\mu-F'(\phi)+\theta_0\phi\big)\phi \, \md x \, \md t
=\int_0^T\!\!\int_\Omega \rho|\nabla\phi|^2 \, \md x \, \md t .
\end{equation}

Finally, thanks to \eqref{phi_k-weak-star} and \eqref{rhok-strong}, we have
$$
\sqrt{\rho_k}\nabla\phi_k
\rightharpoonup
\sqrt{\rho}\nabla\phi
\quad\text{weakly in } L^2(0,T;L^2(\Omega; \mathbb{R}^3)).
$$
Combining this convergence with \eqref{grad-5}, we
deduce that
$$
\sqrt{\rho_k}\nabla\phi_k
\to
\sqrt{\rho}\nabla\phi
\quad\text{strongly in } L^2(0,T;L^2(\Omega; \mathbb{R}^3)).
$$
Consequently, using again \eqref{rhok-strong} and the pointwise lower bound
$\rho_k\geq\rho_*>0$, we conclude that
\begin{equation}
\label{Gradphik-Strong}
\nabla\phi_k
=
\frac{1}{\sqrt{\rho_k}}
\sqrt{\rho_k}\nabla\phi_k
\to
\nabla\phi
\quad\text{strongly in }L^2(0,T;L^2(\Omega; \mathbb{R}^3)),
\end{equation}
which, in light of \eqref{phik-strong1}, entails that
\begin{equation}
\label{phik-Strong}
\phi_k\to\phi
\quad\text{strongly in }L^2(0,T;H^1(\Omega)).
\end{equation}

\subsection{Passing to the limit as $k\to\infty$}
We now show that the limit $(\rho,\bfu,\phi,\mu)$ obtained in the previous subsection is a weak solution in the sense of Theorem \ref{MAIN RESULT}.
To this end, combining the convergences result obtained in the previous subsection, we deduce that, up to a subsequence,
\bal
\label{rhou-unif K}
\rho_k \mathbf u_k
&\to
\rho \mathbf u
&& \text{strongly in }
L^2(0,T;L^2(\Omega; \mathbb{R}^3)),
\\
\label{rhophi-unif K}
\rho_k \phi_k
&\to
\rho \phi
&& \text{strongly in }
C([0,T];L^q(\Omega)),\quad \forall \, q\in[2,6),
\\
\nu(\phi_k)\mathbb D(\mathbf u_k)
&\rightharpoonup
\nu(\phi)\mathbb D(\mathbf u)
&& \text{weakly in }
L^2(0,T;L^2(\Omega)),
\\
\rho_k\mu_k
&\rightharpoonup
\rho\mu
&& \text{weakly in }
L^2(0,T;L^2(\Omega)),
\\
\rho_k \nabla\phi_k \otimes \nabla\phi_k &\to \rho \nabla\phi \otimes \nabla\phi && \text{strongly in }
L^1(0,T;L^{1}(\Omega; \mathbb{R}^{3\times 3})),
\\
\rho_k \Psi'_k(\phi_k)
&\rightharpoonup
\rho \Psi'(\phi)
&& \text{weakly in }
L^2(0,T;L^{2}(\Omega)),\\
\rho_k \bfv_k \phi_k &\to \rho \bfu \phi && \text{strongly in } L^2(0,T;L^2(\Omega; \mathbb{R}^3)).
\eal

Thanks to all the above convergences, we can easily pass to the limit in \eqref{trasport_k}, \eqref{concentration_k} and \eqref{chemical_K} as $k \to \infty$ and obtain that $(\rho,\bfu, \phi, \mu)$ fulfils \eqref{transport_weak}, \eqref{concentration_weak} and \eqref{chemical_weak}, respectively.

Concerning the momentum equation in weak form \eqref{momentum_weak}, let us consider $\bfw\in C_c^1([0,T);D(\bfA^{3/2}))$. Recalling that $D(\bfA^{3/2})\hookrightarrow H^3(\Omega; \mathbb{R}^3)\hookrightarrow W^{1,\infty}(\Omega; \mathbb{R}^3)$, we have $\nabla \bfw\in C_c([0,T);L^\infty(\Omega; \mathbb{R}^3))$. We observe the following facts:
\begin{itemize}
\item by \eqref{lim-2} with $s=4$,
$\bfv_k\otimes \bfu_k \to \bfu\otimes \bfu$ strongly in $L^1(0,T;L^2(\Omega; \mathbb{R}^{3\times 3}))$. Writing $\rho_k \bfv_k\otimes \bfu_k-
\rho \bfu\otimes \bfu=\rho_k(\bfv_k\otimes \bfu_k-\bfu\otimes \bfu)+
(\rho_k-\rho) \bfu\otimes \bfu$, and using the dominated convergence theorem for the last term, we infer that
$\rho_k \bfv_k\otimes \bfu_k \to \rho \bfu\otimes \bfu$ strongly in $L^1(\Omega\times(0,T); \mathbb{R}^{3\times 3})$.
\item we first observe that, by \eqref{Gradphik-Strong} and the dominated convergence theorem,
$$
\rho_k\nabla\phi_k\otimes\nabla\phi_k\to\rho\nabla\phi\otimes\nabla\phi\quad\text{strongly in } L^1(\Omega\times(0,T); \mathbb{R}^{3\times 3}).
$$
For any $\mathbf{f}\in D(\bfA^{3/2})$, writing $\mathbf{f}=\sum_j f_j \bfw_j$, we have
$$
\big\|(\mathrm{I}-\bfA_k^{-1}) \mathbf{f} \big\|_{D(\bfA^{3/2})}^2
=\sum_{j}\Big(\frac{\lambda^s_j/k}{1+\lambda^s_j/k}\Big)^2(\lambda^s_j)^3|f_j|^2\to0 \quad\text{as } k\to\infty,
$$
by dominated convergence. Since $\|\mathrm{I}-\bfA_k^{-1}\|_{\mathcal{L}(D(\bfA^{3/2}))}\le1$ and $\{\bfw(t):t\in[0,T]\}$ is compact in $D(\bfA^{3/2})$, this convergence is uniform with respect to $t\in[0,T]$, namely
$$
\sup_{t\in[0,T]}\| \bfA_k^{-1}\bfw(t)-\bfw(t)\|_{D(\bfA^{3/2})}\to0,
$$
which, in turn, entails
$$
\sup_{t\in[0,T]}\| \nabla(\bfA_k^{-1}\bfw(t)-\bfw(t))\|_{L^\infty(\Omega)} \to 0.
$$
Therefore,
\begin{align*}
&\left| \int_0^T\!\!\int_\Omega\rho_k\nabla\phi_k\otimes\nabla\phi_k:\big(\nabla \bfA_k^{-1} \bfw-\nabla \bfw\big) \, \md x \, \md t \right|
\\
&\quad \le \rho^*\|\nabla\phi_k\|^2_{L^2(0,T;L^2(\Omega))}
\sup_{t\in[0,T]} \|\nabla(\bfA_k^{-1}\bfw(t)-\bfw(t))\|_{L^\infty(\Omega)}\to0,
\end{align*}
and we conclude that
$$
\int_0^T\!\!\int_\Omega\rho_k\nabla\phi_k\otimes\nabla\phi_k:\nabla \bfA_k^{-1} \bfw \, \md x \, \md t
\to
\int_0^T\!\!\int_\Omega\rho\nabla\phi\otimes\nabla\phi:\nabla \bfw \, \md x \, \md t.
$$
\end{itemize}
Now we are in the position to pass to the limit in each term of \eqref{velocity_K-2},
thus proving \eqref{momentum_weak}.

\subsection{Time continuity and initial data.} By \eqref{rhok-strong} and $\rho_k(0)=\rho_{0k}\to\rho_0$ in $L^r(\Omega)$, we have $\rho\in C([0,T];L^r(\Omega))$ for all $r\in[1,\infty)$ and $\rho(0)=\rho_0$.
Recalling that $\phi_k\in C([0,T];L^2(\Omega))$ with $\phi_k(0)=\phi_0$ by
\eqref{strong_phi_m-2}, then \eqref{phik-strong1} yields $\phi\in C([0,T];L^2(\Omega))$ and $\phi(0)=\phi_0$. Since, in addition, $\phi\in L^\infty(0,T;H^1(\Omega))$, we infer that $\phi\in C_w([0,T];H^1(\Omega))$.

Similarly, by \eqref{Prhouk}, $\mathbb{P}_\sigma(\rho \bfu)\in
C([0,T];(\bfH^1_{0,\sigma}(\Omega))')\cap L^\infty(0,T;\bfL^2_\sigma(\Omega))$, which implies $\mathbb{P}_\sigma(\rho \bfu)\in C_w([0,T];\bfL^2_\sigma(\Omega))$. Finally, choosing $\bfw(x,t)=\eta(t) \bfv(x)$ in \eqref{momentum_weak}, with $\bfv \in D(\bfA^{3/2})$ and $\eta\in C_c^1([0,T))$ such that $\eta(0)=1$, and integrating by parts in time, we obtain
$$
\langle \mathbb{P}_\sigma(\rho \bfu)(0),\bfv\rangle=(\rho_0 \bfu_0,\bfv), \quad \forall \, \bfv \in D(\bfA^{3/2}).
$$
By density, $\mathbb{P}_\sigma(\rho \bfu)(0)=\mathbb{P}_\sigma(\rho_0 \bfu_0)$.

\subsection{Conservation of mass and energy inequality.} For any $t\in[0,T]$, by \eqref{mass-M_k}, \eqref{mass-Mc_k}, \eqref{rhok-strong} and \eqref{rhophi-unif K},
\[
\int_\Omega\rho(t) \, \md x=\lim_{k\to\infty}\int_\Omega\rho_k(t) \, \md x=\int_\Omega\rho_0 \, \md x,\qquad
\int_\Omega(\rho\phi)(t) \, \md x=\lim_{k\to\infty}\int_\Omega\rho_{0k}\phi_0 \, \md x=\int_\Omega\rho_0\phi_0 \, \md x,
\]
where in the last equality we have used \eqref{convrho0k}. This proves \eqref{mass cons-final}. 

It remains to prove the energy inequality \eqref{en-ineq-final}. Let $\psi\in C_c^\infty(0,T)$ with $\psi\ge0$. Multiplying \eqref{energy-sens} by $\psi$, integrating over $(0,T)$ and adding $C_0\int_\Omega\rho_k(t) \, \md x=C_0M$ (cf. \eqref{mass-M_k}) to both sides, we obtain
\begin{equation}
\label{lim-5}
\begin{aligned}
&\int_0^T\psi(t)\Big[\overline{E}_k(\rho_k,\bfu_k,\phi_k)(t)+\int_0^t\!\!\int_\Omega\big(\nu(\phi_k)|\mathbb{D}(\bfu_k)|^2+m(\phi_k)|\nabla\mu_k|^2\big) \, \md x \, \md \tau\Big] \, \md t
\\
&\quad \le \overline{E}_k(\rho_{0k},\bfu_0,\phi_0)\int_0^T\psi(t) \, \md t ,
\end{aligned}
\end{equation}
where $\overline{E}_k$ is defined in \eqref{E_k def}. We pass to the limit as $k\to\infty$ in \eqref{lim-5}.
The kinetic and gradient terms converge by \eqref{rhok-strong}, \eqref{strong-rhouk} and \eqref{Gradphik-Strong}. By \eqref{Linfvp} and \eqref{phik-point}, $\Psi_k(\phi_k)\to\Psi(\phi)$ almost everywhere in $\Omega\times(0,T)$, and Fatou's lemma applies to $\rho_k(\Psi_k(\phi_k)+C_0)\geq 0$. The dissipation terms are handled by weak lower semicontinuity, owing to \eqref{uk-weak}, \eqref{muk-weak-L2H1} and \eqref{phik-point}. Moreover, $\overline{E}_k(\rho_{0k},\bfu_0,\phi_0)\to E(\rho_0,\bfu_0,\phi_0)+C_0M$ by \eqref{convrho0k} and the dominated convergence theorem.
As a consequence, we infer that
$$
\int_0^T\psi(t)\Big[E(\rho(t),\bfu(t),\phi(t))+\int_0^t\!\!\int_\Omega\big(\nu(\phi)|\mathbb{D}(\bfu)|^2+m(\phi)|\nabla\mu|^2\big) \, \md x \, \md \tau-E(\rho_0,\bfu_0,\phi_0)\Big] \, \md t\le0
$$
for every nonnegative $\psi\in C^\infty_c(0,T)$, where we have used that $\int_\Omega\rho(t) \, \md x=M$ by \eqref{mass cons-final}. Since the function in square brackets belongs to $L^1(0,T)$, we conclude that \eqref{en-ineq-final} holds for almost every $t\in(0,T)$.
\bigskip

\noindent
\textbf{Acknowledgments.}
A. Giorgini is supported by the MUR grant Dipartimento di Eccellenza 2023-2027 of Dipartimento di Matematica, Politecnico di Milano, and by the INdAM-GNAMPA project ``Analisi di modelli di Cahn-Hilliard per la separazione di fase'', CUP E53C25002010001. A. Zaidni acknowledges support from the Mohammed VI Polytechnic University.

\bigskip

\noindent
\textbf{Statement on the use of AI tools.} AI-based tools were used solely for copyediting purposes. No AI tools were used to generate scientific content. 
\smallskip

%
%
%

\end{document}